\documentclass[11pt,reqno]{amsart}
\usepackage[letterpaper,margin=1.05in]{geometry}
\usepackage[T1]{fontenc}
\usepackage{lmodern}
\usepackage{amsmath,amssymb,mathtools}
\usepackage{microtype}
\usepackage{needspace}
\usepackage[hidelinks]{hyperref}
\usepackage[inline]{enumitem}
\allowdisplaybreaks[2]
\usepackage{color}
\newtheorem{theorem}{Theorem}[section]
\newtheorem{lemma}[theorem]{Lemma}
\newtheorem{proposition}[theorem]{Proposition}
\newtheorem{corollary}[theorem]{Corollary}
\theoremstyle{definition}
\newtheorem{definition}[theorem]{Definition}
\newtheorem{Con}[theorem]{Question}
\theoremstyle{remark}
\newtheorem{remark}[theorem]{Remark}
\newtheorem{example}[theorem]{Example}

\newcommand{\rd}{\mathrm{d}}
\newcommand{\R}{\mathbb R}
\newcommand{\C}{\mathbb C}
\newcommand{\N}{\mathbb N}
\newcommand{\T}{\mathbb T}
\newcommand{\e}{\mathrm e}

\newcommand{\norm}[1]{\lVert #1\rVert}

\DeclareMathOperator{\dist}{dist}
\DeclareMathOperator{\Sing}{Sing}
\DeclareMathOperator{\Inv}{Inv}
\DeclareMathOperator{\spec}{spec}
\DeclareMathOperator{\Lip}{Lip}
\DeclareMathOperator{\Leb}{Leb}
\newcommand{\smin}{\sigma_{\min}}
\newcommand{\hsv}{h_{\mathrm{sv}}}
\newcommand{\HH}{\mathsf H}

\newcommand{\JJ}{\mathcal J}
\newcommand{\RR}{\mathcal R}
\newcommand{\CC}{\mathcal C}
\numberwithin{equation}{section}

\title[An Artin-Mazur theorem for vector fields]
{An Artin-Mazur theorem for vector fields}
\ifdefined\anonymoussubmission
\hypersetup{pdftitle={An Artin-Mazur theorem for vector fields},pdfauthor={}}
\else
\author[G. Liao]{Gang Liao}
\author[S. Liu]{Sixu Liu}
\author[J. Wei]{Jing Wei}

\address[Gang Liao]{School of Mathematical Sciences,
Center for Dynamical Systems and Differential Equations,
Soochow University, Suzhou 215006, China}
\email{lg@suda.edu.cn}

\address[Sixu Liu]{Beijing Institute of Mathematical
Sciences and Applications, Beijing 101408, China}
\email{liusixu@bimsa.cn}

\address[Jing Wei]{School of Mathematical Sciences,
Center for Dynamical Systems and Differential Equations,
Soochow University, Suzhou 215006, China}
\email{weijing1910@163.com}

\hypersetup{pdftitle={An Artin-Mazur theorem for vector fields},
  pdfauthor={Gang Liao, Sixu Liu, Jing Wei}}
\fi

\date{}

\begin{document}
\begin{abstract}
On a compact smooth manifold without boundary of dimension at least two,
vector fields with at most exponential growth of periodic orbits are
dense in every $C^r$ topology, $1\le r\le\infty$. This answers
a density question for vector fields posed by Artin and Mazur \cite{AM} in 1965.
The approximating fields can be chosen real analytic, with all singularities
and periodic orbits hyperbolic.
\end{abstract}

\maketitle
\begingroup
\small
\tableofcontents
\endgroup
\par\removelastskip
\clearpage

\section{Introduction}
Periodic orbits provide a natural measure of the complexity of a
dynamical system. Their number can grow very rapidly, even when every
individual orbit is hyperbolic. The approximation problem asks whether
one can nevertheless obtain a uniform exponential bound after an
arbitrarily small perturbation.

Artin and Mazur~\cite{AM} proved that smooth maps with at most
exponential growth of isolated periodic points are $C^r$ dense for
every finite integer $r\ge1$.
Here the count at time $n$ is the number of isolated fixed points of
$f^n$, including points whose least period is a proper divisor of $n$,
and nonisolated periodic points are allowed. Since
$\operatorname{Diff}^r(M)$ is open in the space of
$C^r$ self maps for $r\ge1$, their theorem also gives density among
diffeomorphisms. The proof uses algebraic approximation and bounds on
isolated real intersections.

For flows, the time parameter is continuous, and each periodic orbit contains infinitely many periodic points. Artin and Mazur therefore asked whether an analogous exponential bound could be established for the number of geometrically distinct periodic orbits \cite[Question~3]{AM}. A fundamental difficulty is that algebraic vector fields do not, in general, induce algebraic (or even Pfaffian) Poincaré return maps on transverse sections. Consequently, the algebraic approximation argument for discrete time systems does not apply directly to flows. In this paper, we develop a quantitative mechanism to overcome this obstruction and address the corresponding problem for flows.

Throughout, $M$ is a compact smooth manifold without boundary, of
dimension $d\ge2$. We fix a compatible real analytic
structure and a real analytic embedding of $M$ in a Euclidean space,
using a Nash-Tognoli model~\cite{Tognoli}, and equip $M$ with the induced
analytic Riemannian metric. Write $\mathfrak X^r(M)$ for the space of
$C^r$ vector fields with its usual $C^r$ topology, where
$r\in\N\cup\{\infty\}$. For $r=\infty$,
this is the topology defined by the finite order $C^k$ seminorms for all $k\in \mathbb{N}$.

Let $\phi^X$ be the flow of the vector field $X$ on $M$. A \emph{periodic orbit} is a set
$\gamma=\{\phi_t^X(x):t\in\mathbb R\}$
of a point $x\in M$ such that $X(x)\neq 0$ and there exists $p>0$ with $\phi_p^X(x)=x$.
The smallest such positive number $p$ is called the \emph{least period}, denoted  by $\tau_\gamma$.
  An orbit is isolated if it has a
neighborhood containing no other periodic orbit as a subset. Let
$N(T,X)$ count the isolated periodic orbits of $X$ with
$\tau_\gamma\le T$.

\begin{Con}[Artin-Mazur problem for vector fields  \cite{AM}]\label{AMpb}
For $1\le r\le\infty$, are the vector fields $X\in\mathfrak X^r(M)$
satisfying $N(T,X)\le\e^{CT}$ for some $C>0$ and all $T>0$ dense in
$\mathfrak X^r(M)$?
\end{Con}

The following theorem gives an affirmative answer and allows all
critical elements of the approximating field to be hyperbolic.

\begin{theorem}[Density of at most exponential periodic orbit growth]
\label{thm:density}
For every $1\le r\le\infty$, the set
$$
 \mathcal E^r(M)=\{X\in\mathfrak X^r(M):
  N(T,X)\le\e^{CT}\text{ for some }C>0\text{ and all }T>0\}
$$
is dense in $\mathfrak X^r(M)$. The approximating fields may be chosen
real analytic, with all singularities and periodic orbits hyperbolic.
\end{theorem}

For an arbitrary vector field $Z$, let $N_Z(T)$ count \emph{all}
periodic orbits of least period at most $T$, allowing the value
$+\infty$. Thus $N(T,Z)\le N_Z(T)$, with equality when every periodic
orbit is hyperbolic.

Let $\phi_t^Z$ be the flow of $Z$. At a regular point $x$, write
$\mathcal N_x=Z(x)^\perp $ to be the orthogonal space of $Z(x)$ on $T_xM$  and let
$\pi_x:T_xM\to\mathcal N_x$ be the orthogonal projection.
For a periodic orbit $\gamma$ of $Z$ and $x\in\gamma$, define the
\emph{linear Poincar\'e return map} by
\begin{equation}\label{lprm}
 B_\gamma(x)=\left.\pi_x D\phi_{\tau_\gamma}^Z(x)\right|_{\mathcal N_x}
 :\mathcal N_x\rightarrow\mathcal N_x.
\end{equation}
For a real or complex linear endomorphism $A$, using its complexification in the real case, put
\begin{equation}\label{eq:hsv}
 \hsv(A)=\min_{|z|=1}\smin(A-zI) \quad \text{with}\;\;
 \smin(A-zI)=\inf_{|v|=1}|(A-zI)v|.\end{equation}
In particular, $\hsv(A)>0$ if and only if $A$ has no eigenvalue of
modulus one.

Qualitative hyperbolicity alone does not control how closely long
periodic orbits can cluster. The construction also gives the following
lower bound, whose reciprocal enters the analytic zero count only
through its logarithm.
\begin{theorem}[Quantitative analytic approximation]\label{thm:main}
Let $r\ge1$ be an integer, $X\in\mathfrak X^r(M)$, and
$\varepsilon>0$. There exist a real analytic vector field $Y$ and
constants $C_Y>0$ and $0<\vartheta<1$ such that
$\|Y-X\|_{C^r}<\varepsilon$ and $N_Y(T)\le\e^{C_YT}$ for every $T>0$.
All singularities and periodic orbits of $Y$ are hyperbolic, and
\begin{equation}\label{eq:weakfinal}
 \hsv(B_\gamma(x))\ge
 \exp\bigl[-\exp(C_Y(1+\tau_\gamma)^\vartheta)\bigr],
 \quad x\in\gamma,
\end{equation}
for every periodic orbit $\gamma$ of $Y$.
Moreover,
\[
 \limsup_{T\to\infty}\frac{1}{T}\log N_Y(T)
 \le h_{\mathrm{top}}(Y),
\]
where $h_{\mathrm{top}}(Y)$ is the topological entropy of its time-one map $\phi_1^Y$.
\end{theorem}

In particular, $N_Y(T)=N(T,Y)$ in Theorem \ref{thm:main}. The $C^\infty$ density assertion follows
from the finite order theorem because a basic $C^\infty$ neighborhood
specifies only finitely many derivative bounds \cite{GTS}.

The exponential bound on $N_Y(T)$ in Theorem~\ref{thm:main}
has a natural interpretation in terms of dynamical zeta
functions. For a map $f$ whose iterates have finitely many
fixed points, the Artin--Mazur zeta function~\cite{AM}
is defined by
$$
\zeta_f(z)=\exp\left(\sum_{n=1}^\infty
\frac{\#\operatorname{Fix}(f^n)}{n}z^n\right).
$$
Its radius of convergence is positive if and only if
$\#\operatorname{Fix}(f^n)$ grows at most exponentially.
Smale~\cite{Smale} and
Ruelle~\cite{Ruelle76} extended the study of dynamical
zeta functions to flows. The dynamical zeta function of flows is formally defined by
\begin{equation*}\zeta_X(s)=\prod_{\gamma\in\mathcal P(X)}
\left(1-e^{-s\tau_\gamma}\right)^{-1},
\end{equation*}
where $\mathcal P(X)$ denotes the set of primitive periodic
orbits of $X$ and $\tau_\gamma$ their least positive periods.
Smale~\cite[\S~II.4, p.~803]{Smale} asked when the  zeta function
admits a half-plane of convergence. 
The zeta function converges absolutely in some right half-plane
if and only if $N_X(T)$ grows at most exponentially.
Theorem~\ref{thm:main} therefore yields the following corollary.

\begin{corollary}[Density of flows with convergent zeta functions]
\label{cor:zeta}
For every $1\le r\le\infty$, the set of vector fields
$X\in\mathfrak X^r(M)$ for which the dynamical zeta function 
$
\zeta_X(s)
$ 
converges absolutely in some right half plane is dense
in $\mathfrak X^r(M)$.
\end{corollary}

The Artin-Mazur property exhibits a marked distinction between
density, Baire genericity, and prevalence.
Kaloshin~\cite{Kal} makes a significant hyperbolic strengthening of Artin-Mazur Theorem: for every finite integer
$r\ge1$, diffeomorphisms with only hyperbolic periodic points
and at most exponential periodic point growth are dense in
$\operatorname{Diff}^r(M)$. In contrast, for $2\le r<\infty$
and $\dim M\ge2$, the Artin-Mazur property is not Baire
generic~\cite{Kal2000}. Indeed, in Newhouse domains, for
every prescribed sequence of positive integers $(a_n)$,
there is a residual set $R_a$ such that
$$
\limsup_{n\to\infty}
 \frac{\#\operatorname{Per}_n(f)}{a_n}=\infty,
 \quad  f\in R_a,
$$
where $\operatorname{Per}_n(f)$ denotes the isolated fixed
points of $f^n$. The residual set may depend on $(a_n)$. Bonatti, D\'iaz and Fisher~\cite{BDF08} extended the genericity result for arbitrarily fast periodic point growth to the $C^1$ setting.
More recently, Turaev~\cite{Turaev15}  and Berger~\cite{Berger21}  established
generic arbitrarily fast periodic point growth
in suitable open sets of surface and also  high dimensional smooth maps,
including in the $C^\infty$ category.
Suspension yields corresponding examples for flows,
but does not directly transfer Baire genericity
to the ambient space of vector fields.

Quantitative perturbation theory provides a complementary
perspective.
For each integer $k\ge1$, Yomdin's quantitative
Kupka--Smale theorem~\cite{Yomdin} gives
$$
\#\operatorname{Per}_n(f)\le\exp(C_fn^\alpha)\;\;\;\text{and}\;\;\;N_X(T)\le\exp(C_XT^\beta)
$$
for $C^k$-dense sets of diffeomorphisms $f$ and vector
fields $X$, respectively, where $\alpha,\beta>1$
depend only on $d$ and $k$.
According to Kaloshin and Hunt~\cite{KH}, for each
$\rho>0$, there is a prevalent set of $C^{1+\rho}$
diffeomorphisms $f$ satisfying
$$\#\operatorname{Per}_n(f)\le\exp(C_{f,\delta}n^{1+\delta})$$
for every $\delta>0$ and all $n\ge1$.
Here prevalence is a measure-theoretic notion of
typicality, distinct from density and Baire genericity. Their analysis supplies a parameterized framework for the study of periodic orbits.

A related direction concerns quantitative estimates in
Yomdin's theory of smooth dynamical complexity~\cite{Yomdin87}.
Applications include estimates of local entropy~\cite{Buzzi97,Newhouse89}
and the decay of tail entropy~\cite{BurguetLiaoYang15,Liao15}.
For $C^{1+\alpha}$ diffeomorphisms, the entropy of a
hyperbolic measure gives a lower bound on periodic point
growth~\cite{Katok80}.
Under suitable conditions, periodic point counts also
determine topological or metric entropy~\cite{ChungHirayama03,LiaoSunYang16}.
For upper bounds, Burguet~\cite{burguet} applied Yomdin's
method in small Bowen balls, obtaining sharp growth
estimates for $\chi$-hyperbolic periodic points of  $C^\infty$  surface diffeomorphisms  with positive entropy (see a high dimensional map version in \cite{LMY}). Recently, Liao and Tong \cite{Liao-Tong-arxiv} established the exact exponential growth for each homoclinic class of  $C^\infty$  surface diffeomorphisms. 
These estimates concern  suitably hyperbolic
periodic points.
In Theorem~\ref{thm:density}, we obtain an exponential
growth bound for all periodic orbits of the
approximating flows.

For flows, uniformly hyperbolic dynamics provides
strong periodic orbit estimates~\cite{BowenFlow,Meyer,Shub}.
Margulis~\cite{Margulis69,Margulis04} established the prime
orbit asymptotic for geodesic flows on compact negatively
curved manifolds.
Parry and Pollicott~\cite{ParryPollicott83} extended it
to topologically weakly mixing basic sets of Axiom~A flows.
In both cases, the number $N(T)$ of primitive periodic
orbits of period at most $T$ satisfies
$$
N(T)\sim\frac{e^{hT}}{hT},
\quad T\to\infty,
$$
where $h>0$ is the topological entropy.
Exponential upper bounds also hold on a $C^1$-open
and dense subset of star flows~\cite{MRW, PYY, PYYZ-arxiv}.
For $C^1$-generic vector fields, topological entropy
bounds the upper exponential growth rate of the
period-weighted orbit count from below~\cite{WYZ}.
These results do not yield the corresponding density
statement in the full space of vector fields.

The continuous time setting also exhibits phenomena
absent from discrete time periodic point counting.
Sun and Zhang~\cite{SunZhang12} showed that
equivalent flows with singularities can have
radically different periodic orbit growth rates.
Liao and Sun~\cite{LiaoSun11} constructed
$C^\infty$ flows on the two dimensional sphere with
superexponential periodic orbit growth,
despite having zero topological entropy.
On the other hand, Liao, Liu and
Sun~\cite{LiaoLiuSun19} proved that the extreme
growth rate is preserved under Lipschitz equivalence
when all singularities are hyperbolic.
Thus both time parametrization and the behavior
near singularities play essential roles in
periodic orbit counting.

The algebraic approximation underlying the discrete
Artin-Mazur theorem does not extend directly to flows:
even polynomial vector fields need not have algebraic
time maps, and the time parameter is continuous.
Our approach instead combines quantitative local return
estimates, analytic perturbations, and holomorphic
zero counts. The main challenge is to obtain
uniform estimates in the period leading to an exponential
bound for the number of isolated geometric periodic
orbits.\\

\noindent{ \bf Outline of the proof.}\
It suffices to prove Theorem 1.3. Suppose a periodic orbit $\gamma$ meets a transverse section
at $x$, with coordinate $u$. If $P$ is the local Poincar\'e
return map corresponding to one traversal of $\gamma$, then
$$P(u)=u\;\;\;\text{and}\;\;\;
|\det(DP(u)-I)|=|\det(I-B_\gamma(x))|
\geq \hsv(B_\gamma(x))^{d-1}.$$
The observation about the estimate is that, for a real analytic flow, our bound on the number of such fixed points with $|\det(DP(u)-I)|\geq\eta$ depends only polynomially on $\log(\frac{1}{\eta})$.
This explains why the hyperbolicity estimate~\eqref{eq:weakfinal} suffices.

We start with a real analytic Kupka–Smale vector field $Z_0$ arbitrarily close to $X$ in the $C^r$ topology \cite{BT}. For any fixed $T\geq 1$, compactness and the hyperbolicity
of all periodic orbits of $Z_0$ yield a uniform hyperbolicity
bound on the derivatives of the local return maps at near
returns of the flow up to time $T$.  In Sections \ref{sec:geometry} and \ref{sec:returns} we choose finitely many transverse sections away from the hyperbolic singularities. For every vector field $Z$ sufficiently close to $Z_0$
in the $C^1$ topology, each periodic orbit of $Z$
intersects at least one of these sections. 
We consider near returns because subsequent
perturbations of the vector field may create
new periodic orbits of period at most $T$. 

The main step is to extend the time bound from $T$ to $bT$, where
$1<b<2$ and $T$ is sufficiently large, by a small real analytic perturbation of the vector field.
The difficulty is that a perturbation just before the terminal crossing
may also affect earlier passages through the same flow box.
We choose a separation size $h>0$ in section coordinates and distinguish two cases.

\begin{itemize}\item
\emph{Reduction to a shorter return.}
For a terminally {\bf non-$h$-simple} return, some intermediate
crossing of the same section lies within distance $h$
of the final crossing.  For sufficiently small $h$ and
closing error on the section, this yields a near return at the initial point in at most half the original return time in Section~\ref{sec:repeat}.
Since $b<2$, the induction hypothesis applies to this shorter return
and yields a locally unique fixed point nearby.
Uniqueness of the section crossing in the prescribed time interval,
together with local uniqueness of the fixed point, shows that the longer return map fixes this point as well.
Comparing their derivatives there, which are powers of the same Poincaré
return matrix, gives the hyperbolicity estimate for the longer return.

\item \emph{Control by a single analytic perturbation.}
 For a terminally {\bf $h$-simple} return, the final crossing
lies at least $h$ away from every intermediate crossing.
As shown in Section~\ref{sec:hermite}, this separation alone allows us to use Hermite interpolation
to independently prescribe the first order variations
of the value and derivative of the return map.
By construction, the first order contributions from all earlier passages vanish. 
Combining the parameter exclusion argument of Section~\ref{sec:measure}
with Gevrey cutoffs and spectral approximation
\cite{DR,Paoletti} in Section~\ref{sec:analytic}, we obtain a single real
analytic perturbation controlling all terminally $h$-simple
near returns in the prescribed time interval.
\end{itemize}
We choose the perturbation small enough to retain a
hyperbolicity bound for near returns up to time $T$. The short return reduction then covers
the terminally non-$h$-simple case, yielding a uniform
hyperbolicity bound for all near returns up to time $bT$.

Iterating this construction in Section~\ref{sec:induction}, we obtain a sequence of real analytic vector fields converging uniformly on a fixed complex neighborhood to a real analytic vector field $Y$. The derivatives of the local return maps of $Y$ satisfy
quantitative hyperbolicity bounds at near returns on each
of the successive time intervals.

Finally, in Section~\ref{sec:counting} we extend the local return maps
holomorphically and estimate the number of zeros of
$P-\mathrm{Id}$ satisfying the determinant bound by polynomial approximation and
B\'ezout's theorem~\cite{Sottile}.
The polynomial dependence on $\log\frac{1}{\eta} $, together
with \eqref{eq:weakfinal}, yields the desired exponential bound on
the number of periodic orbits of $Y$.
To obtain the entropy bound, we split each return into
shorter segments and apply the zero estimate within Bowen balls.\\

\noindent{\bf Acknowledgments.}\, 
GL and JW were partially supported by the National Key
Research and Development Program of China
(No.~2022YFA1005802) and the National Natural Science
Foundation of China (No.~12671228).
SL was partially supported by the National Natural
Science Foundation of China (Nos.~12501237 and 12671228).

\section{Preliminaries on flows}
\label{sec:geometry}
In this section, we establish uniform estimates of singularities and section maps for counting periodic
orbits. We choose an analytic Kupka-Smale vector field and isolating
neighborhoods of its hyperbolic singularities. The isolating property allows us
to construct a finite family of transverse sections that meets every
periodic orbit under small perturbations.
We bound the number of visits to these sections and estimate
the linear Poincar\'e flow.
These constructions and estimates hold in a common $C^1$ neighborhood.

\subsection{Hyperbolic singularities and periodic orbits}
For $Z\in\mathfrak X^1(M)$, let
$\operatorname{Sing}(Z)=\{x\in M:Z(x)=0\}$ be the singular set,
and let $\operatorname{spec}$ denote the complex spectrum
of a linear endomorphism.
A singularity $z\in\operatorname{Sing}(Z)$ is hyperbolic if
\begin{equation}\label{hysg}
 \operatorname{spec}\bigl(D\phi_1^Z(z)\bigr)
 \cap\{w\in\mathbb C:|w|=1\}=\emptyset.
\end{equation}
Since $D\phi_t^Z(z)=e^{tDZ(z)}$, this is equivalent to
$$
\operatorname{spec}\bigl(DZ(z)\bigr)\cap i\mathbb R=\emptyset.
$$
A periodic orbit $\gamma$ is hyperbolic if for any $x\in\gamma,$
\begin{equation}\label{hypr}
 \spec\bigl(B_\gamma(x)\bigr)
 \cap\{z\in\C:|z|=1\}=\emptyset,
\end{equation}
where $B_\gamma(x)$ is defined in~\eqref{lprm}.

In what follows, we assume that the vector fields have singularities.
The nonsingular case is simpler, since the neighborhoods of singularities
and the corresponding jet conditions can be omitted.

\begin{lemma}\label{lem:initial-field}
For every $r\in\mathbb{N}\cup\{\infty\}$,
real analytic vector fields with all singularities and
periodic orbits hyperbolic are dense in
$\mathfrak X^r(M)$ in the $C^r$ topology.
\end{lemma}

\begin{proof}
By Broer-Tangerman~\cite{BT}, analytic Kupka-Smale fields
are residual, hence dense, in a Baire analytic topology finer
than the induced $C^r$ topology.
Analytic approximation then gives their $C^r$ density
in $\mathfrak X^r(M)$.
\end{proof}

Fix an integer $r\ge1$, $X\in\mathfrak X^r(M)$, and $\varepsilon>0$.
Choose $Z_0$ as in Lemma~\ref{lem:initial-field} with
$$
\|Z_0-X\|_{C^r}<\frac{\varepsilon}{2}.
$$
It has finitely many singularities. At a singularity $z$ of $Z$,
condition~\eqref{hysg} is equivalent to a
$D\phi_t^Z(z)$-invariant splitting
$T_zM=E_z^s\oplus E_z^u$ with constants
$C\ge0$ and $\lambda>0$ such that
$$
\|D\phi_t^Z(z)|_{E_z^s}\|\le C\e^{-\lambda t},
 \quad
 \|D\phi_{-t}^Z(z)|_{E_z^u}\|\le C\e^{-\lambda t},
 \quad t\ge0.
$$
Either subspace may be trivial. For $U\subset M$, write
$\Inv(U,Z)=\{x\in U:\phi_t^Z(x)\in U\text{ for all }t\in\R\}$.

In what follows, the constants $c,C>0$ may vary from line
to line but are independent of the time bound and the
choice of orbit, unless otherwise stated.

\begin{lemma}\label{lem:isolation}
Let $Z_0\in\mathfrak X^1(M)$ have only hyperbolic singularities
with $\Sing(Z_0)=\{z_1,\ldots,z_m\}$.
There exist pairwise disjoint compact neighborhoods $U_\ell$
of $z_\ell$, a bounded $C^1$ neighborhood $\mathcal U$ of $Z_0$,
and constants $c,C>0$ such that, for every $Z\in\mathcal U$,
\begin{equation}\label{eq:isolation}
 \Sing(Z)=\{z_\ell(Z)\}_{\ell=1}^m,
 \quad \Inv(U_\ell,Z)=\{z_\ell(Z)\},
\end{equation}
where $z_\ell(Z)\in\operatorname{int}U_\ell$ is hyperbolic,
depends continuously on $Z$, and satisfies $z_\ell(Z_0)=z_\ell$.
Moreover,
\begin{equation}\label{eq:speed}
 c\,\dist(x,z_\ell(Z))\le |Z(x)|
 \le C\,\dist(x,z_\ell(Z)),\quad x\in U_\ell.
\end{equation}
$|Z(x)|$ is also uniformly bounded away from zero for
$Z\in\mathcal U$ and
$x\in M\setminus\bigcup_{\ell=1}^m\operatorname{int}U_\ell$.
\end{lemma}

\begin{proof}
The implicit function theorem gives hyperbolic continuations
$z_\ell(Z)$ depending continuously on $Z$.
Choose sufficiently small, pairwise disjoint compact
neighborhoods $U_\ell$ of $z_\ell$.
There is then a bounded $C^1$ neighborhood $\mathcal U$
of $Z_0$ such that, for every $Z\in\mathcal U$,
$z_\ell(Z)\in\operatorname{int}U_\ell$ and
$\Inv(U_\ell,Z)=\{z_\ell(Z)\}$ (see~\cite[\S4.5]{Wen}).

Choose $\eta>0$ with
$2\eta\le\min_\ell\smin(DZ_0(z_\ell))$.
After shrinking $U_\ell$ and $\mathcal U$,
coordinates centered at $z_\ell(Z)$ give
$Z(u)=DZ_0(z_\ell)u+g_{\ell,Z}(u)$, where
$g_{\ell,Z}(0)=0$ and $|g_{\ell,Z}(u)|\le\eta|u|$.
Thus
$$
\Bigl(\smin(DZ_0(z_\ell))-\eta\Bigr)|u|
\le |Z(u)|
\le\bigl(\|DZ_0(z_\ell)\|+\eta\bigr)|u|,
$$
which gives~\eqref{eq:speed} in the fixed coordinate charts.
Finally, the positive minimum of $|Z_0|$ outside the interiors
of the $U_\ell$ persists uniformly after shrinking $\mathcal U$,
excluding all other singularities and proving~\eqref{eq:isolation}.
\end{proof}

\subsection{Transverse sections}

Let $q=d-1$ denote the dimension of a transverse section, and
write $B^q(\rho)=\{y\in\R^q:|y|<\rho\}$ for $\rho>0$.

\begin{definition}[Flow box]
A flow box for a vector field $Z$ is a diffeomorphism
$\Phi:B^q(\rho)\times(-a,a)\to\Omega\subset M$
of the form
$\Phi(y,s)=\phi_s^Z(\sigma(y))$, where $a,\rho>0$
and $\sigma:B^q(\rho)\to M$ is an embedding transverse to $Z$.
The corresponding transverse section is $\sigma(B^q(\rho))$.
\end{definition}

Set $K=M\setminus\bigcup_{\ell=1}^m\operatorname{int}U_\ell$.
By~\eqref{eq:isolation}, every periodic orbit of
$Z\in\mathcal U$ meets $K$.
Choose finitely many flow boxes of $Z_0$ covering $K$
and take their transverse sections at $s=0$.
After shrinking $\mathcal U$ if necessary, these sections
remain transverse to every $Z\in\mathcal U$.

\begin{proposition}[Finite transverse sections]\label{thm:anchors}
There exist $J\ge1$, constants $r_0,a_*,c>0$, and
analytic embeddings $\sigma_i:B^q(4r_0)\to M$,
$1\le i\le J$, extending beyond $\overline{B^q(4r_0)}$.
Set $\Sigma_i=\sigma_i(B^q(4r_0))$,
$\Sigma_i^0=\sigma_i(\overline{B^q(r_0)})$, and
$\Sigma_i^1=\sigma_i(\overline{B^q(3r_0)})$.
For every $Z\in\mathcal U$, the following hold.
\begin{enumerate}
\item[\textup{(i)}]
Each $\Sigma_i$ is transverse to $Z$, with
$|\pi_xv|\ge c|v|$ for $x\in\Sigma_i$ and
$v\in T_x\Sigma_i$, where
$\pi_x:T_xM\to Z(x)^\perp$ is the orthogonal projection.
Also $\dist(\Sigma_i,\Sing(Z))\ge c$.

\item[\textup{(ii)}]
Every periodic orbit meets
$\sigma_i(B^q(\frac{r_0}{2} ))$ for some $i$.

\item[\textup{(iii)}]
For every $i$,
$\phi_t^Z(\Sigma_i^1)\cap\Sigma_i^1=\emptyset$
whenever $0<|t|<a_*$.
\end{enumerate}
Consequently, every orbit has at most
\begin{equation}\label{eq:visits}
 J\left(1+\frac{\tau}{a_*}\right)
\end{equation}
visits to the labeled sections $\Sigma_i^1$
in any interval of length $\tau\ge0$.
\end{proposition}

\begin{proof}
By the analytic flow box theorem and compactness of $K$,
choose $r_0,a_0>0$ and finitely many analytic flow boxes
of $Z_0$ disjoint from $\Sing(Z_0)$,
$$
\Phi_i^{Z_0}(y,s)=\phi_s^{Z_0}(\sigma_i(y)),
\quad (y,s)\in B^q(4r_0)\times(-4a_0,4a_0),
$$
with the charts extending beyond their closures and
$K\subset\bigcup_i\Phi_i^{Z_0}
(B^q(\frac{r_0}{4})\times(-\frac{a_0}{2},\frac{a_0}{2}))$.
By $C^1$ continuity of the flows, we may shrink
$\mathcal U$ so that the maps $\Phi_i^Z$ remain
embeddings and
$K\subset\bigcup_i\Phi_i^Z
(B^q(\frac{r_0}{2})\times(-a_0,a_0))$.
Since every periodic orbit meets $K$ by~\eqref{eq:isolation},
it also meets some $\sigma_i(B^q(\frac{r_0}{2}))$,
proving \textup{(ii)}.
Compactness and uniform transversality give \textup{(i)}.

For \textup{(iii)}, fix $0<a_*<\min\{1,4a_0\}$.
If $\phi_t^Z(\sigma_i(u))=\sigma_i(v)$ for $u,v\in\overline{B^q(3r_0)}$ and $|t|<a_*$, then
$\Phi_i^Z(u,t)=\Phi_i^Z(v,0)$. Injectivity of $\Phi_i^Z$
gives $t=0$.
Thus successive visits are separated by at least $a_*$,
giving at most $1+\frac{\tau}{a_*}$ visits in an interval
of length $\tau$.
Summing over all $i$ proves~\eqref{eq:visits}.
\end{proof}

Rescale the transverse coordinates so that $8r_0\le1$
without changing the section images. Set the disjoint union
$\mathcal S=\bigsqcup_{i=1}^J\Sigma_i^0$, with points
labeled by their sections. We have
$\Sigma_i^0\subset\operatorname{int}\Sigma_i^1
\subset\Sigma_i^1\subset\Sigma_i$,
where interiors are relative to $\Sigma_i$.
Every periodic orbit satisfies $\tau_\gamma\ge a_*$.
We now fix $\mathcal U$ and these sections.

Although the sections stay uniformly away from singularities,
orbit segments between section crossings may approach them
arbitrarily closely, with no uniform upper bound on transition
times. Fix $L\ge1$ such
that $2\sup_{Z\in\mathcal U}\|DZ\|_{C^0}\le L$.
It holds that
$\|D\phi_t^Z(x)\|\le\e^{\frac{L|t|}{2} }$ and
$\dist(\phi_t^Z(x),\phi_t^Z(y))
\le\e^{\frac{L|t|}{2} }\dist(x,y)$
for all $Z\in\mathcal U$, $x,y\in M$, and $t\in\R$.

\subsection{Linear Poincar\'e flow and return maps}
For $Z\in\mathcal U$ and $x\notin\Sing(Z)$, the
\emph{linear Poincar\'e flow} is
\begin{equation}\label{eq:linear-poincare}
 \Psi_t^Z(x)=
\left.\pi_{\phi_t^Z(x)}D\phi_t^Z(x)\right|_{\mathcal N_x}
 :\mathcal N_x\to\mathcal N_{\phi_t^Z(x)},
\end{equation}
where $\mathcal N_x$ and $\pi_x$ are as in \eqref{lprm}.
Since $D\phi_t^Z(x)Z(x)=Z(\phi_t^Z(x))$, we have
$\Psi_{s+t}^Z(x)=\Psi_t^Z(\phi_s^Z(x))\Psi_s^Z(x)$ and
$\Psi_t^Z(x)^{-1}=\Psi_{-t}^Z(\phi_t^Z(x))$.
For an extension of the linear Poincar\'e flow
over singularities, see Li, Gan and Wen~\cite{LGW}.

Let $\gamma$ be a periodic orbit of $Z$ and $x\in\gamma$.
The linear Poincar\'e return map defined in~\eqref{lprm}
satisfies $B_\gamma(x)=\Psi_{\tau_\gamma}^Z(x)$. For
$y=\phi_s^Z(x)$,
\begin{equation}\label{eq:basepoint-conjugacy}
B_\gamma(y)=\Psi_s^Z(x)B_\gamma(x)\Psi_s^Z(x)^{-1}.
\end{equation}
Hence the spectrum and $\det(I-B_\gamma(x))$ are independent
of $x\in\gamma$.
Moreover, a periodic orbit $\gamma$ is hyperbolic in the sense
of~\eqref{hypr} if and only if it admits a continuous
$D\phi_t^Z$-invariant splitting
$TM|_\gamma=E^s\oplus\R Z\oplus E^u$
such that, for all $x\in\gamma$ and $t\ge0$,
$\|D\phi_t^Z(x)|_{E_x^s}\|,\,
\|D\phi_{-t}^Z(x)|_{E_x^u}\|
\le C\e^{-\lambda t}$,
where the constants $C,\lambda>0$ may depend on $\gamma$.
Projection gives $\mathcal N_x^{s/u}=\pi_x(E_x^{s/u})$,
with $\mathcal N_x=\mathcal N_x^s\oplus\mathcal N_x^u$ and
$\Psi_t^Z(x)\mathcal N_x^{s/u}
=\mathcal N_{\phi_t^Z(x)}^{s/u}$.
The induced splitting of the normal bundle satisfies,
with the same $\lambda$ and possibly a larger $C$,
$$
\|\Psi_t^Z(x)|_{\mathcal N_x^s}\|,\,
\|\Psi_{-t}^Z(x)|_{\mathcal N_x^u}\|
\le C\e^{-\lambda t},\quad x\in\gamma,\; t\ge0.
$$
Conversely, such a normal splitting implies~\eqref{hypr}.
We write $\Psi_t(x)$ and $B_\gamma$ when $Z$ and the
base point are fixed, respectively.

\begin{remark}
Fix $Z\in\mathcal U$, $x\notin\Sing(Z)$ and $t\in\R$, and set
$y=\phi_t^Z(x)$. In Riemannian exponential coordinates, the
\emph{sectional Poincar\'e map} is given near $0\in\mathcal N_x$ by
\begin{equation}\label{eq:normal-sectional-map}
 P_{x,t}(v)=\exp_y^{-1}
 \bigl(\phi_{t+\theta_{x,t}(v)}^Z(\exp_xv)\bigr)\in\mathcal N_y,
\end{equation}
where the time correction $\theta_{x,t}(v)$ is uniquely determined
near zero by this condition and $\theta_{x,t}(0)=0$.
We have $D_0P_{x,t}=\Psi_t^Z(x)$ (see~\cite[Lemma~2.2]{GY}).
Rescaling the initial and terminal normal coordinates by their
respective flow speeds gives the map
$u\mapsto P_{x,t}(|Z(x)|u)/|Z(y)|$, whose derivative at zero is
$\bigl(|Z(x)|/|Z(y)|\bigr)\Psi_t^Z(x)$
(see~\cite[\S2.2]{GY} and~\cite[\S5.1]{CY}).
Over a full period, the speed factors cancel, leaving
$B_\gamma(x)$ unchanged.
\end{remark}

\begin{lemma}\label{lem:poincare-bounds}
For every $Z\in\mathcal U$, $x\notin\Sing(Z)$ and $t\in\R$,
\begin{equation}\label{eq:normal-bounds}
\max\left\{\|\Psi_t^Z(x)\|,\|\Psi_t^Z(x)^{-1}\|\right\}\le\e^{L|t|},
 \quad
 \e^{-L|t|}\le\frac{|Z(\phi_t^Z(x))|}{|Z(x)|}\le\e^{L|t|}.
\end{equation}
\end{lemma}

\begin{proof}
Put $y=\phi_t^Z(x)$. Orthogonal projection, together with
$\Psi_t^Z(x)^{-1}=\Psi_{-t}^Z(y)$,
$D\phi_t^Z(x)Z(x)=Z(y)$, and
$\|D\phi_{\pm t}^Z\|\le\e^{\frac{L|t|}{2} }$, gives
$$
\|\Psi_t^Z(x)\|,\ \|\Psi_t^Z(x)^{-1}\|
\le\e^{\frac{L|t|}{2}},\quad
\e^{-\frac{L|t|}{2}}\le\frac{|Z(y)|}{|Z(x)|}
\le\e^{\frac{L|t|}{2}},
$$
proving \eqref{eq:normal-bounds}.
\end{proof}

\section{Return maps and perturbation estimates}\label{sec:returns}

Section \ref{sec:geometry} provides a fixed family of transverse sections
$\{\Sigma_i\}_{i=1}^J$ for all nearby vector fields.
In this section, after fixing the section label $i$, the time
label $t$, and the base point of a reference return, we choose
a sufficiently small domain of initial points in the section.
For all vector fields sufficiently close to the reference field,
the corresponding local Poincar\'e maps with the same labels
$(i,t)$ are defined on this common domain and satisfy uniform
derivative bounds and comparison estimates.

\subsection{Uniform return estimates}\label{sub:3.1}

Retain the integer $r\ge1$, the analytic field $Z_0$, and its
bounded $C^1$ neighborhood $\mathcal U$ from Section~\ref{sec:geometry}.
Choose an integer $k_*\ge\max\{8,r+4\}$ and
$B_*>2+\|Z_0\|_{C^{k_*}}$, and set
$$
\mathcal U_*=\{Z\in\mathcal U\cap\mathfrak X^{k_*}(M):
\|Z\|_{C^{k_*}}\le B_*\}.
$$
Take a sufficiently small $C^{k_*+2}$ ball
$\mathcal V_*$ around $Z_0$ so that its fields stay a fixed
positive $C^1$ distance from the complement of $\mathcal U$ and satisfy
$\|Z\|_{C^{k_*}}<B_*-1$.
Then a sufficiently small $C^{k_*}$ perturbation of any field
in $\mathcal V_*$ remains in $\mathcal U_*$, with a size bound
independent of the field.
We use $\mathcal U_*$ for uniform comparison estimates
and $\mathcal V_*$ for perturbations in flow box coordinates.

By Proposition~\ref{thm:anchors}, there are fixed analytic embeddings
$\sigma_i:B^q(4r_0)\to M$, $1\le i\le J$. The sections
$\Sigma_i=\sigma_i(B^q(4r_0))$ are uniformly transverse to every
$Z\in\mathcal U$. Distinct visits of an orbit to the same core
$\Sigma_i^1=\sigma_i(\overline{B^q(3r_0)})$
are separated by at least $a_*>0$.

Choose $a>0$ sufficiently small that
\begin{equation}\label{eq:time-buffers}
 0<a<\min\left\{\frac{a_*}{100},\frac{1}{100}\right\},\quad t_*=\frac{a_*}{4},
\end{equation}
and that $\Phi_i^Z(y,s)=\phi_s^Z(\sigma_i(y))$ is an embedding for
$y\in B^q(4r_0)$, $|s|<4a$, and $Z\in\mathcal U_*$.
These maps $\Phi_i^Z$ and their inverses have uniform $C^{k_*}$ bounds on
fixed smaller domains, by the uniform transverse angle and the
short time flow estimates. For $Z\in\mathcal V_*$ the bounds
also hold through order $k_*+2$. The inverse function theorem
gives the same regularity for the inverse charts.
In particular, $4a<a_*$ and $2a<t_*$.

\begin{definition}[Local return map]\label{local return}
Fix $Z\in\mathcal U_*$, a section $\Sigma_i$, and a reference time
$t\ge \frac{t_*}{2} $. For $u\in B^q(2r_0)$ such that
\[
\phi_t^Z(\sigma_i(u))=\Phi_i^Z(y,s),
\quad (y,s)\in B^q\left(\frac{5r_0}{2}\right)\times(-a,a),
\]
define the local return map and its return time function by
$P_{i,t}^Z(u)=y$ and $\tau_{i,t}^Z(u)=t-s$. Then
\begin{equation}\label{actual point}
\phi_{\tau_{i,t}^Z(u)}^Z(\sigma_i(u))=\sigma_i(P_{i,t}^Z(u)),
\quad |\tau_{i,t}^Z(u)-t|<a.
\end{equation}
\end{definition}

\begin{remark}\label{Rm3.2}
\begin{itemize*}[itemjoin=\newline]
\item[(1)] Since $2a<a_*$,
the orbit from
$\sigma_i(u)$ crosses $\Sigma_i^1$ at most once in $(t-a,t+a)$.
 \item[(2)]The coordinate $s$ is the signed time from
$\phi_{\tau_{i,t}^Z(u)}^Z(\sigma_i(u))$ to $\phi_t^Z(\sigma_i(u))$. If $s<0$, the selected crossing occurs after $t$. And $\tau_{i,t}^Z(u)$ is positive since $\frac{t_*}{2} >a$.
 \item[(3)]If another reference time $t'\ge \frac{t_*}{2}$ satisfies
$|t'-\tau_{i,t}^Z(u)|<a$, the two reference times $t,\,t'$ give the same local return
map and return time function near $u$.
\end{itemize*}
\end{remark}

A return defined above is \emph{admissible} if
$u\in\overline{B^q(r_0)},$
$P_{i,t}^Z(u)\in B^q(\frac{3r_0}{2})$ and 
$|\tau_{i,t}^Z(u)-t|\le \frac{a}{4} $.
The \emph{enlarged admissibility conditions} are
$|u|\le \frac{3r_0}{2},$ $|P_{i,t}^Z(u)|\le 2r_0,$ and $|\tau_{i,t}^Z(u)-t|\le \frac{a}{2}.$

\begin{lemma}\label{lem:section-normal}
For $u\in B^q(4r_0)$, put $x=\sigma_i(u)$.
The linear map
$J_i^Z(u)=\pi_xD\sigma_i(u):\R^q\to\mathcal N_x$
is an isomorphism. Both $J_i^Z(u)$ and its inverse are uniformly
bounded whenever $x\in\Sigma_i^1$.

If $P=P_{i,t}^Z$ and $\tau=\tau_{i,t}^Z$, then, for every $u$
in the domain of $P$,
\begin{equation}\label{eq:section-normal}
J_i^Z(P(u))DP(u)=\Psi_{\tau(u)}^Z(\sigma_i(u))J_i^Z(u).
\end{equation}
\end{lemma}
At a fixed point $u$, by $J_i^Z(P(u))=J_i^Z(u)$, we have
$$
DP(u)=J_i^Z(u)^{-1}\Psi_{\tau(u)}^Z(\sigma_i(u))
J_i^Z(u).
$$
This is a conjugacy between the section derivative and the normal return map.

\begin{proof}
Since $\sigma_i$ is an embedding,
$D\sigma_i(u):\mathbb R^q\rightarrow T_x\Sigma_i$
is an isomorphism. Transversality makes $J_i^Z(u)$
an isomorphism as well. Uniform transversality and compactness
of the finitely many section cores $\Sigma_i^1$ bound both $J_i^Z(u)$
and its inverse.

Put $y=\sigma_i(P(u))$.
Differentiating~\eqref{actual point} in an arbitrary
direction $v\in\mathbb R^q$ gives
$$
 D\sigma_i(P(u))DP(u)v
 =D\phi_{\tau(u)}^Z(x)D\sigma_i(u)v
  +D\tau(u)v\,Z(y).
$$
Here $D\tau(u)v$ is the directional derivative of $\tau$ in direction $v$.
Since $D\phi_{\tau(u)}^Z(x)Z(x)=Z(y)$
and $\pi_yZ(y)=0$, we have
$
\pi_yD\phi_{\tau(u)}^Z(x)
=\pi_yD\phi_{\tau(u)}^Z(x)\pi_x. 
$ Applying $\pi_y$ eliminates the last term.
Thus
$$
J_i^Z(P(u))DP(u)v=\pi_yD\phi_{\tau(u)}^Z(x)D\sigma_i(u)v=\pi_yD\phi_{\tau(u)}^Z(x)\pi_xD\sigma_i(u)v\\
 =\Psi_{\tau(u)}^Z(x)J_i^Z(u)v.
$$
Since $v$ is arbitrary, this proves~\eqref{eq:section-normal}.
\end{proof}

Although an orbit segment between two section crossings
may pass arbitrarily close to a singularity, the return
map estimates below require a uniform lower bound on
the flow speed only at the crossings. This bound follows
from Lemma~\ref{lem:isolation} and Proposition~\ref{thm:anchors} (i).
For $T\geq1$, set $K_T=K_0\e^{K_0(T+1)}\geq2$,
with $K_0$ sufficiently large so that all relevant
finite time estimates up to time $T+3$ are bounded
by fixed powers of $K_T$. This time interval covers
all reference times $t\in[\frac{t_*}{2} ,T+1]$ and the
corresponding actual return times $\tau_{i,t}^Z(u)$, since
$|\tau_{i,t}^Z(u)-t|<a$.

\begin{lemma}[Uniform return estimates]\label{lem:return}
There are constants $c,C>0$ such that the following holds for $T\ge1$.
Let $Z,W\in\mathcal U_*$ with $\norm{Z-W}_{C^2}\le cK_T^{-C}$,
$x=\sigma_i(u)\in\mathcal S$, and $t_*\le t\le T$.
If $\dist(\phi_t^Z(x),x)\le cK_T^{-C}$, then the local maps
$P_{i,t}^Z,P_{i,t}^W$ and their return times are uniquely defined
on the ball  $B(u,K_T^{-C})=\{v\in\R^q:|v-u|<K_T^{-C}\}$
and satisfy 
\begin{align}
 |P_{i,t}^Z(u)-u|+|\tau_{i,t}^Z(u)-t|
 &\le C\dist(\phi_t^Z(x),x),\label{eq:residual}\\
 \norm{P_{i,t}^Z}_{C^2}
 +\sup\norm{(DP_{i,t}^Z)^{-1}}
 +\norm{\tau_{i,t}^Z}_{C^2}
 &\le K_T^C,\label{eq:mapbound}\\
 \norm{P_{i,t}^Z-P_{i,t}^W}_{C^1}
 &\le K_T^C\norm{Z-W}_{C^2}.\label{eq:mapcomparison}
\end{align}
\end{lemma}

\begin{proof}
\emph{(1) Derivative bounds for the flow.}
Recall that $M$ is embedded in $\R^N$.
A tubular projection and a smooth cutoff equal to one
near $M$ give a linear extension of vector fields to
$\R^N$, bounded in $C^j$ for $0\le j\le k_*$.
Increasing $L$ if necessary, we may assume that
$2\sup_{Z\in\mathcal U}\|DZ\|_{C^0(\R^N)}\le L$.

Set $z(t)=\phi_t^Z(x)$,
$F_1(t)=D_x\phi_t^Z(x)$, and $F_2(t)=D_x^2\phi_t^Z(x)$.
The first two variational equations are
\begin{align*}
 \frac{\rd F_1}{\rd t}
 &=DZ(z)F_1, & F_1(0)&=I,\\
 \frac{\rd F_2}{\rd t}
 &=DZ(z)F_2+D^2Z(z)[F_1,F_1],
 & F_2(0)&=0.
\end{align*}
Here $D^2Z(z)[F_1,F_1]$ is the bilinear map whose value
on $h,k\in\R^N$ is $D^2Z(z)[F_1h,F_1k]$.
The uniform bound $\|DZ\|\le L$ and Gronwall's inequality
give $\|F_1(t)\|\le\e^{Lt}$ for $t\ge0$.
Since $\|D^2Z\|\le B_2$ uniformly for $Z\in\mathcal U_*$,
we have $\|D^2Z(z)[F_1,F_1]\|\le B_2\e^{2Lt}$.
Thus
$$
 \|F_2(t)\|
 \le B_2\int_0^t\e^{L(t-s)}\e^{2Ls}\,\rd s
 =\frac{B_2}{L}(\e^{2Lt}-\e^{Lt})
 \le C_2\e^{2Lt}.
$$
For $3\le j\le k_*-1$, the derivatives
$F_j(t)=D_x^j\phi_t^Z(x)$ satisfy
$F_j'=DZ(z)F_j+R_j$, with $F_j(0)=0$,
where $R_j$ is a finite sum of terms involving lower
order derivatives of the flow and derivatives of $Z$.
The uniform $C^{k_*}$ bound, Gronwall's inequality, and
induction give $\|D^j\phi_t^Z\|\le C_j\e^{C_jt}$
for $t\ge0$ and $1\le j\le k_*-1$.
Applying the same argument to $-Z$ covers negative times.

\par\smallskip
\needspace{3\baselineskip}
\noindent
\emph{(2) A common domain for return maps.}
Since $x=\Phi_i^Z(u,0)$ with $|u|\leq r_0$, the uniform
Lipschitz bounds for $(\Phi_i^Z)^{-1}$ imply that the
enlarged admissibility conditions hold whenever
$\dist(\phi_t^Z(x),x)$ is sufficiently small.
Under the enlarged admissibility conditions, $u$ and
$\phi_t^Z(x)$ remain a fixed positive distance from the
boundaries of $B^q(2r_0)$ and
$\Phi_i^Z(B^q(\frac{5r_0}{2})\times(-a,a))$, respectively.
By part~(1) and the uniform $C^1$ bounds for $\sigma_i$,
$$
\dist\bigl(\phi_t^Z(\sigma_i(v)),
           \phi_t^Z(\sigma_i(u))\bigr)
\leq C_0 e^{Lt}|v-u|.
$$
Thus, for sufficiently large $C$, Definition~3.1
ensures that $P:=P_{i,t}^Z$ and $\tau_{i,t}^Z$
are uniquely defined on $B(u,K_T^{-C})$.

\par\smallskip
\needspace{3\baselineskip}
\noindent
\emph{(3) Return time and derivative estimates.}

Write $\tau=\tau_{i,t}^Z$. By part~(2),
$
 (P(v),t-\tau(v))
 =(\Phi_i^Z)^{-1}\bigl(\phi_t^Z(\sigma_i(v))\bigr).
$
Since $(\Phi_i^Z)^{-1}(x)=(u,0)$, the uniform Lipschitz
bound for $(\Phi_i^Z)^{-1}$ gives~\eqref{eq:residual}
at $v=u$.
By part~(1), the uniform $C^2$ bounds for $\sigma_i$
and $(\Phi_i^Z)^{-1}$, and the chain rule,
$\|P\|_{C^2}+\|t-\tau\|_{C^2}\le K_T^C$.
Since $t\le T+1$, we also have
$\|\tau\|_{C^2}\le K_T^C$ after increasing $C$.

Moreover, \eqref{eq:section-normal} gives
$$
 (DP(v))^{-1}
 =J_i^Z(v)^{-1}
   \Psi_{-\tau(v)}^Z(\sigma_i(P(v)))J_i^Z(P(v)).
$$
The uniform bounds for $J_i^Z$ and its inverse,
together with~\eqref{eq:normal-bounds} and
$|\tau(v)-t|<a$, yield
$\|(DP(v))^{-1}\|\le C\e^{L|\tau(v)|}\le K_T^C$.
This proves~\eqref{eq:mapbound}.

\par\smallskip
\needspace{3\baselineskip}
\noindent
\emph{(4) Comparison under perturbations.}

It remains to prove~\eqref{eq:mapcomparison}.
Put $\varepsilon=\|Z-W\|_{C^2}\le cK_T^{-C}$.
The flow and first variational equations, together with
Gronwall's inequality, give
\begin{equation}\label{eq:flowequation}
 \|\phi_t^Z-\phi_t^W\|_{C^1}
 \le C\e^{CT}\varepsilon,\quad
 \|D\phi_t^V\|_{C^0}\le C\e^{CT},
 \quad V=Z,\,W.
\end{equation}
The flow estimates over the fixed time interval of the
flow boxes give
$\|\Phi_i^Z-\Phi_i^W\|_{C^1}\le C\varepsilon$.
Together with the uniform $C^2$ bounds for the flow box
maps and their inverses, this yields
$
\|(\Phi_i^Z)^{-1}-(\Phi_i^W)^{-1}\|_{C^1}
\leq C\varepsilon
$
on a common neighborhood of the two terminal points
$\phi_t^Z(x)$ and $\phi_t^W(x)$.
By part~(2) and~\eqref{eq:flowequation},
$\phi_t^Z(\sigma_i(v))$ and $\phi_t^W(\sigma_i(v))$
remain in this neighborhood for $v\in B(u,K_T^{-C})$,
after decreasing the constant $c$ in the perturbation
bound $cK_T^{-C}$ and increasing $C$.

For $V=Z,W$, the return map $P_{i,t}^V$ is the
section coordinate component of
$(\Phi_i^V)^{-1}\circ\phi_t^V\circ\sigma_i$.
The uniform bounds for the inverse flow box maps,
together with~\eqref{eq:flowequation} and the chain rule, give
$$
 \|P_{i,t}^Z-P_{i,t}^W\|_{C^0}\le C\e^{CT}\varepsilon,
 \quad
 \|DP_{i,t}^Z-DP_{i,t}^W\|_{C^0}\le C\e^{CT}\varepsilon.
$$
Since $C\e^{CT}\le K_T^C$ after increasing $C$,
this proves~\eqref{eq:mapcomparison}.
\end{proof}

\begin{remark}\label{Rm3.5}
The domain, derivative, and comparison estimates also hold
under the enlarged admissibility conditions for
$t\in[\frac{t_*}{2},T+1]$, under the same bound on
$\|Z-W\|_{C^2}$.
\end{remark}

\subsection{Near return hyperbolicity}
We aim to count hyperbolic periodic orbits.
However, controlling the hyperbolic periodic orbits already present is not enough: a
later perturbation may close a nearby orbit segment.  We retain a
closing threshold together with a transverse hyperbolicity bound,
so that these new returns are covered by the same estimate.
We formulate a near return hyperbolicity condition.
\begin{definition}[Near return hyperbolicity]\label{def:certificate}
Let $Z\in\mathcal U_*$, $T\ge1$, and $0<\delta,\gamma\le1$
with $\delta\le cK_T^{-C}$, where $c,C$ are
as in Lemma~\ref{lem:return}.
We write $\HH_Z(T,\delta,\gamma)$ if, for every point
$x=\sigma_i(u)\in\mathcal S$ and every reference time
$t\in[t_*,T]$,
$$
\dist(\phi_t^Z(x),x)\le\delta
 \quad\Longrightarrow\quad
 \hsv(DP_{i,t}^Z(u))\ge\gamma.
$$
\end{definition}

We call $\dist(\phi_t^Z(x),x)$ \textit{the closing error
of the flow} and $\delta$ the corresponding closing
threshold. \textit{The transverse closing error} is
$|P_{i,t}^Z(u)-u|$.

\begin{remark}
\begin{itemize*}[itemjoin=\newline]
\item[(1)] By Lemma~\ref{lem:return},
$\dist(\phi_t^Z(x),x)\le\delta\le cK_T^{-C}$
ensures that the local return map
$P_{i,t}^Z$ is defined.

\item[(2)]Although $t\leq T$, the actual return time $\tau_{i,t}^Z(u)$ may exceed $T$.

\item[(3)]Since the initial and terminal normal spaces of a near
return need not coincide, we consider the derivative
$DP_{i,t}^Z(u)$ in the fixed section coordinates.
For an exact return, i.e., $P_{i,t}^Z(u)=u$,
Lemma~\ref{lem:section-normal} shows that
$DP_{i,t}^Z(u)$ is conjugate to
$\Psi_{\tau_{i,t}^Z(u)}^Z(\sigma_i(u))$
and hence has the same spectrum.
\end{itemize*}
\end{remark}

We state the perturbation and conjugacy estimates for $\hsv$
(see also~\cite[(1.6)]{KH}).
\begin{lemma}\label{lem:hsv}
For complex $q\times q$ matrices $A,B$ and an invertible matrix $S$,
\begin{align}
 |\hsv(A)-\hsv(B)|&\le\|A-B\|,\label{eq:hsv-lipschitz}\\
 \hsv(SAS^{-1})&\ge
       \frac{\hsv(A)}{\|S\|\,\|S^{-1}\|}.
       \label{eq:hsv-conjugacy}
\end{align}
Moreover, $\hsv(A)>0$ if and only if $A$ has no eigenvalue on the unit circle.
\end{lemma}
\begin{proof}
For every $|z|=1$, the variational characterization of the smallest
singular value gives
$$
 \smin(A-zI)\ge\smin(B-zI)-\|A-B\|
             \ge\hsv(B)-\|A-B\|.
$$
The minimum over $|z|=1$, followed by interchanging $A$ and $B$,
proves~\eqref{eq:hsv-lipschitz}.

Since $SAS^{-1}-zI=S(A-zI)S^{-1}$, every unit vector $v$ satisfies
$$
|(SAS^{-1}-zI)v|
\ge\frac{|(A-zI)S^{-1}v|}{\|S^{-1}\|}
\ge\frac{\smin(A-zI)|S^{-1}v|}{\|S^{-1}\|}
\ge\frac{\smin(A-zI)}{\|S\|\,\|S^{-1}\|}.
$$
The minima over $|v|=1$ and $|z|=1$ give~\eqref{eq:hsv-conjugacy}.
For fixed $|z|=1$, $\smin(A-zI)>0$ exactly when $z$ is not
an eigenvalue of $A$. Continuity and compactness of the unit circle
therefore give $\hsv(A)>0$ exactly when $A$ has no eigenvalue of modulus one.
\end{proof}

By Lemma~\ref{lem:hsv}, $\hsv$ characterizes transverse
hyperbolicity and is Lipschitz continuous under
perturbations.
At an exact return,
 the uniform bounds on $J_i^Z(u)$
and its inverse in Lemma~\ref{lem:section-normal} and
\eqref{eq:hsv-conjugacy} compare the section and normal
$\hsv$ bounds up to one fixed multiplicative constant.

The next theorem shows that near return hyperbolicity
up to time $T\ge 1$ persists under sufficiently small
perturbations. The perturbation bound controls changes
in both the closing error of the flow and the derivative
of the local return map.

\begin{theorem}[Persistence of near return hyperbolicity]\label{thm:freeze}
There exist constants $c,C>0$ such that
the following holds for every
$Z,W\in\mathcal U_*$ and $T\geq1$. If $\HH_Z(T,\delta,\gamma)$ holds and
\begin{equation}\label{eq:freeze}
 \norm{W-Z}_{C^2}\le c\e^{-CT}\min\{\delta,\gamma\},
\end{equation}
then $\HH_W(T,\frac{\delta}{2} ,\frac{\gamma}{2} )$ holds.
\end{theorem}
\begin{proof}
Let $x=\sigma_i(u)\in\mathcal S$ and $t\in[t_*,T]$ satisfy
$\dist(\phi_t^W(x),x)\le\frac{\delta}{2}$.
Choose $C_0\ge1$ sufficiently large for both \eqref{eq:mapcomparison} and 
\eqref{eq:flowequation}.
By~\eqref{eq:flowequation},
$$
 \dist(\phi_t^Z(x),x)
 \le\dist(\phi_t^W(x),x)
      +C_0\e^{C_0T}\norm{Z-W}_{C^2}.
$$
Choose $c$ small and $C$ large in~\eqref{eq:freeze} so that
the last term is at most $\frac{1}{2}\min\{\delta,\gamma\}$.
Then $\dist(\phi_t^Z(x),x)\le\delta$, and
$\HH_Z(T,\delta,\gamma)$ gives
$\hsv(DP_{i,t}^Z(u))\ge\gamma$.
By Lemma~\ref{lem:return}, $P_{i,t}^Z$ and $P_{i,t}^W$
are defined on a common neighborhood of $u$.
Hence~\eqref{eq:mapcomparison} and~\eqref{eq:hsv-lipschitz}
give
$$
\hsv(DP_{i,t}^W(u))
\ge\hsv(DP_{i,t}^Z(u))
  -\norm{DP_{i,t}^W(u)-DP_{i,t}^Z(u)}
\ge\gamma-C_0\e^{C_0T}\norm{Z-W}_{C^2}
  \ge\frac{\gamma}{2}.
$$
Thus, $\HH_W(T,\frac{\delta}{2},\frac{\gamma}{2})$ holds.
\end{proof}

\begin{example}[The role of the closing threshold]\label{ex:freeze}
On $\T^2=(\R/2\pi\mathbb Z)^2$, let
$X_\epsilon=(1,\epsilon+1-\cos y)$, where $0<\epsilon<1$.
For the flow generated by $X_\epsilon$,
$\frac{\rd y}{\rd t} =\epsilon+1-\cos y>0$,
so every periodic orbit has period at least
$$
 L_\epsilon=\int_{-\pi}^{\pi}\frac{\rd y}{\epsilon+1-\cos y}
 =\frac{2\pi}{\sqrt{\epsilon(\epsilon+2)}}
 \to\infty
 \quad\text{as}\;\;\;\epsilon\to0.
$$
Thus, for any fixed $T>2\pi$, there are no periodic orbits
of period at most $T$ when $\epsilon$ is sufficiently small.

Nevertheless, $X_\epsilon$ converges in $C^\infty$ to
$Y=(1,1-\cos y)$, which has a periodic orbit $y(t,0)=0$
of least period $2\pi$. The derivative of its Poincar\'e
return map is $\exp(2\pi\sin 0)=1$, so the orbit is
nonhyperbolic.

\end{example}

This example shows that arbitrarily small perturbations
can create a nonhyperbolic periodic orbit, even when
there are no short periodic orbits. In Theorem~\ref{thm:freeze}, the dependence of the
perturbation bound on $\delta$ ensures that each new
periodic return in the prescribed time interval
corresponds to a near return covered by the original
hyperbolicity estimate.

\section{Short return reduction}\label{sec:repeat}
In this section, we classify the returns as ``terminally $h$-simple''
or ``terminally non-$h$-simple'' according to the distance from
{\em the terminal point} to the intermediate crossings of the same
section. For a terminally non-$h$-simple return with sufficiently
small  $h$ and transverse closing error, an
intermediate crossing near the terminal point yields a short near
return at the initial point.

Next, using the hyperbolicity bound for the short return,
we obtain a common fixed point of the two return maps
in a small ball about the initial point. Then we use $C^2$ estimates
to control how the derivatives vary between the fixed point and the
initial point, thereby obtaining a quantitative
hyperbolicity bound for the long return.
Sections~\ref{sec:hermite}--\ref{sec:analytic} study the terminally
$h$-simple returns.

Fix $Z\in\mathcal U_*$ and write $\phi_t=\phi_t^Z$.
All local maps use the domains of Section~\ref{sec:returns},
with time corrections smaller than $a$. We compare maps in the
same section coordinates, centered at their common initial point.
Recall that $4a<a_*$ and $2a<t_*$.

\subsection{Short   returns}
To reduce long returns to shorter ones, we first distinguish
returns according to the separation of the terminal point
from intermediate section crossings.

\begin{definition}[Terminal simplicity]\label{def:simplicity}
Let $p>0$, $x\in\Sigma_i^1$, and
$x_p=\phi_p(x)\in\Sigma_i^1$.
For $h>0$, this return is \emph{terminally $h$-simple} if
$$
 |x_{t_j}-x_p|\ge h
 \quad\text{for every }x_{t_j}=\phi_{t_j}(x)\in\Sigma_i^1
 \text{ with }0<t_j<p.
$$
Otherwise, the return is \emph{terminally non-$h$-simple}.
Here $|x_{t_j}-x_p|$ denotes Euclidean distance in the fixed section
coordinates, uniformly comparable to Riemannian distance on these
domains.
\end{definition}
We call these returns separated and nonseparated, respectively,
at scale $h$.

\begin{lemma}\label{lem:short-extraction}
Fix a small $\epsilon>0$. Let $x\in\Sigma_i^0$ and $0<p\le T$, with
$x_p=\phi_p(x)\in\sigma_i(B^q(\frac{3r_0}{2}))$
and $|x_p-x|\le\epsilon$.
For any $x_{t_j}=\phi_{t_j}(x)\in\Sigma_i^1$
with $0<t_j<p$ and $|x_{t_j}-x_p|<h$, the time
$s:=\min\{t_j,p-t_j\}$ satisfies
$a_*\le s\le\frac{p}{2}$ and
\begin{equation}\label{eq:samebase}
 \dist(\phi_s(x),x)\le C\e^{LT}(h+\epsilon)+C\epsilon.
\end{equation}
\end{lemma}
\begin{proof}
The section crossings at times $0,t_j,p$ all lie in $\Sigma_i^1$.
Proposition~\ref{thm:anchors} gives $t_j,p-t_j\ge a_*>t_*$.
If $t_j\le \frac{p}{2}$, take $s=t_j$ and use
$\dist(\phi_s(x),x)\le C(h+\epsilon)$.
Otherwise, $s=p-t_j$ and $\phi_s(x_{t_j})=x_p$, so
$$
 \dist(\phi_s(x),x)
 \le \dist(\phi_s(x),\phi_s(x_{t_j}))+\dist(x_p,x)
 \le\e^{Ls}\dist(x,x_{t_j})+C\epsilon
 \le C\e^{LT}(h+\epsilon)+C\epsilon.
$$
This proves~\eqref{eq:samebase}.
\end{proof}

\subsection{Common periodic points and hyperbolicity}
\begin{theorem}[Common periodic point]\label{thm:repeat}
There exist constants $c,C>0$ such that the following
holds for every $Z\in\mathcal U_*$ and $T\geq1$.
Let $P_s,P_p$ be the local maps of two admissible
returns to the same regular section,
based at $0$, with  reference times $s,p$ satisfying $t_*\leq s\leq \frac{p}{2}$ and $p\leq T$.
Suppose $\hsv(DP_s(0))\ge\gamma$, where $0<\gamma\le1$.
The condition
\begin{equation}\label{eq:repeat-small}
  |P_s(0)|,\ |P_p(0)|\le u\le c\e^{-CT}\gamma^{q+2}
\end{equation}
implies the existence of a common fixed point $y$ with
\begin{equation}\label{eq:commonpoint}
  P_s(y)=P_p(y)=y,\quad |y|\le\frac{2u}{\gamma},
\end{equation}
and
\begin{equation}\label{eq:repeat-hyper}
  \hsv(DP_p(0))\ge c\e^{-CT}\gamma^q.
\end{equation}
\end{theorem}
We first establish two  estimates,
one for fixed points and the other for matrix powers.

\begin{lemma}[Quantitative fixed point estimate]\label{lem:newton}
Let $P:B(0,r)\to\R^q$ be $C^2$, with $|P(0)|\le u$,
$\smin(DP(0)-I)\ge\gamma>0$, and $\norm{D^2P}\le K$, where $K>0$.
If $\frac{2u}{\gamma}<\frac{r}{2}$ and $u\le \frac{\gamma^2}{16K}$, then $P$ has a fixed
point $y$ with $|y|\le \frac{2u}{\gamma}$, unique in
$B(0,\min\{\frac{r}{2},\frac{\gamma}{8K}\})$.
\end{lemma}
\begin{proof}
Consider $G(z)=z-(DP(0)-I)^{-1}(P(z)-z)$ on the
closed ball $\overline B(0,\min\{\frac r2,\frac{\gamma}{8K}\})$.
Since $\norm{(DP(0)-I)^{-1}}\le\gamma^{-1}$, we have
$$
\norm{DG(z)}
\le\gamma^{-1}\norm{DP(z)-DP(0)}
\le\gamma^{-1}K|z|\le\frac18.
$$
By the assumptions on $u$,
$|G(0)|\le\frac u\gamma
\le\frac12\min\{\frac r2,\frac{\gamma}{8K}\}$.
Hence
$|G(z)|\le |G(0)|+\frac18|z|
\le\frac58\min\{\frac r2,\frac{\gamma}{8K}\}$.
Thus $G$ maps the closed ball into its interior
and is a contraction there.
Its unique fixed point $y$ satisfies
$|y|\le\frac u\gamma+\frac18|y|$,
so $|y|\le\frac{8u}{7\gamma}\le\frac{2u}{\gamma}$.
Since $G$ and $P$ have the same fixed points,
the conclusion follows.
\end{proof}

At a common periodic point, the two derivatives are powers of the
return matrix over the least period. The following estimate compares
these powers.

\begin{lemma}\label{lem:hsv-powers}
For a complex $q\times q$ matrix $A$,
\begin{equation}\label{eq:hsv-radial}
 \frac{\bigl(\min_{\lambda\in\spec A}\bigl||\lambda|-1\bigr|\bigr)^q}{(1+\|A\|)^{q-1}}
 \le\hsv(A)\le\min_{\lambda\in\spec A}\bigl||\lambda|-1\bigr|.
\end{equation}
Consequently, for integers $m\ge k\ge1$,
\begin{equation}\label{eq:hsv-powers}
 \hsv(A^m)\ge\frac{\hsv(A^k)^q}{(1+\|A^m\|)^{q-1}}.
\end{equation}
\end{lemma}
\begin{proof}
If $Av=\lambda v$ and $|v|=1$, choose $z=\frac{\lambda}{|\lambda|}$
for $\lambda\ne0$ and $z=1$ for $\lambda=0$. Then
$\hsv(A)\le|(A-zI)v|=\bigl||\lambda|-1\bigr|$.
For $|z|=1$, the inequality
$|\lambda-z|\ge\bigl||\lambda|-1\bigr|$ for each eigenvalue
$\lambda$ of $A$ gives
$$
|\det(A-zI)|\ge
       \bigl(\min_{\lambda\in\spec A}\bigl||\lambda|-1\bigr|\bigr)^q.
$$
Every singular value of $A-zI$ is at most $1+\|A\|$.
Dividing this determinant bound by the upper bound for the largest
$q-1$ singular values proves the lower inequality
in~\eqref{eq:hsv-radial}.

Apply the upper inequality to $A^k$. For each $\lambda\in\spec A$,
$\bigl||\lambda|^k-1\bigr|\ge\hsv(A^k)$. Since
$|r^m-1|\ge|r^k-1|$ for $r\ge0$ and $m\ge k$, spectral mapping yields
$$
\min_{\mu\in\spec A^m}\bigl||\mu|-1\bigr|\ge\hsv(A^k).
$$
The lower inequality in~\eqref{eq:hsv-radial}, applied to $A^m$,
proves~\eqref{eq:hsv-powers}.
\end{proof}

\begin{proof}[Proof of Theorem~\ref{thm:repeat}]
Let $\tau_s$ and $\tau_p$ be the return time functions of
$P_s$ and $P_p$, respectively.
By Lemma~\ref{lem:return} and Remark~\ref{Rm3.5},
both maps are defined on $B(0,K^{-1})$ with $C^2$ norms
at most $K$, where $K=K_T^{C_0}\ge2$ and $K^{-1}<r_0$.
Since $\log K=O(T)$ and $0<\gamma\le1$, we may choose
$c,C$ in~\eqref{eq:repeat-small} so that
\[
 u+\frac{2Ku}{\gamma}<
 \min\left\{\frac{\gamma}{8K},
 \frac{\gamma^q}{2^{q+1}(1+K)^{q-1}}\right\}.
\]
In particular, $\frac{2u}{\gamma} <\frac{1}{2K} $ and $u\le\frac{\gamma^2}{16K} $.
By~\eqref{eq:hsv}, $\smin(DP_s(0)-I)\ge\gamma$.
Thus Lemma~\ref{lem:newton} gives a fixed point $y$ of $P_s$
with $|y|\le\frac{2u}{\gamma}$, unique in $B(0,\frac{\gamma}{8K} )$.

Put $z=P_p(y)$. Then $|z|\le u+K|y|<\frac{\gamma}{8K} $.
Since $z$ lies on the same orbit as $y$ and $P_s(y)=y$,
$\tau_s(y)$ is also a period of $z$.
As $\tau_s(y),\tau_s(z)\in(s-a,s+a)$,
Remark~\ref{Rm3.2} (1) gives $\tau_s(z)=\tau_s(y)$
and hence $P_s(z)=z$.
By uniqueness of the fixed point, $z=y$,
proving~\eqref{eq:commonpoint}.

Let $\tau_y\ge a_*$ be the least period of $y$.
Write $\tau_s(y)=k\tau_y$ and $\tau_p(y)=m\tau_y$
for positive integers $k,m$.
Since $\tau_p(y)-\tau_s(y)>p-s-2a\ge t_*-2a>0$,
we have $m>k$.
Let $A$ be the derivative at $y$ of the local return map
with reference time $\tau_y$.
Lemma~\ref{lem:section-normal} and the cocycle identity give
$DP_s(y)=A^k$ and $DP_p(y)=A^m$.
By~\eqref{eq:hsv-lipschitz},
$\hsv(A^k)\ge\gamma-K|y|\ge\gamma/2$.
Since $\|A^m\|\le K$,
Lemma~\ref{lem:hsv-powers} and~\eqref{eq:hsv-lipschitz} give
\[
 \hsv(DP_p(0))\ge
 \frac{(\gamma/2)^q}{(1+K)^{q-1}}-K|y|
 \ge\frac{\gamma^q}{2^{q+1}(1+K)^{q-1}}
 \ge c\e^{-CT}\gamma^q .\qedhere
\]
\end{proof}

The following corollary transfers the
hyperbolicity bound for short returns to longer
terminally non-$h$-simple returns.
Fix $1<b<2$ and choose $T_0>\max\{1,\frac{100}{2-b}\}$. For $T\ge T_0$, we apply Theorem~\ref{thm:repeat} with time bound $bT+1$. The associated short near return has reference time at most $\frac{bT+1}{2}<T$.

\begin{corollary}\label{cor:nonsimple}
Suppose $\HH_Z(T,\delta,\gamma)$ in Definition \ref{def:certificate} holds, with $T\ge T_0$ and
$0<\delta,\gamma\le1$.
For $c>0$ small and $C>0$ large,
set
\begin{equation}\label{eq:hchoice}
 h=c\e^{-CT}\min\{\delta,\gamma^{q+2}\},\quad
 \epsilon_*=c\e^{-CT}h.
\end{equation}
Consider a terminally non-$h$-simple admissible return
from $x=\sigma_i(u)$ with actual return time $p\le bT+1$.
If the transverse closing error is at most $\epsilon_*$, then
\begin{equation}\label{sv-gamma}
\hsv(DP_p(u))\ge c\e^{-CT}\gamma^q.
\end{equation}
In particular, if $D=\log \frac{1}{\delta}$ and $A=\log\frac{1}{\gamma}$, then \begin{equation}\label{eq:hlog}
 \log\frac{1}{h}\le C'(T+D+A)
\end{equation}
for some constant $C'>0$. The same bound holds for $\log \frac{1}{\epsilon_*}$.
\end{corollary}
Here the actual return time $p$ is used as the reference label.
\begin{proof}
Write $P_t=P_{i,t}^Z$ and $\tau_t=\tau_{i,t}^Z$.
Since the return is terminally non-$h$-simple,
there is an intermediate crossing $x_{t_j}=\phi_{t_j}(x)$
with $|x_{t_j}-x_p|<h$.
By Lemma~\ref{lem:short-extraction}, applied with time
bound $bT+1$ and $\epsilon=\epsilon_*\le h$,
$s=\min\{t_j,p-t_j\}$ satisfies
$a_*\le s\le\frac{p}{2}\le\frac{bT+1}{2}<T$ and
$\dist(\phi_s(x),x)\le C_1\e^{L(bT+1)}h\le\delta$,
where the last inequality follows from~\eqref{eq:hchoice}
and $bT+1\le3T$, for $c$ sufficiently small and $C$
sufficiently large.
Thus $\HH_Z(T,\delta,\gamma)$ gives
$\hsv(DP_s(u))\ge\gamma$.

Let $c_0,C_0$ be the constants in Theorem~\ref{thm:repeat}.
By~\eqref{eq:residual} with time bound $T$,
$$
|P_s(u)-u|+|\tau_s(u)-s|
\le C_2\e^{L(bT+1)}h
\le\min\left\{\frac{r_0}{4},\frac a4,
c_0\e^{-C_0(bT+1)}\gamma^{q+2}\right\},
$$
with $c,C$ in~\eqref{eq:hchoice} chosen to satisfy
both estimates.
Hence the short return is admissible.
The long return is admissible with reference time $p$
and zero time correction, and
$|P_p(u)-u|\le\epsilon_*
\le c_0\e^{-C_0(bT+1)}\gamma^{q+2}$.

Centering the section coordinates at $u$, we apply
Theorem~\ref{thm:repeat} with time bound $bT+1$ to obtain
$$
\hsv(DP_p(u))
\ge c_0\e^{-C_0(bT+1)}\gamma^q
\ge c\e^{-CT}\gamma^q,
$$
which proves~\eqref{sv-gamma}.

Finally, by~\eqref{eq:hchoice},
$\log\frac1h\le\log\frac1{\epsilon_*}
=2\log\frac1c+2CT+\max\{D,(q+2)A\}$.
This proves~\eqref{eq:hlog} and the same bound
for $\log\frac1{\epsilon_*}$.
\end{proof}

\section{Perturbations of separated returns}\label{sec:hermite}
In  Section~\ref{sec:repeat}, we treated terminally non-$h$-simple near returns by reducing them to shorter returns. We now consider terminally $h$-simple returns. For such a return, every intermediate crossing of the same section $\Sigma^1_i$ lies at distance at least $h$ from the terminal crossing. We use this separation to construct perturbations by Hermite interpolation in a flow box before the terminal section. We then show that  the parameter derivative at zero perturbation of the map recording the transverse displacement and the derivative of the return map admits a right inverse. Thus the first variations of these two quantities can be prescribed independently.

\subsection{Hermite interpolation in flow boxes}
For $Z\in\mathcal V_*$, use the flow boxes
$\Phi_i^Z(y,s)=\phi_s^Z(\sigma_i(y))$, in $y\in B^q(4r_0)$, $|s|<4a$, where $\mathcal V_*$ was chosen in Section~\ref{sec:returns}.
For a local passage through the flow box, the sections corresponding to $s=-2a$ and $s=0$ will be called the
entry and exit sections, respectively.

Choose smooth functions $\beta,\chi$ with
$\operatorname{supp}\beta\subset(-2a,-a)$, $\int\beta(s)\,\rd s=1,$ $\operatorname{supp}\chi\subset B^q(3r_0),$ and  $\chi=1$ on $B^q(\frac{5r_0}{2} )$.
The region where $\chi=1$ contains the terminal domains $\overline{B^q(2r_0)}$ allowed
by the enlarged admissibility conditions after Definition \ref{local return}.
For a vector polynomial $P_i:\mathbb R^q\to \mathbb R^q$, define a vector field on the flow box by
\begin{equation}\label{eq:activation}
 W_i^Z(P_i)=(\Phi_i^Z)_*[\beta(s)\chi(y)P_i(y)\partial_y],
\end{equation}
i.e.,
$$
W_i^Z(P_i)(\Phi_i^Z(y,s))
=
\beta(s)\chi(y)
\partial_y\Phi_i^Z(y,s)P_i(y).
$$
Extend $ W_i^Z(P_i)$ by zero outside the flow box.   The supports are disjoint from a fixed neighborhood
of $\Sing(Z_0)$.

Fix $1\leq i\leq J$  and $T\geq1$. Consider a return
of $Z$ to $\Sigma_i^1$ satisfying the enlarged admissibility conditions,
with initial point $x=\sigma_i(u)$ and reference time $t$.
Let $p=\tau_{i,t}^Z(u)\le T+2$. If
$
\phi_r^Z(x)=\Phi_i^Z(y_j,s_0)
\in\operatorname{supp} W_i^Z(P_i)
$
for some $r\in[0,p]$, then $y_j\in B^q(3r_0)$ and
$-2a<s_0<-a$. Since $Z=\partial_s$
in flow box coordinates, the orbit crosses $\Sigma_i^1$ at time
$t_j=r-s_0$, with
$\phi_{t_j}^Z(x)=\sigma_i(y_j)$.

Since $t_j-p\le -s_0<2a<a_*$,
Proposition~\ref{thm:anchors} (iii) applied to the crossings
at $0$, $t_j$ and $p$ gives $4a<a_*\le t_j\le p$.
 The crossing at $t_j$ is
intermediate if $t_j<p$ and terminal if $t_j=p$.
Since $a_*>4a$,
the intervals $[t_j-2a,t_j-a]$ corresponding
to distinct crossings lie in $[0,p]$ and are pairwise disjoint. Hence there are at most
$\frac pa\le \frac {T+2}a\le C(1+T)$ such passages  for a constant $C$.

\begin{lemma}\label{lem:complete}
Let $Z\in\mathcal V_*$ and set $Z_\epsilon=Z+\epsilon W_i^Z(P_i)$.
For sufficiently small $|\epsilon|$, define the transverse passage map
$K_\epsilon:B^q(4r_0)\to B^q(4r_0)$ by
\[
 \phi_{2a}^{Z_\epsilon}\bigl(\Phi_i^Z(y,-2a)\bigr)
 =\Phi_i^Z\bigl(K_\epsilon(y),0\bigr).
\]
For every $y\in B^q(4r_0)$,
\[
 \left.\partial_\epsilon K_\epsilon(y)\right|_{\epsilon=0}
 =\chi(y)P_i(y),\quad
 \left.\partial_\epsilon D_yK_\epsilon(y)\right|_{\epsilon=0}
 =D(\chi P_i)(y).
\]
\end{lemma}

\begin{proof}
Let $\psi_t$ denote the flow of $\chi P_i$ on $\R^q$.
Since $\chi$ vanishes near the boundary of $B^q(4r_0)$,
the flow preserves the ball.
By \eqref{eq:activation}, in flow box coordinates,  we have $\dot s=1$ and
$\frac{\rd y}{\rd s} =\epsilon\beta(s)(\chi P_i)(y)$.
Put $t(s)=\epsilon\int_{-2a}^s\beta(\xi)\,\rd\xi.$
By the chain rule and uniqueness of solutions,
$y(s)=\psi_{t(s)}\bigl(y(-2a)\bigr).$
Since $t(0)=\epsilon$ by the normalization of $\beta$,
we obtain $K_\epsilon=\psi_\epsilon$.
Differentiating at $\epsilon=0$ and then with respect to $y$
gives the two identities.
\end{proof}

The bound on the number of passages obtained before
Lemma~\ref{lem:complete} determines a common degree
bound. Set
$n=\lceil C_*(1+T)\rceil$, with $C_*$ large enough for the bounds
on section crossings and passages up to time $T+2$. Define
$$
E_n=\bigoplus_{i=1}^{J}\mathcal P_{2n-1}(\R^q,\R^q),\quad
 p_n:=\dim E_n=Jq\binom{q+2n-1}{q}=O(n^q),
$$
where $\mathcal P_{2n-1}(\R^q,\R^q)$ denotes the space of vector polynomials of total
degree at most $2n-1$. For
$\theta=(P_1,\ldots,P_J)\in E_n$, set
$$
\mathcal W_n^Z\theta=\sum_{i=1}^J W_i^Z(P_i),
 \quad  Z_\theta=Z+\mathcal W_n^Z\theta.
$$
This family depends only on $Z$ and $T$. Interpolation for each
return selects directions in the same space $E_n$.
Write $\|\cdot\|_2$ for the standard $\ell^2$ norm of the vector
of all monomial coefficients of all components of $P_1,\ldots,P_J$,
and $\|\cdot\|_{\mathrm{coef}}$ for the corresponding $\ell^2$ norm
of the coefficient vector of a single vector polynomial.

Fix $0<h_0<\frac{r_0}{2} $ and take $0<h<h_0$.
Consider a terminally $h$-simple return satisfying
the enlarged admissibility conditions, with actual
return time $p\leq T+2$.
We call the intermediate crossings in
$\sigma_i(\operatorname{supp}\chi)$ the preceding affected crossings.
Let $y_1,\ldots,y_\ell$ denote their transverse
coordinates and $y_*$ the terminal coordinate.
The choice of $n$ gives $\ell+1\le n$.
Since the return is terminally $h$-simple and
$|y_*|\le2r_0$, $|y_j|<3r_0$, we have
$
h\le d_j:=|y_*-y_j|<5r_0<1
$
for $1\le j\le\ell$.

\begin{lemma}[Hermite interpolation]\label{lem:hermiteinterpolation}
With the notation above, set $\Delta=\prod_{j=1}^{\ell}d_j$,
where $\Delta=1$ if $\ell=0$. For $z\in\R^q$,
$$
 \ell_j(z)=\left\langle\frac{y_*-y_j}{d_j},z-y_j\right\rangle,
 \quad  L(z)=\prod_{j=1}^{\ell}\left(\frac{\ell_j(z)}{d_j}\right)^2.
$$
Let $b_*=DL(y_*)$, viewed as a linear functional on $\R^q$.
For $v\in\R^q$ and $A\in\R^{q\times q}$, the polynomial
\begin{equation}\label{eq:hermite}
 H_{v,A}(z)=L(z)(1-b_*(z-y_*))v+L(z)A(z-y_*)
\end{equation}
has degree at most $2n-1$ and satisfies
\begin{equation}\label{eq:hermite-jets}
 H_{v,A}(y_*)=v,\quad DH_{v,A}(y_*)=A,\quad
 H_{v,A}(y_j)=DH_{v,A}(y_j)=0.
\end{equation}
Moreover,
\begin{equation}\label{eq:hermite-norm}
 \norm{H_{v,A}}_{\rm coef}+\norm{H_{v,A}}_{C^{k_*}}
 \le C^n\Delta^{-3}(|v|+|A|)
 \le C^nh^{-3n}(|v|+|A|),
\end{equation}
where the polynomial $C^{k_*}$ norm is taken on $B^q(4r_0)$.
\end{lemma}
\begin{proof}
Since $L(y_*)=1$ and $DL(y_*)=b_*$, the derivative of
$L(z)(1-b_*(z-y_*))$ at $y_*$ vanishes. At each $y_j$, the corresponding
squared factor makes both $L(y_j)$ and $DL(y_j)$ vanish.
This proves~\eqref{eq:hermite-jets}. The degree of $H_{v,A}$ is at most
$2\ell+1\le2n-1$.

Write $\|P\|_{\ell^1}$ for the sum of the absolute values of
the coefficients of all components of $P$. Since
$\|\ell_j\|_{\ell^1}\le C$ and $\Delta\le d_j$, we have
$\|L\|_{\ell^1}\le C^n\Delta^{-2}$ and $|b_*|\le 2\sum_{j=1}^{\ell}d_j^{-1}\le 2n\Delta^{-1}.$
It follows from~\eqref{eq:hermite} that
\[
 \|H_{v,A}\|_{\rm coef}\le\|H_{v,A}\|_{\ell^1}
 \le C^n\Delta^{-3}(|v|+|A|).
\]
Since $4r_0<1$, every monomial of degree at most $2n-1$ has
$C^{k_*}$ norm at most $C(2n)^{k_*}$ on $B^q(4r_0)$.
Thus $\|H_{v,A}\|_{C^{k_*}}\le C(2n)^{k_*}\|H_{v,A}\|_{\ell^1}$.
Absorbing the polynomial factor into $C^n$ and using
$\Delta\ge h^\ell$ gives~\eqref{eq:hermite-norm}.
\end{proof}

\subsection{Return jet estimates}\label{sub:5.2}
In what follows, we discretize the reference time.

Fix $0<\Delta t<\frac{a}{8}$ and $t_k=k\Delta t$ with
$\frac{t_*}{2}\le t_k\le T+1$. Then there are $O(1+T)$ grid times in $[\frac{t_*}{2},T+1]$.
\needspace{6\baselineskip}
\begin{lemma}\label{lem:time-grid}
For each of the following returns, there is a grid time $t_k$
for which the return is admissible.
\begin{enumerate}
     \item[\textup{(i)}]A near return with initial point
$x\in\Sigma_i^0$, reference time $t\in[t_*,T]$,
and sufficiently small closing error of the flow.
    \item[\textup{(ii)}]A section return from $\Sigma_i^0$ to
$\sigma_i(B^q(\frac{3r_0}{2} ))$ with actual return time
$p\in[a_*,T]$.
\end{enumerate}

In each case, the two representations give the same local return map.
They also give the same return time function and orbit segment.
\end{lemma}
\begin{proof}
\textit{Case (i).} For a near return with reference time $t$, choose $t_k$ closest
to $t$, so $|t_k-t|\le \frac{\Delta t}{2} $. Its actual return time
$p$ satisfies $|p-t|\le C\dist(\phi_t^Z(x),x)$ by
\eqref{eq:residual}. For a sufficiently small closing error of the flow,
$|t_k-p|<\frac{a}{4} $ and the terminal coordinate lies in
$B^q(\frac{3r_0}{2} )$, so the return with label $t_k$ is admissible. The choices in~\eqref{eq:time-buffers}
also ensure $\frac{t_*}{2} \le t_k\le T+1$.

\textit{Case (ii).} For a section return, write
$x=\sigma_i(u)$ and $\phi_p^Z(x)=\sigma_i(v)$ and choose
$|t_k-p|\le \frac{\Delta t}{2}$. The flow identity gives
$$
\phi_{t_k}^Z(x)=\Phi_i^Z(v,t_k-p),\quad
 P_{i,t_k}^Z(u)=v,\quad  \tau_{i,t_k}^Z(u)=p.
$$
The minimum interval between section crossings makes the crossing
unique in the prescribed time interval. Thus, the two return maps $P_{i,p}^Z$ and $P_{i,t_k}^Z$
and their return time functions agree near $u$.
\end{proof}

For the reference times $t_k$ in Lemma~\ref{lem:time-grid},
write $S_{i,k,\theta}=P_{i,t_k}^{Z_\theta}$.
With $\sigma_i(u)$ as the starting point, define
$$
\mathcal F(u,\theta)
  =\bigl(S_{i,k,\theta}(u)-u,D_uS_{i,k,\theta}(u)\bigr)
  \in\R^s,\quad s=q+q^2.
$$
We call $\mathcal F$ the return jet. Its two components
are the transverse displacement and the derivative
of the return map. The norm of the displacement is
the transverse closing error.
We suppress $i,k$ and identify matrices with their entries.
The corresponding Euclidean and operator norms are equivalent
with constants depending only on $q$.

\begin{proposition}[Surjectivity of the parameter derivative]\label{prop:rightinverse}
At every terminally $h$-simple reference return satisfying the
enlarged admissibility conditions, $D_\theta\mathcal F(u,0)$ has a right inverse
$R_{n,h}:\R^s\to E_n$ satisfying
\begin{equation}\label{eq:rightinverse}
 \log\norm{R_{n,h}}\le Cn\left(1+\log\frac{1}{h}\right).
\end{equation}
Moreover, for $\norm{\theta}_2\le cC^{-n}$, the return maps
$S_{i,k,\theta}$ are defined on the common ball $B(u,K_T^{-C})$.
For every $u'\in B(u,K_T^{-C})$, the joint derivatives
of $\mathcal F$ satisfy
$\norm{D_{(u',\theta)}\mathcal F(u',\theta)}
+\norm{D^2_{(u',\theta)}\mathcal F(u',\theta)}\le C^n$,
with $c,C>0$ independent of $Z$, $T$, $h$ and the reference return.
\end{proposition}

\begin{proof}
\emph{(1) Cancellation at intermediate crossings.}
Fix a terminally $h$-simple reference return from
$x=\sigma_i(u)$ to $\sigma_i(y_*)$
with actual return time $p$.
Use only the coefficient block corresponding to section $i$
and set  $W=W_i^Z(H)$ and $Z_\epsilon=Z+\epsilon W$,
where $H=H_{v,A}$ is given by
Lemma~\ref{lem:hermiteinterpolation}.

For $0\le r\le p-2a$, suppose
$\phi_r^Z(x)=\Phi_i^Z(y,s_0)\in\operatorname{supp}W$.
Then $y\in\operatorname{supp}\chi$, $-2a<s_0<-a$ and
$\phi_{r-s_0}^Z(x)=\sigma_i(y)$, with $0<r-s_0<r+2a\le p$.
Thus $y$ is one of $y_1,\ldots,y_\ell$, so
$H(y)=0$ and $DH(y)=0$ by~\eqref{eq:hermite-jets}.
It follows from~\eqref{eq:activation} that
$W(\phi_r^Z(x))=0$ and $DW(\phi_r^Z(x))=0$
for all $0\le r\le p-2a$.

By uniqueness and the first variational equation,
$\phi_r^{Z_\epsilon}(x)=\phi_r^Z(x)$ and
$D\phi_r^{Z_\epsilon}(x)=D\phi_r^Z(x)$ for $0\le r\le p-2a$.
Let $U_\epsilon$ be the local map from the initial section to
the entry section $s=-2a$ near time $p-2a$.
Since $W$ vanishes near the entry section, the transverse coordinate is unchanged by the
short time correction to $s=-2a$. Thus $U_\epsilon$ is the
transverse component of
$(\Phi_i^Z)^{-1}\circ\phi_{p-2a}^{Z_\epsilon}\circ\sigma_i$
near $u$.
Hence $U_\epsilon(u)=y_*$ and $DU_\epsilon(u)=DU_0(u)$.

\par\smallskip
\needspace{3\baselineskip}
\noindent
\emph{(2) A right inverse for the return jet.}
Write $S_\epsilon=P_{i,t_k}^{Z_\epsilon}$, so that $S_0=S_{i,k,0}$.
The passage from entry to exit takes time $2a$.
Since $|p-t_k|\le \frac{a}{2} $ and $|y_*|\le2r_0$, continuity ensures
that the exit time lies in $(t_k-a,t_k+a)$ and the exit coordinate
lies in $B^q\left(\frac{5r_0}{2}\right)$ for nearby initial points and small $|\epsilon|$.
Thus $S_\epsilon=K_\epsilon\circ U_\epsilon$ near $u$ by
Definition~\ref{local return}, where $K_\epsilon$ is the passage
map in Lemma~\ref{lem:complete}.

Since $S_0=U_0$ near $u$, part~(1) gives
$S_\epsilon(u)=K_\epsilon(y_*)$ and
$DS_\epsilon(u)=DK_\epsilon(y_*)DS_0(u)$.
Since $\chi=1$ near $y_*$, Lemma~\ref{lem:complete}
and~\eqref{eq:hermite-jets} give
\[
 \left.\partial_\epsilon S_\epsilon(u)\right|_{\epsilon=0}=v,\quad
 \left.\partial_\epsilon DS_\epsilon(u)\right|_{\epsilon=0}
 =A\,DS_0(u).
\]
For $(b,E)\in\R^q\times\R^{q\times q}$, take
$v=b$ and $A=E(DS_0(u))^{-1}$.
Let $R_{n,h}(b,E)$ be the coefficient vector of $H_{v,A}$
in block $i$, with all other blocks zero.
Then 
\[
 D_\theta\mathcal F(u,0)R_{n,h}=I_{q+q^2},\quad
 \norm{R_{n,h}}\le C^nh^{-3n}\bigl(1+\norm{(DS_0(u))^{-1}}\bigr).
\]
Equations~\eqref{eq:mapbound} and~\eqref{eq:hermite-norm},
together with Remark~\ref{Rm3.5} and
$n=\lceil C_*(1+T)\rceil$, prove~\eqref{eq:rightinverse}.

\par\smallskip
\needspace{3\baselineskip}
\noindent
(3) Uniform derivative bounds.
Since $4r_0<1$ and $p_n=O(n^q)$, the Cauchy--Schwarz inequality gives
$$
\|P_i\|_{C^{k_*}(B^q(4r_0))}
\leq C(2n)^{k_*}\sqrt{p_n}\|\theta\|_2
\leq C^n\|\theta\|_2.
$$
Thus~\eqref{eq:activation}, the fixed cutoff functions and the uniform
$C^{k_*+2}$ bounds for the flow box maps and their inverses
for $Z\in\mathcal V_*$ yield
\begin{equation}\label{eq:coefficient-real-bound}
    \|\mathcal W_n^Z\theta\|_{C^{k_*}}
    \leq C_0^n\|\theta\|_2.
\end{equation}
Since $n=\lceil C_*(1+T)\rceil$ and $\log K_T=O(1+T)$,
\eqref{eq:coefficient-real-bound}, Lemma~\ref{lem:return}
and Remark~\ref{Rm3.5}
give uniform constants $c,C>0$ such that
$\|\theta\|_2\leq cC^{-n}$ ensures that
$Z_\theta=Z+\mathcal W_n^Z\theta\in\mathcal U_*$
and the corresponding return maps are defined on
the common ball $B(u,K_T^{-C})$.

For $u'\in B(u,K_T^{-C})$, write
$z(t)=\phi_t^{Z_\theta}(\sigma_i(u'))$.
As in part~(1) of the proof of Lemma~3.4, the variational
equation for $F_{j,\ell}=D_{u'}^jD_\theta^\ell z$ has the form
$
\frac{d}{dt}F_{j,\ell}
=DZ_\theta(z)F_{j,\ell}+R_{j,\ell},
$
where $R_{j,\ell}$ is a finite sum of terms involving
lower order derivatives of $z$ and derivatives of
$Z_\theta$.
Since $Z_\theta$ is affine in $\theta$, we have
$D_\theta Z_\theta=\mathcal W_n^Z$ and
$D_\theta^m Z_\theta=0$ for $m\geq2$.
By \eqref{eq:coefficient-real-bound}, each parameter
differentiation introduces at most one factor of $C_0^n$.
Induction on $j+\ell$ and Gronwall's inequality therefore
give
\begin{equation}\label{eq:joint-flow-bound}
    \|D_{u'}^jD_\theta^\ell z(t)\|
    \leq C_1\e^{C_1|t|}C_0^{n\ell}\leq C^n,
    \quad\text{for } 1\leq j+\ell\leq3
    \;\;\text{and}\;\; |t|\leq T+2.
\end{equation}
All parameter derivatives are estimated in arbitrary
unit directions, so the constants are independent of $p_n$.

By Definition~\ref{local return},
$
\bigl(S_{i,k,\theta}(u'),
t_k-\tau_{i,t_k}^{Z_\theta}(u')\bigr)
=(\Phi_i^{Z_\theta})^{-1}
\bigl(\phi_{t_k}^{Z_\theta}(\sigma_i(u'))\bigr).
$
Since the $\sigma_i$ have uniformly bounded $C^3$ norms
on $B^q(3r_0)$, the same argument gives
\eqref{eq:joint-flow-bound} with $u'$ replaced by
any $y\in B^q(3r_0)$.
Applying it for $|s|<4a$ and using the flow equation
$\partial_s\Phi_i^{Z_\theta}
=Z_\theta\circ\Phi_i^{Z_\theta}$,
we obtain bounds of $C^n$ for the joint derivatives
of $\Phi_i^{Z_\theta}$ in $(y,s,\theta)$ through order three.
By Section~\ref{sub:3.1},
$D_{(y,s)}\Phi_i^{Z_\theta}$ is uniformly invertible.
Differentiating $\Phi_i^{Z_\theta}\circ(\Phi_i^{Z_\theta})^{-1}=\mathrm{id}$
up to order three in the spatial variable and $\theta$,
we obtain the same bounds for the joint derivatives of
$(\Phi_i^{Z_\theta})^{-1}$.
Hence \eqref{eq:joint-flow-bound} and the chain rule give
$$
\|D_{u'}^jD_\theta^\ell S_{i,k,\theta}\|
+\|D_{u'}^jD_\theta^\ell\tau_{i,t_k}^{Z_\theta}\|
\leq C^n,
\quad 1\leq j+\ell\leq3.
$$
Since
$\mathcal F(u',\theta)
=(S_{i,k,\theta}(u')-u',D_{u'}S_{i,k,\theta}(u'))$,
the bounds for its first two joint derivatives follow.
\end{proof}

The joint derivative bounds allow us to control the variation
of the parameter derivative near each reference return.
For the analytic perturbations in Section~\ref{sec:analytic},
we record the corresponding estimates for general affine
families.

Let $E$ be a Euclidean coefficient space and
$\mathcal V:E\to\mathfrak X^{k_*}(M)$ a linear operator
satisfying $\|\mathcal V\theta\|_{C^{k_*}(M)}
\le L\|\theta\|_E$ for some $L\ge1$ and all $\theta\in E$.
Let $Z\in\mathcal U_*$ and set $Z_\theta=Z+\mathcal V\theta$.
Fix a section $\Sigma_i$ and a reference time
$t\in[\frac{t_*}{2},T+1]$.
Consider a return of $Z$ with initial coordinate $u$
satisfying the enlarged admissibility conditions.

For $Z_\theta\in\mathcal U_*$ and
$\|\theta\|_E\le cL^{-1}K_T^{-C}$,
Lemma~\ref{lem:return} and Remark~\ref{Rm3.5}
ensure that the return maps and their return time functions
are defined on the common ball $B(u,K_T^{-C})$.
As in part~(3) of the proof of
Proposition~\ref{prop:rightinverse}, for every
$u'\in B(u,K_T^{-C})$, we obtain
\begin{equation}\label{afrede}
 \|D_{u'}^jD_\theta^\ell P_{i,t}^{Z_\theta}(u')\|
 +\|D_{u'}^jD_\theta^\ell\tau_{i,t}^{Z_\theta}(u')\|
 \le K_T^C L^\ell,
 \quad\text{for } j,\ell\ge0
 \;\;\text{and}\;\; 1\le j+\ell\le3.
\end{equation}
Each parameter differentiation introduces at most
one factor of $L$, and the constants are independent of $\dim E$.

\section{Quantitative parameter exclusion}\label{sec:measure}
The interpolation construction in Section~\ref{sec:hermite}
allows us to prescribe independently the first order parameter
variations of the return map and its derivative at the
terminally $h$-simple return. In this section we estimate
the measure of the exceptional set of parameters for which
the perturbed field has a return whose closing error is small
and whose derivative is close to the set of nonhyperbolic
matrices.
Then we choose a single small perturbation for which all
terminally $h$-simple near returns within a prescribed time
range satisfy a uniform hyperbolicity bound.

\subsection{Covering nonhyperbolic matrices}
We need to exclude returns with small closing error and derivative
close to the set
$$
\mathcal Z_q
 =\{A\in\R^{q\times q}:\spec A\cap\{z\in\C:|z|=1\}\ne\emptyset\}.
$$
This is the set of real matrices with an eigenvalue on the unit
circle. Let $N_\varrho(E)$ be the least number of balls of radius $\varrho$
covering a bounded Euclidean set $E$.
Matrix distances use the operator norm.
The set $\mathcal Z_q$ is closed because
$\mathcal Z_q=\{A:\hsv(A)=0\}$.

\begin{lemma}\label{lem:matrixcover}
For $R\ge1$ and $0<\varrho<1$,
\begin{equation}\label{eq:bad-cover}
 N_\varrho(\{A\in\mathcal Z_q:\|A\|\le R\})
 \le C_q(1+R)^{C_q}\varrho^{-(q^2-1)}.
\end{equation}
Here $C_q$ is a positive constant depending only on $q$.
\end{lemma}
\begin{proof}
For $q=1$, $\mathcal Z_1=\{-1,1\}$. Assume $q\ge2$.
The Grassmann manifold of real $\ell$-planes has dimension
$\ell(q-\ell)$.

\par\smallskip
\needspace{3\baselineskip}
\noindent
\emph{(1) Real eigenvalues on the unit circle.}
For a real eigenvalue $\pm1$, choose an invariant real line $V$ and an orthonormal
frame adapted to it. The matrix in this frame is
$$
M=\begin{pmatrix}\pm1&C\\0&D\end{pmatrix}.
$$
The line $V$ and the blocks $C,D$ contribute
$(q-1)$, $(q-1)$ and $(q-1)^2$ parameters,
respectively, giving a total of
$(q-1)+(q-1)+(q-1)^2=q^2-1$.
The matrix entries are bounded by a fixed multiple of $R$.

\par\smallskip
\needspace{3\baselineskip}
\noindent
\emph{(2) Nonreal eigenvalues on the unit circle.}
For a nonreal conjugate pair on the unit circle, choose the
invariant real plane $V$ spanned by the real and imaginary parts
of a complex eigenvector. In an adapted orthonormal frame,
the matrix is
$$
M=\begin{pmatrix}B&C\\0&D\end{pmatrix},\quad  B\in\R^{2\times2},\quad\det B=1.
$$
Write $B=\left(\begin{smallmatrix}a&b\\c&d\end{smallmatrix}\right)$.
Since $ad-bc=1$, some entry has modulus at least $\frac{1}{\sqrt2} $.
For $|d|\ge \frac{1}{\sqrt2} $, solve $a=\frac{1+bc}{d} $.
On each of the domains
$[-R,R]^2\times[-R,-\frac{1}{\sqrt{2}}]$
and
$[-R,R]^2\times[\frac{1}{\sqrt{2}},R]$,
$|a|\le\sqrt2(1+R^2)$ and
$\left(\frac{\partial a}{\partial b},\frac{\partial a}{\partial c},\frac{\partial a}{\partial d}\right)
=\left(\frac{c}{d},\frac{b}{d},-\frac{1+bc}{d^2}\right) $,
so $|a|+\|\left(\frac{\partial a}{\partial b},\frac{\partial a}{\partial c},\frac{\partial a}{\partial d}\right)\|\le C_q(1+R)^2$.
Here and below, the constant $C_q$ may vary from line to line.
The other choices of the entry are analogous.
The plane $V$ and the blocks $B,C,D$ contribute
$2(q-2)$, $3$, $2(q-2)$, and $(q-2)^2$ parameters,
respectively, giving a total of
$2(q-2)+3+2(q-2)+(q-2)^2=q^2-1$.

\par\smallskip
\needspace{3\baselineskip}
\noindent
\emph{(3) Uniform covering estimates.}
We first describe how  $A$, expressed in the standard basis of
$\mathbb R^q$, depends on the $\ell$-dimensional invariant subspace $V$ and the matrix $M$.
By Cauchy-Binet, the Grassmannian $\operatorname{Gr}(\ell,\mathbb R^q)$ has a finite cover by
charts in which  $V$ is the graph of a uniformly bounded
matrix $L$, i.e. $V=\{(x,Lx):x\in\mathbb R^\ell\}$, after a permutation of coordinates, where $L\in\mathbb R^{(q-\ell)\times\ell}$. An adapted
orthogonal frame has column blocks
$$
Q_1(L)=\binom{I_\ell}{L}(I_\ell+L^{\mathsf T}L)^{-\frac{1}{2}}
 \quad\hbox{and}\quad
 Q_2(L)=\binom{-L^{\mathsf T}}{I_{q-\ell}}
       (I_{q-\ell}+LL^{\mathsf T})^{-\frac{1}{2}}.
$$
Write $Q(L)=(Q_1(L),Q_2(L))$, where the square
roots are positive definite.
Let $\eta$ denote the free entries of $M$.
By parts (1) and (2),
$\|M\|+\|D_\eta M\|\le C_q(1+R)^2$
on the parameter boxes.
For $F(L,\eta)=Q(L)M(\eta)Q(L)^{\mathsf T}$,
we have $\|D_LF\|\le2\|D_LQ\|\|M\|$ and
$\|D_\eta F\|\le\|D_\eta M\|$.
Hence each parametrization has Lipschitz constant
at most $L_R=C_q(1+R)^2$.
The parameter domains lie in $(q^2-1)$-dimensional
boxes of side lengths at most $C_q(1+R)$.
Subdivide each parameter space into cubes of side length $\frac{\varrho}{\sqrt{q^2-1}\,L_R}$
and choose one point in each nonempty intersection with its domain.
Their images give a cover by
$C_q(1+R)^{C_q}\varrho^{-(q^2-1)}$ balls of radius $\varrho$, proving
\eqref{eq:bad-cover}.
\end{proof}

The following estimate transfers a lower bound on the distance
from $\mathcal Z_q$ into a lower bound for $\hsv$.

\begin{lemma}\label{lem:badconvert}
Let $A\in\R^{q\times q}$, $R\ge1$, and $0<\kappa\le1$.
If $\|A\|\le R$ and $\dist(A,\mathcal Z_q)\ge\kappa$, then
\begin{equation}\label{eq:badconvert}
 \hsv(A)\ge 2^{-q}\kappa^q(R+1)^{-(2q-1)}.
\end{equation}
\end{lemma}
\begin{proof}
For any $\lambda\in\spec A$ write $r=|\lambda|$. If $r\ge \frac{1}{2} $, the real matrix
$\frac{1}{r}A $ belongs to $\mathcal Z_q$, so
$$
\kappa\le\norm{A-\frac{A}{r}}
       =\frac{|r-1|}{r}\norm A
       \le2(R+1)|r-1|.
$$
If $r<\frac{1}{2}$, then $|r-1|>\frac{1}{2} \ge \frac{\kappa}{2(R+1)}$. Thus
every eigenvalue is at distance at least $\frac{\kappa}{2(R+1)}$
from the unit circle. Applying~\eqref{eq:hsv-radial}, we obtain
$$
\hsv(A)\ge
\frac{1}{(1+\|A\|)^{q-1}}
\left(\frac{\kappa}{2(R+1)}\right)^q
\ge 2^{-q}\kappa^q(R+1)^{-(2q-1)}.
$$
\end{proof}

\subsection{Estimates for exceptional parameters}
We relate terminally $h$-simple returns of the perturbed field
to reference returns of the unperturbed field,
by following intermediate crossings near the terminal point.
Recall that $h_0$ was fixed before Lemma~\ref{lem:hermiteinterpolation}.
For $Z\in\mathcal V_*$ and $T\geq1$, we write $Z_\theta=Z+\mathcal W_n^Z\theta$ as in
Section~\ref{sec:hermite}.

\begin{lemma}\label{lem:actualsimple}
There are fixed $c,C>0$ such that, for $0<h<h_0$ and
$\norm\theta_2\le cC^{-n}h$, every terminally $h$-simple
admissible return of $Z_\theta$ at a grid time $t_k$
corresponds to a terminally $ch$-simple return of
$Z$ with the same initial point and reference time $t_k$, satisfying the
enlarged admissibility conditions.
\end{lemma}
\begin{proof}
Fix the initial point $x=\sigma_i(u)$.
 Write
\begin{align*}
y_{*,0}=P_{i,t_k}^{Z}(u),\quad \tau_0=\tau_{i,t_k}^{Z}(u),\quad
y_{*,\theta}=P_{i,t_k}^{Z_\theta}(u),
\quad \tau_\theta=\tau_{i,t_k}^{Z_\theta}(u).
\end{align*}
Since $\tau=t_k-s$ in flow box coordinates, the proof of
\eqref{eq:mapcomparison} applies to the return times as well.
Together with~\eqref{eq:coefficient-real-bound}, this gives
\begin{align}\label{terminal}
    |\tau_\theta-\tau_0|
+|y_{*,\theta}-y_{*,0}|
\le C^n\|\theta\|_2.
\end{align}
Here we absorb the exponentially growing factor in time into $C^n$,
since $n=\lceil C_*(1+T)\rceil$.
Choose $c$ sufficiently small and $C$ sufficiently large in the
bound for $\|\theta\|_2$. Then the right-hand side of (\ref{terminal}) is less than $\min\left\{\frac{h}{16},\frac{a_*}{16},
\frac{a}{4},\frac{r_0}{2}\right\}$.  Since the return $P_{i,t_k}^{Z_\theta}$ of $Z_\theta$ at $u$ satisfies the admissible condition,
the reference return $P_{i,t_k}^{Z}$ of $Z$ has the same reference time $t_k$ and satisfies
the enlarged admissibility conditions.

Let $y_{j,0}$ denote the transverse coordinate of an intermediate crossing for $Z$ at time $t_{j,0}$.
Suppose
$|y_{j,0}-y_{*,0}|<\frac h4$. By~\eqref{terminal} and the choice of $h_0$, we have $|y_{j,0}|<3r_0/2+5h/16<2r_0.$
By Proposition~\ref{thm:anchors} (iii),
$t_{j,0}\ge a_*,\,\tau_0-t_{j,0}\ge a_*$. Hence
$t_*/2<t_{j,0}\le t_k+a/2-a_*<T+1$.
Since the time correction at $t_{j,0}$ is zero, the enlarged admissibility conditions hold.
Applying the same estimates as in~\eqref{terminal}
at time $t_{j,0}$, we obtain a corresponding perturbed
crossing $y_{j,\theta}$ satisfying
\begin{align}\label{com}
    |t_{j,\theta}-t_{j,0}|+|y_{j,\theta}-y_{j,0}|
 \le C^n\norm{\theta}_2.
\end{align}
Here $t_{j,\theta}$ denotes the corresponding crossing time for $Z_\theta$.
The inequalities (\ref{terminal}) and (\ref{com}) together with $C^n\norm{\theta}_2\le \min \{\frac{h}{16},\frac{a_*}{16}\}$ imply
$$
t_{j,\theta}\ge a_*-|t_{j,\theta}-t_{j,0}|>0,\quad
 \tau_\theta-t_{j,\theta}
 \ge a_*-|\tau_\theta-\tau_0|-|t_{j,\theta}-t_{j,0}|>0.
$$
Thus the perturbed crossing $y_{j,\theta}$ is still an intermediate crossing which satisfies
$$
|y_{j,\theta}-y_{*,\theta}|
\le |y_{j,\theta}-y_{j,0}|+|y_{j,0}-y_{*,0}|
       +|y_{*,\theta}-y_{*,0}|
 \le \frac h{16}+\frac{h}{4}+\frac{h}{16}<h,
$$
contradicting terminal $h$-simplicity. Thus the reference return is terminally $\frac h4$-simple.
\end{proof}

The only property of the perturbation operator
used in the proof of Lemma~\ref{lem:actualsimple} is \eqref{eq:coefficient-real-bound}.
Thus the conclusion holds for any linear
coefficient operator satisfying \eqref{eq:coefficient-real-bound}.
We next select coefficient directions on which the parameter
derivative is invertible, with a quantitative inverse bound.

\begin{lemma}\label{lem:maxvol}
If $A:\R^{p_n}\to\R^s$ has a right inverse of norm at most $R$, one can select $s$
original columns forming an invertible matrix $B$ with
$\norm{B^{-1}}\le\sqrt{sp_n}\,R$.
\end{lemma}
\begin{proof}
Choose $s$ columns forming a minor $B$ of maximal absolute
determinant. By Cramer's rule and maximality, every entry of
$B^{-1}A$ has modulus at most one, so
$\norm{B^{-1}A}\le\sqrt{sp_n}$.
Composition of $B^{-1}A$ with a right inverse of $A$ of norm
at most $R$ gives $B^{-1}$, so $\|B^{-1}\|\le\sqrt{sp_n}\,R$.
\end{proof}

Let $\alpha>0$ and equip the coefficient cube $[-\alpha,\alpha]^{p_n}$
with normalized Lebesgue measure.
For each reference return of $Z$ as in
Proposition~\ref{prop:rightinverse}, write its initial point as
$\sigma_i(u_0)$ and select $s$ columns of $D_\theta\mathcal F(u_0,0)$
as in Lemma~\ref{lem:maxvol}.
Write $w\in\R^s$ for the selected coefficients and
$v\in\R^{p_n-s}$ for the remaining coefficients.
Ordering the selected $s$ coefficients first, we obtain $\theta=(w,v)$.
This permutation is fixed on the
neighborhood of $u_0$. Each slice is obtained by fixing $v$ and varying
$w$, where the conditional measure has density $(2\alpha)^{-s}$
with respect to $s$-dimensional Lebesgue measure.

\begin{lemma}\label{lem:sliceinverse}
Let $u_0$ be the initial section coordinate of the reference
return of $Z$, and let $r,\alpha,G>0$.
Suppose that $\|B^{-1}\|\le G$ and that
\begin{align}\label{eq:slice}
    \|B^{-1}D_w\mathcal F(u,w,v)-I_s\|\le \frac14,
\end{align}
for every $u\in B(u_0,4r)$ and every
$(w,v)\in[-\alpha,\alpha]^s\times[-\alpha,\alpha]^{p_n-s}$,
where $B=D_w\mathcal F(u_0,0,0)$.
Then for fixed $u,v$, the map $w\mapsto\mathcal F(u,w,v)$
is injective on $[-\alpha,\alpha]^s$ and satisfies
\begin{align}\label{inverse}
    |w-w'|\le2G|\mathcal F(u,w,v)-\mathcal F(u,w',v)|.
\end{align}
\end{lemma}
\begin{proof}
The segment between $w,w'$ lies in the coefficient cube.
The integral of $B^{-1}D_w\mathcal F-I$ over this segment
has norm at most $\frac{|w-w'|}{4}$. Hence
$$
\frac{3}{4}|w-w'|
 \le |B^{-1}(\mathcal F(u,w,v)-\mathcal F(u,w',v))|
 \le G|\mathcal F(u,w,v)-\mathcal F(u,w',v)|.
$$
This proves injectivity and the inverse Lipschitz estimate.
\end{proof}
By (\ref{inverse}), a nonempty
inverse image of an $s$-dimensional ball of radius $\varrho$ has
diameter at most $4G\varrho$. Its volume is therefore at
most $4^s(G\varrho)^s$.

Proposition~\ref{prop:rightinverse} and Lemma~\ref{lem:maxvol}
give $\norm{B^{-1}}\le\sqrt{s p_n}\norm{R_{n,h}}$
at each such $u_0$.
The joint second derivative bound of $\mathcal{F}$ ensures~\eqref{eq:slice}
on small neighborhoods in the initial point and coefficients
by Proposition~\ref{prop:rightinverse}.
Together with the matrix cover, this gives the following estimate
for all sections and reference times $t_k$.

Fix $\kappa\in(0,1)$. Let $\mathcal A_{i,k,\theta}(h)$ be the
collection of initial section coordinates $u$ on the section
$\Sigma_i$ for which $Z_\theta$ has a terminally $h$-simple
admissible return at reference time $t_k$. Define
the exceptional set
\[
\mathcal E_{h,\kappa}
=
\left\{
\theta\in[-\alpha,\alpha]^{p_n}
\;\middle|\;
\begin{aligned}
&\exists\, i,k,\ \exists\,u\in\mathcal A_{i,k,\theta}(h)
   \text{ such that}\\
&|S_{i,k,\theta}(u)-u|\le\kappa,\quad
  \operatorname{dist}\!\left(DS_{i,k,\theta}(u),\mathcal Z_q\right)\le\kappa
\end{aligned}
\right\}.
\]

\begin{theorem}[Parameter exclusion]\label{thm:badprob}
There exists a constant $C>0$ such that the following holds.
Let $Z\in\mathcal V_*$, $T\ge1$, $0<h<h_0$, and
$\mathcal E=n(1+\log\frac{1}{h})$, with $n$, $Z_\theta$,
and the reference times $t_k$ as in
Section~\ref{sec:hermite}.
If $0<\alpha\le p_n^{-1}\exp(-C\mathcal E)$,
then for $0<\kappa<1$, the normalized Lebesgue measure
of $\mathcal E_{h,\kappa}$ is at most
\begin{equation}\label{eq:probability}
 \min\{1,\exp(C\mathcal E)\alpha^{-s}\kappa\}.
\end{equation}
\end{theorem}

\begin{proof}
\emph{(1) Uniform inverse bounds on parameter slices.}
For each section $\Sigma_i$ and reference time $t_k$,
let $I_{i,k}$ denote the set of initial coordinates
of all terminally $ch$-simple reference returns
satisfying the enlarged admissibility conditions,
where $0<c\le\frac{1}{4} $ is as in Lemma~\ref{lem:actualsimple}.
For $C$ sufficiently large,
$\|\theta\|_2\le\sqrt{p_n}\alpha\le\exp(-C\mathcal E)\le cC^{-n}h$
throughout the coefficient cube.
By \eqref{eq:coefficient-real-bound} and
Lemma~\ref{lem:actualsimple},  $Z_\theta\in\mathcal U_*$ and
$\mathcal A_{i,k,\theta}(h)\subset I_{i,k}$
for every $\theta\in[-\alpha,\alpha]^{p_n}$.
Fix $u_0\in I_{i,k}$.
Since $\log\frac1{ch}\le\log\frac1h+C_0$,
Proposition~\ref{prop:rightinverse} gives a right
inverse of $D_\theta\mathcal F(u_0,0)$ of norm
at most $\exp(C_0\mathcal E)$.

By Lemma~\ref{lem:maxvol}, select and fix $s$ original
columns of $D_\theta\mathcal F(u_0,0)$ forming an
invertible matrix $B$. Uniformly in $u_0$, we have
$$
 \begin{aligned}
 \norm{B^{-1}}&\le G:=\sqrt{s p_n}\exp(C_0\mathcal E)
\le\exp(C_1\mathcal E),\\
  \norm{D_{(u,\theta)}\mathcal F}+{}
 \norm{D^2_{(u,\theta)}\mathcal F}&\le H:=\exp(C_2n).
 \end{aligned}
$$
Take $r=\exp(-C_3\mathcal E)$. Choose $C_3$ and $C$
sufficiently large so that the domain and derivative estimates
of Proposition~\ref{prop:rightinverse} hold
on $B(u_0,4r)\times[-\alpha,\alpha]^{p_n}$ and
$G H(4r+\sqrt{p_n}\alpha)\le \frac{1}{4} $.
These choices are possible since $\mathcal E\ge n$,
$\log K_T=O(n)$, and
$\sqrt{p_n}\alpha\le\exp(-C\mathcal E)$.
For the selected coefficients $w$ and remaining
coefficients $v$, we obtain
$\norm{B^{-1}D_w\mathcal F(u,w,v)-I_{s}}
 \le G H(|u-u_0|+\norm{\theta}_2)\le\frac{1}{4}$.
Thus Lemma~\ref{lem:sliceinverse} applies uniformly
for $u\in B(u_0,4r)$ and
$v\in[-\alpha,\alpha]^{p_n-s}$.

\par\smallskip
\needspace{3\baselineskip}
\noindent
\emph{(2)  Measurability.}
We claim that $\mathcal E_{h,\kappa}$ is measurable.
Fix $(i,k)$ and write $S_\theta=S_{i,k,\theta}$.
By Definition~\ref{local return} and transversality, the joint domain
of $(u,\theta)\mapsto S_\theta(u)$ is relatively open in
$\R^q\times[-\alpha,\alpha]^{p_n}$. The conditions
$|u|\le r_0$, $|S_\theta(u)|<\frac{3r_0}{2} $ and
$|\tau_{i,t_k}^{Z_\theta}(u)-t_k|\le \frac{a}{4} $
define a locally closed  set of admissible pairs
$(u,\theta)$ in this domain.
By transversality and the choice of $h_0$, an intermediate
crossing at distance strictly less than $h$ from the terminal
point persists for all nearby  admissible pairs,
since its coordinate has norm less than $\frac{3r_0}{2}+h<2r_0$.
Hence terminal $h$-simplicity is relatively closed among
admissible pairs.
Imposing the two closed inequalities defining
$\mathcal E_{h,\kappa}$ therefore gives a locally closed set of
pairs in a finite-dimensional Euclidean space.
Both the set of exceptional pairs $(u,\theta)$ and its projection
onto the coefficient cube are countable unions of compact sets.
Taking the finite union over $(i,k)$ shows that
$\mathcal E_{h,\kappa}$ is Borel measurable.

\par\smallskip
\needspace{3\baselineskip}
\noindent
\emph{(3) The measure estimate.}
For each section $\Sigma_i$ and reference time $t_k$,
choose a maximal  $r\kappa$-separated subset of $I_{i,k}$.
By maximality, the closed balls of radius $r\kappa$
centered at these points cover $I_{i,k}$.
Since the open balls of radius  $\frac{r\kappa}{2} $ centered at
the selected points are pairwise disjoint and lie in
a fixed bounded subset of $\mathbb R^q$, there are
at most  $C(r\kappa)^{-q}$ centers for each pair $(i,k)$.
At each center $u_a$, fix the $s$ columns selected at
$(u_a,0)$ in part~(1).
All measure estimates use the same coefficient cube.

For an exceptional return at $u$, part~(1) gives
$u\in I_{i,k}$. Choose a center $u_a$ with $|u-u_a|\le r\kappa$.
Since $[u_a,u]\subset B(u_a,4r)$ and $rH\le1$,
$|\mathcal F(u_a,\theta)-\mathcal F(u,\theta)|\le Hr\kappa\le\kappa$.
Hence
\begin{align}\label{excepted}
    |S_\theta(u_a)-u_a|\le2\kappa,\quad
 \dist(DS_\theta(u_a),\mathcal Z_q)\le2\kappa.
\end{align}
Since $\mathcal Z_q$ is closed and
$\|DS_\theta(u_a)\|\le H+1\le C^n$, the set
$\{A\in\mathcal Z_q:\| A\|\le C^n+3\}$
contains a matrix $A$ satisfying
$\|DS_\theta(u_a)-A\|\le2\kappa$.
By~\eqref{eq:bad-cover} with $\varrho=\kappa$, we can cover this set by at most
$C^n \kappa^{-(q^2-1)}$ balls of radius $\kappa$, with centers $B_l$.
The balls of radius $C_q\kappa$ centered at $(0,B_l)$ in the
return jet space cover all return jets $\mathcal F(u_a,\theta)$
satisfying (\ref{excepted}).

At each $u_a$, fix the unselected coefficients $v$.
Lemma~\ref{lem:sliceinverse} bounds the measure of each inverse
image by $C_q(G\kappa)^s$ in the selected coefficients $w$.
Integrating over $v$ by Fubini's theorem and summing over
the covering balls, the centers $u_a$ and the pairs $(i,k)$, we obtain
\[
\frac{\Leb(\mathcal E_{h,\kappa})}{(2\alpha)^{p_n}}
 \le C(1+T)(r\kappa)^{-q}\,C^n\kappa^{-(q^2-1)}
 \frac{C_q(G\kappa)^s}{(2\alpha)^s}
 \le\exp(C\mathcal E)\alpha^{-s}\kappa.
\]
Here $s-q-(q^2-1)=1$ and
$r^{-1},G\le\exp(C\mathcal E)$.
The bound by one follows from normalization.

If $\exp(C\mathcal E)\alpha^{-s}\kappa<1$, the complement
of $\mathcal E_{h,\kappa}$ in the coefficient cube has positive
measure. Any parameter in it excludes all exceptional
separated returns simultaneously.

\end{proof}

The next corollary transfers the estimate to approximations of the
coefficient operator, as required for analytic perturbations.

Let $\mathcal V_n^Z:E_n\to\mathfrak X^{k_*}(M)$ be linear and denote
$\displaystyle
\|\mathcal V_n^Z\|_{E_n\to C^{k_*}}
=\sup_{\theta\in E_n,\;\|\theta\|_2=1}
\|\mathcal V_n^Z\theta\|_{C^{k_*}(M)}$.

\begin{corollary}\label{cor:rawoperatortransfer}
For every $C_0>0$, there exist constants $c,C_1,C_2>0$
such that the following holds for all $Z,T,h$ as in
Theorem~\ref{thm:badprob}, with $\mathcal E=n(1+\log\frac1h)$.
Suppose that
$\|\mathcal V_n^Z\|_{E_n\to C^{k_*}}\leq e^{C_0n}$
and that, for every $i,k$ and $u\in I_{i,k}$,
$$
\left\|D_\theta\mathcal F_{i,k}^{\mathcal V}(u,0)
-D_\theta\mathcal F_{i,k}^{\mathcal W}(u,0)\right\|
\leq c\exp(-C_1\mathcal E),
$$
where $\mathcal F^{\mathcal V}$ and $\mathcal F^{\mathcal W}$ are the return
jets associated with $Z_\theta^{\mathcal V}:=Z+\mathcal V_n^Z\theta$
and $Z_\theta^{\mathcal W}:=Z+\mathcal W_n^Z\theta$, respectively.
Then Theorem~\ref{thm:badprob} holds for $Z_\theta^{\mathcal V}$ with $C_2$
in place of $C$.
\end{corollary}
\begin{proof}
At parameter zero, $Z_\theta^{\mathcal V}=Z_\theta^{\mathcal W}=Z$.
Let $B,\widetilde B$ be the matrices formed by the same selected
columns of the parameter derivatives of the return jets for
$Z_\theta^{\mathcal W}$ and $Z_\theta^{\mathcal V}$, respectively.
For sufficiently large $C_1$ and small $c$, we have
$\norm{B^{-1}(\widetilde B-B)}\le \frac{1}{8}$.
The Neumann series yields
$$
\widetilde B^{-1}
 =[I+B^{-1}(\widetilde B-B)]^{-1}B^{-1},\quad
 \norm{\widetilde B^{-1}}\le\frac{8}{7}\norm{B^{-1}}.
$$
The operator bound in $C^{k_*}$ gives the same joint derivative
estimates and comparison between returns of $Z_\theta^{\mathcal V}$
and $Z$ as in Proposition~\ref{prop:rightinverse} and
Lemma~\ref{lem:actualsimple}. Decreasing the radii for the
initial points and coefficients by the prescribed exponential
factors restores~\eqref{eq:slice} on the same coordinate slices.
The proof of Theorem~\ref{thm:badprob} now applies with $C$ replaced by a
sufficiently large $C_2$.
\end{proof}

\section{Analytic approximation of perturbations}\label{sec:analytic}
In Sections~\ref{sec:hermite} and~\ref{sec:measure}, we constructed local perturbations and estimated the
measure of the exceptional set. In this section, we replace the smooth perturbation family with a real analytic one while retaining the quantitative estimates required for parameter exclusion.

\subsection{Analytic approximation and hyperbolicity}
The local perturbations vanish near the singularities of $Z_0$.
After spectral truncation, a linear correction restores their
zero values and first derivatives there. Suppose that
$\Sing(Z_0)=\{z_1,\ldots,z_m\}$. For any $C^1$ vector field $V$, define
$$
\JJ(V):=\bigl(V(z_\ell),\nabla V(z_\ell)\bigr)_{\ell=1}^m.
$$
This map records the first jets at the singularities. Here
$\nabla$ is the Levi-Civita connection of the fixed metric,
and the jet data carry a fixed Euclidean norm.

\begin{lemma}\label{lem:jet-correction}
There exists a linear right inverse $\RR$ of $\JJ$ whose range
is a finite dimensional space of real analytic vector fields.
Consequently, the operator $\CC=I-\RR\JJ$ satisfies
$$
\JJ\CC=0,\quad \CC^2=\CC.
$$
\end{lemma}

\begin{proof}
In coordinates centered at $z_\ell$, write $V=\sum_cV^c\partial_c$. The prescribed values
$V(z_\ell)=v$ and $\nabla V(z_\ell)=A$ are realized by setting
$$
V^a(z_\ell)=v^a,\quad
 \partial_bV^a(z_\ell)
   =A^a_{ b}-\sum_c\Gamma^a_{bc}(z_\ell)v^c.
$$
Here $\Gamma^a_{bc}$ are the Christoffel symbols of $\nabla$, $A^a_{ b}=(\nabla_{\partial_b}V)^a(z_\ell)$ and $a,b\in \{1,\cdots,d\}$.

Choose pairwise disjoint coordinate neighborhoods
$U_\ell$ of $z_\ell$ and smooth cutoff functions
$\chi_\ell$ supported in $U_\ell$ and equal to one
near $z_\ell$.
Multiply the affine vector field with components
$
V^a(x)=v^a+\sum_b\partial_bV^a(z_\ell)x^b
$
by $\chi_\ell$ and extend it by zero outside $U_\ell$.

Let $\mathfrak J=\bigoplus_{\ell=1}^{m}\bigl(T_{z_\ell}M\oplus\operatorname{End}(T_{z_\ell}M)\bigr)$ be the space of first order jet data at the singular points $z_1,\ldots,z_m$ of $Z_0$. Set $N_{\mathcal J}=\dim\mathfrak J$ and fix a basis
$e_1,\ldots,e_{N_{\mathcal J}}$ of $\mathfrak J$.
Using the construction above, one may find globally smooth vector fields $Y_1,\ldots,Y_{N_{\mathcal J}}$ such that
$\mathcal J(Y_j)=e_j.$
Sufficiently close analytic $C^1$ approximations $\widetilde Y_1,\ldots,\widetilde Y_{N_{\mathcal J}}$  still have an invertible matrix
$[\JJ(\widetilde Y_1)\cdots
\JJ(\widetilde Y_{N_{\mathcal J}})]$
of  jet values. Let $\RR$ be the inverse of the restriction of $\JJ$ to
$\operatorname{span}\{\widetilde Y_1,\ldots,
\widetilde Y_{N_{\mathcal J}}\}$.
Then $\JJ\RR=I$. Consequently,
$
\JJ\CC=\JJ-\JJ\RR\JJ=0$ and $
\CC^2=\CC-\RR\JJ\CC=\CC.
$
\end{proof}

Let $\iota=(\iota^1,\ldots,\iota^N):M\hookrightarrow\mathbb R^N$
be the real analytic embedding fixed in the introduction,
and let $\Pi(x)$ denote the ambient orthogonal projection
onto $T_xM$.
Choose Grauert tubes $M_\rho,M_{\rho_1}$ such that
$\overline{M_\rho}\subset M_{\rho_1}$ and
$Z_0$, $\iota$, $\Pi$, the metric, and the vector fields
spanning the range of $\RR$ in Lemma~\ref{lem:jet-correction}
extend holomorphically to a common neighborhood of
$\overline{M_{\rho_1}}$.
Fix a finite real analytic atlas on $M$ by restricting
larger charts to relatively compact subdomains.
We use local holomorphic extensions of these coordinate maps.
We also take $\overline{M_{\rho_1}}$ inside the common
extension domain of the scalar Laplace eigenfunctions~\cite{Paoletti}.
For bounded holomorphic vector fields on $M_\rho$, write $\|\cdot\|_{M_\rho}$ for the supremum norm computed in fixed local frames.
Cauchy's estimates in local coordinates on $M_\rho$ give
$\|V\|_{C^k(M)}\le C_{\rho,k}\|V\|_{M_\rho}$
for each fixed $k$.

Choose $R_0>0$ sufficiently small that the real restrictions of
$$
\mathcal B=\{Z:\|Z-Z_0\|_{M_\rho}<R_0,\quad Z|_M\text{ is real}\}
$$
belong to the reference neighborhood $\mathcal V_*$ of
Section~\ref{sec:returns}. Cauchy's estimate in $C^{k_*+2}$
ensures this inclusion. Thus a sufficiently small $C^{k_*}$
perturbation of any reference field remains in $\mathcal U_*$,
with a size bound independent of the field.
Write $\mathcal B_\nu$ for the concentric ball of radius $\nu R_0$.
We take reference fields in $\mathcal B_{\frac{1}{4} }$ and perturbation
families in $\mathcal B_{\frac{1}{2} }$.

By Proposition~\ref{thm:anchors} and the uniform
holomorphic flow estimates, the maps $\Phi_i^Z$,
$Z\in\mathcal B$, admit uniformly bounded holomorphic
extensions to a common complex neighborhood of
$\overline{B^q(4r_0)}\times[-4a,4a]$.
For $R_0$ sufficiently small, $D\Phi_i^Z$ is uniformly
invertible on this compact real domain.
Cauchy's estimates and the inverse function theorem
give uniformly bounded local holomorphic inverses
on balls of a common radius.

Jet evaluation and the finite dimensional range of $\RR$ give,
for each $k\ge1$,
$$
|\JJ V|\leq C\norm V_{C^1},\quad
 |\JJ V|\leq C_\rho\norm V_{M_\rho},\quad
 \norm{\RR v}_{C^k}+\norm{\RR v}_{M_\rho}\leq C_k|v|.
$$
Since $\CC=I-\RR\JJ$, these estimates imply that
$\CC$ is bounded in the real and complex norms
used below.
Since $\mathcal W_n^Z$ vanishes near $\Sing(Z_0)$,
$\JJ\mathcal W_n^Z=0$ and $\CC\mathcal W_n^Z=\mathcal W_n^Z$.

Let $b$ and $T_0$ be as chosen before Corollary~\ref{cor:nonsimple},
and fix $1<\sigma<b$. We prove the following
approximation theorem.

\begin{theorem}[Analytic perturbation]\label{thm:window}
Let $Z\in\mathcal B_{\frac{1}{4} }$, $T\ge T_0$, $0<h<1$, and
$0<\varepsilon<1$. There is a real analytic field
$W\in\mathcal B_{\frac{1}{2} }$ such that
$$
 \norm{W-Z}_{M_\rho}\le\varepsilon,\quad  \JJ(W-Z)=0.
$$
Every terminally $h$-simple admissible return of $W$ with actual return time
at most $T$ and transverse closing error at most $\e^{-Q}$ satisfies
$\hsv(DP^W)\ge\e^{-Q}$, where
\begin{equation}\label{eq:window-cost}
 Q=C_\sigma\left\{1+T\left(1+\log\frac{1}{h}\right)\right\}^{\sigma}
       +C_q\log\frac{1}{\varepsilon}.
\end{equation}
The constants $C_\sigma$ and $C_q$ are independent of
$Z$, $T$, $h$, $\varepsilon$, and the choice of admissible
return.
\end{theorem}
Here $DP^W$ denotes the derivative of the local return map at
its initial section coordinate. The same convention applies to
other vector fields below.

We construct the analytic coefficient operator before proving the theorem.

\subsection{Spectral approximation}
Fix $A>0$ and $\sigma>1$. A smooth vector field $V$ on $M$
belongs to the Gevrey space $G_A^\sigma$ if, for some $K>0$,
$$
\|D^l V\|_\infty \le K A^l(l!)^\sigma
\;\;\;\text{for every integer } l\ge 0.
$$
Here $\|D^l V\|_\infty$ is the maximum of the supremum norms
of all order $l$ partial derivatives of the components of $V$
in the fixed real analytic atlas on $M$.
For $V\in G_A^\sigma$, define
$$
\norm V_{G_A^\sigma}
 =\sup_{l\geq0}\frac{\norm{D^l V}_\infty}{A^l(l!)^\sigma}.
$$

We next choose the cutoff functions $\beta$ and $\chi$ to be of Gevrey class of order  $\sigma$ and to satisfy the support and normalization conditions of Section~\ref{sec:hermite}. Put $\kappa_\sigma=\frac{1}{\sigma-1}$ and set
$g(t)=\exp(-t^{-\kappa_\sigma})$ for $t>0$, and $g(t)=0$ for $t\leq0$.
On a complex disk $|z-t|<c_{\kappa_\sigma}t$, a branch of $z^{-\kappa_\sigma}$ has
real part at least $c't^{-\kappa_\sigma}$. Cauchy's estimate gives
\begin{align}\label{Cauchy}
    |g^{(\ell)}(t)|\leq \ell!(c_{\kappa_\sigma}t)^{-\ell}
                 \exp(-c't^{-\kappa_\sigma}).
\end{align}
Maximization over $t>0$ gives
$|g^{(\ell)}(t)|\le C^{\ell+1}(\ell!)^\sigma$, and (\ref{Cauchy})
shows that the extension of $g$  is flat at zero.
Consider the product
$\omega(t):=g(t)g(1-t)$.
Fix two numbers $-2a<s_0<s_1<-a$. Rescale and translate $[0,1]$ onto $[s_0,s_1]$, and set
$\beta(s)=\frac{1}{(s_1-s_0)I}\,
\omega\!\left(\frac{s-s_0}{s_1-s_0}\right),$ where $I=\int_0^1 \omega(u)\,\rd u>0.$
Let $r_1=\frac{5r_0}{2} $, and fix $r_1<R<3r_0$. We may take
$\chi(y)=H\!\left(\frac{R^2-|y|^2}{R^2-r_1^2}\right),$ where
$H(t)=\frac{1}{I}\int_{-\infty}^{t} \omega(u)\,\rd u.$
The Gevrey constants for $\beta$ and $\chi$
depend only on $\sigma$ and the fixed cutoff parameters.

In this section, $\Delta$ denotes the nonnegative scalar Laplace-Beltrami operator
of the fixed analytic metric. As in   Section \ref{sec:hermite}, write $\theta=(P_1,\ldots,P_J)\in E_n$ and $
\mathcal W_n^Z\theta=\sum_{i=1}^J W_i^Z(P_i).$ For $1\leq a\leq N$, let $f(x):=d\iota_x^a((\mathcal W_n^Z\theta)(x))$ be the $a$-th ambient component of $\mathcal W_n^Z\theta$.

\needspace{9\baselineskip}
\begin{lemma}\label{lem:gevrey-operator}
There are $A,C,A_1>0$ such that the following
estimates hold for every $Z\in\mathcal B_{\frac{1}{4}}$.
\begin{enumerate}
\item[\textup{(i)}] The perturbation operator satisfies
\begin{equation}\label{eq:gevrey-op}
    \|\mathcal W_n^Z\|_{E_n\to G_A^\sigma}
    \leq C^n.
\end{equation}
\item[\textup{(ii)}] For every $\theta\in E_n$ with $\|\theta\|_2\leq1$
and every ambient scalar component $f$ of $\mathcal W_n^Z\theta$,
we have
\begin{equation}\label{eq:laplace-iterates}
    \|\Delta^k f\|_{L^2}
    \leq C^n A_1^{2k}((2k)!)^\sigma,
    \quad k\geq0.
\end{equation}
\end{enumerate}
The constants $A,C,A_1$ are independent of $Z$ and $n$.
\end{lemma}
\begin{proof}
\emph{(1) Gevrey bounds.}
For $\|\theta\|_2=1$, choose $4r_0<r'<R'<1$,
so that $\mathbb D_{r'}^q\subset\mathbb D_{R'}^q$, where
$\mathbb D_{R'}^q$ denotes the complex polydisc of radius
$R'$ centered at the origin. Cauchy--Schwarz on
$\mathbb D_{R'}^q$ and Cauchy's estimates on
$\mathbb D_{r'}^q$ give
\begin{align}\label{G1}
\sup_{z\in\mathbb D_{r'}^q}\norm{D^lP_i(z)}
\leq C^n C_0^l l!
\end{align}
for $l\ge0$ and $1\le i\le J$,
with $C_0$ independent of degree.

By Leibniz's formula and the inequality
$\binom lj(j!)^\sigma((l-j)!)^\sigma\leq(l!)^\sigma$,
multiplication preserves Gevrey bounds of order $\sigma$,
with adjusted constants.
In fixed local coordinates, write
\[
f_i(y,s):=W_i^Z(P_i)\bigl(\Phi_i^Z(y,s)\bigr)
=\beta(s)\chi(y)\,D_y\Phi_i^Z(y,s)\,P_i(y).
\]
By~\eqref{G1}, the Gevrey bounds for $\beta,\chi$,
and the uniform analytic bounds for $D_y\Phi_i^Z$,
there is $A>0$ such that
$\|D^k f_i\|_\infty\leq C^n A^k(k!)^\sigma$
for $k\geq0$.

Set $\psi_i=(\Phi_i^Z)^{-1}$. Cauchy's estimates give
$\|D^j\psi_i\|_\infty\leq B^j j!$ for $j\geq1$,
with $B$ independent of $i$ and $Z$.
After increasing $B$ if necessary, the Fa\`a di Bruno
formula applied componentwise to
$W_i^Z(P_i)=f_i\circ\psi_i$ gives, for $\ell\ge1$,
$$
\frac{\|D^\ell(f_i\circ\psi_i)\|_\infty}{\ell!}
\le C^n B^\ell
\sum_{m=1}^{\ell}
\binom{\ell-1}{m-1}A^m(m!)^{\sigma-1}\le C^n[B(1+A)]^\ell(\ell!)^{\sigma-1}.
$$
Thus $\|D^\ell W_i^Z(P_i)\|_\infty
\leq C^n(A')^\ell(\ell!)^\sigma$ for $\ell\geq0$,
with $A'=B(1+A)$ independent of $n$ and $Z$.

Since each perturbation $W_i^Z(P_i)$ is compactly
supported in the flow box, its extension by zero
satisfies the same Gevrey bound.
Summing over the finitely many flow boxes and
increasing $A$ and $C$ if necessary gives~\eqref{eq:gevrey-op}.

\par\smallskip
\needspace{3\baselineskip}
\noindent
\emph{(2) Laplace iterates.}
  By \eqref{eq:gevrey-op} and the analyticity of $d\iota^a$, increasing $A$ and $C$ if necessary, we have
$\|\partial^\beta f\|_\infty
\leq C^n A^{|\beta|}(|\beta|!)^\sigma$
in each fixed coordinate chart, uniformly in $a$. In such a chart, write the scalar Laplace–Beltrami operator as
$L=\sum_{|\nu|\leq2}a_\nu\,\partial^\nu.$
Its coefficients are analytic and satisfy
$\|\partial^\beta a_\nu\|_\infty
\leq C_0B^{|\beta|}|\beta|!.$

Choose $H\geq\max\{A,2B,1\}$.
We prove by induction on $k$ that, for every $l\geq0$,
\begin{align}\label{sumindu}
    \max_{|\beta|=l}\norm{\partial^\beta L^k f}_\infty
 \leq  C^n C_L^k H^{l+2k}((l+2k)!)^\sigma,
\end{align}
where $C_L$ is independent of $k$ and $l$.
For the induction from $k$ to $k+1$, fix $\beta$ with $|\beta|=l$ and set $ m=l+2k+2$. Fix a coefficient $a_\nu$ of $L$ and estimate its contribution
$\partial^\beta\!\left(a_\nu\,\partial^\nu L^k f\right).$
We expand this derivative by Leibniz’s formula and group the terms according to the number $j$ of the $l$ derivatives that fall on $a_\nu$.
 For this fixed $a_\nu$, summing over $j=0,\ldots,l$ gives
$$
\left\|\partial^\beta\!\left(a_\nu\,\partial^\nu L^k f\right)\right\|_\infty \leq C^n C_L^k C_0 H^m
\sum_{j=0}^{l}
\left(\frac{B}{H}\right)^j
\binom{l}{j}j!\,((m-j)!)^\sigma.
$$
Because $l\leq m$ and $\sigma\geq1$,
$\binom lj j!((m-j)!)^\sigma
 \leq \frac{m!}{(m-j)!}((m-j)!)^\sigma
 \leq (m!)^\sigma.$
The sum of $(\frac{B}{H})^j$ from $0$ to $l$ is at most two. Taking $C_L$ at least twice
$C_0$ times the number of coefficients of $L$ proves (\ref{sumindu}).
The constants in (\ref{sumindu}) can be chosen uniformly by the finiteness of the atlas.
Taking $l=0$ in (\ref{sumindu}) and setting $A_1=H\sqrt{C_L}$, we obtain  $
\|\Delta^k f\|_{L^2}
\leq \operatorname{vol}(M)^{\frac{1}{2} } C^n A_1^{2k}((2k)!)^\sigma$, where $\operatorname{vol}(M)$ is the volume of $M$.
 Increasing $C$ if necessary to absorb
$\operatorname{vol}(M)^{\frac{1}{2} }$, we obtain \eqref{eq:laplace-iterates}
with the same constant $C$ as in \eqref{eq:gevrey-op}. See also the Gevrey spectral characterization in
\cite[Theorems 2.3 and 2.4, Corollary 2.5]{DR}.
\end{proof}

  Choose a real orthonormal basis $\{\varphi_j\}_{j\ge 0}$ of scalar Laplace eigenfunctions of $\Delta$,
with $\Delta\varphi_j=\mu_j^2\varphi_j$ and $\mu_j\ge0$, counting
multiplicity.
Via the fixed embedding $\iota:M\hookrightarrow\mathbb R^N$, regard a tangent field $V$ on $M$ as the $\mathbb R^N$-valued function $x\mapsto d\iota_x(V(x))$ on $M$ and,
using the projection $\Pi$ fixed above, define componentwise
$$
(\mathcal A_\Lambda V)(x)
   =\Pi(x)\sum_{\mu_j\leq\Lambda}
              \langle V,\varphi_j\rangle_{L^2}\varphi_j(x),
 \quad  \Lambda\geq1,\,x\in M.
$$
Here $\langle V,\varphi_j\rangle_{L^2}$ is the vector of
$L^2$ inner products of the ambient components with $\varphi_j$.
The projection $\Pi$ makes the truncated field tangent to $M$.
Since both $\Pi$ and the finite
spectral sum are real analytic, so is
$\mathcal A_\Lambda V$.
Since $\CC\mathcal W_n^Z=\mathcal W_n^Z$, we have
\begin{equation}\label{eq:correction-identity}
 \CC\mathcal A_\Lambda\mathcal W_n^Z-\mathcal W_n^Z
 =\CC(\mathcal A_\Lambda\mathcal W_n^Z-\mathcal W_n^Z).
\end{equation}
And $\JJ\CC\mathcal A_\Lambda\mathcal W_n^Z=0$ by $\JJ\CC=0$. The following estimates control the real approximation error and the
complex operator norm on the same coefficient space $E_n$.

\begin{proposition}\label{prop:spectral-regularization}
For $Z\in\mathcal B_{\frac{1}{4} }$ and $\Lambda\ge1$,
\begin{align}
 \norm{\CC\mathcal A_\Lambda\mathcal W_n^Z-
            \mathcal W_n^Z}_{E_n\to C^{k_*}}
 &\le C\exp(Cn-c\Lambda^{\frac{1}{\sigma}}),\label{eq:spectral-tail}\\
 \sup_{\|\theta\|_2\le1}
 \norm{\CC\mathcal A_\Lambda\mathcal W_n^Z\theta}_{M_\rho}
 &\le C\exp(Cn+C\Lambda),\label{eq:spectral-complex}
\end{align}
where  $C$ and $c$ are independent of $Z$,  $n$ and $\Lambda$.
\end{proposition}
\begin{proof}
\emph{(1) Real approximation.}
 Let $V=\mathcal W_n^Z\theta$, fix $\norm\theta_2\leq1$, an ambient coordinate $1\le a\le N$, and set
$f(x)=d\iota_x^a(V(x)).$ For $\mu_j>0$, the fact that $\Delta$ is self-adjoint and
\eqref{eq:laplace-iterates} give, for every $k\geq0$,
\begin{align}\label{inner}
    |\langle f,\varphi_j\rangle_{L^2}|
 =\mu_j^{-2k}|\langle\Delta^kf,\varphi_j\rangle_{L^2}|
 \leq C^n\left(\frac{A_1}{\mu_j}\right)^{2k}((2k)!)^\sigma.
\end{align}
Put $\xi_j=(\frac{\mu_j}{2A_1} )^{\frac{1}{\sigma}}$. If $\xi_j\geq4$, choose
$k=\lfloor \frac{\xi_j}{2} \rfloor$, so that $\frac{\xi_j}{2}\leq2k\leq \xi_j$ and $A_1\frac{(2k)^\sigma}{\mu_j} \leq \frac{1}{2}$.
Since $(2k)!\leq(2k)^{2k}$, the upper bound of ~(\ref{inner}) is at most
$C^n2^{-2k}\leq C^n\exp(-c\mu_j^{\frac{1}{\sigma} })$.
If $\xi_j<4$, use $\norm f_{L^2}\leq C^n$.
Thus, uniformly in $j$, $Z$, and $\theta$,
$$
|\langle f,\varphi_j\rangle_{L^2}|
 \leq C^n\exp\left(-c\mu_j^{\frac{1}{\sigma}}\right).
$$

Weyl's law and elliptic estimates for
the fixed derivative order give
$
\#\{j:\mu_j\leq R\}\leq C(1+R)^d
 $ and $  \norm{\varphi_j}_{C^{k_*}}\leq C(1+\mu_j)^C,$
where $C>0$ is independent of $R$ and $j$.
Consequently, we have
$$
\left\|\sum_{\mu_j>\Lambda}
\langle f,\varphi_j\rangle\varphi_j\right\|_{C^{k_*}}
\leq C^n\sum_{l\geq\lfloor\Lambda\rfloor}
       (l+2)^C\exp(-c l^{\frac{1}{\sigma}})
 \leq C\exp\left(Cn-c'\Lambda^{\frac{1}{\sigma}}\right).
$$
The last inequality follows by bounding $(l+2)^C e^{-c l^{\frac{1}{\sigma} }}$ by $C_1 e^{-c_1 l^{\frac{1}{\sigma}}}$ for some $0<c_1<c$ and comparing the resulting tail sum with $\int_{\lfloor\Lambda\rfloor}^{\infty} e^{-c_1 t^{\frac{1}{\sigma}}}\,\rd t$, which yields the stated bound with $0<c'<c_1$.
Since $\Pi V=V$ for tangent fields, boundedness of $\Pi,\CC$
and~\eqref{eq:correction-identity} give~\eqref{eq:spectral-tail}.

\par\smallskip
\needspace{3\baselineskip}
\noindent
\emph{(2) Complex bounds.}
All eigenfunctions extend to a common small Grauert tube.
On the smaller tube $M_\rho$, we claim that
\begin{equation}\label{eq:eigenfunction-complex-bound}
\|\varphi_j^{\mathbb C}\|_{M_\rho}
\leq Ce^{\rho_1\mu_j}.
\end{equation}
Here $\varphi_j^{\C}$ denotes the holomorphic extension of
$\varphi_j$. The boundedness of the complexified Poisson operator $P^{\rho_1}$ from $L^2(M)$ to $L^2(\partial M_{\rho_1})$ gives
$$
\|\varphi_j^{\C}\|_{L^2(\partial M_{\rho_1})}=\|e^{\rho_1\mu_j}P^{\rho_1}\varphi_j\|_{L^2(\partial M_{\rho_1})}
 \le C\e^{\rho_1\mu_j}\|\varphi_j\|_{L^2(M)}
 =C\e^{\rho_1\mu_j},
$$
as in~\cite[\S1, (18) and (19)]{Paoletti}, where $\rho<\rho_1 $ and $\overline{M_\rho}\subset M_{\rho_1}$.
The boundary Poisson kernel $K(z,\zeta)$ for a fixed smooth K\"ahler metric
is bounded when its interior variable $z$ lies in
$\overline{M_\rho}$. Applying $K(z,\zeta)$ to the subharmonic function
$|\varphi_j^{\C}|^2$, for $z\in M_\rho$,
\begin{align*}
|\varphi_j^{\mathbb C}(z)|^2
\leq \int_{\partial M_{\rho_1}}
K(z,\zeta)|\varphi_j^{\mathbb C}(\zeta)|^2\rd S(\zeta)
\leq C_{\rho,\rho_1}
\|\varphi_j^{\mathbb C}\|_{L^2(\partial M_{\rho_1})}^2\le C\e^{2\rho_1\mu_j}.
\end{align*}
Taking square roots and   the supremum over $z\in M_\rho$, ~\eqref{eq:eigenfunction-complex-bound} holds.

For the truncated sum it suffices to use
$|\langle f,\varphi_j\rangle|\leq C^n$. The polynomial eigenvalue
count and~\eqref{eq:eigenfunction-complex-bound} give
$$
\left\|\sum_{\mu_j\leq\Lambda}
          \langle f,\varphi_j\rangle\varphi_j^{\C}\right\|_{M_\rho}
\leq C^{n}C(1+\Lambda)^Ce^{\rho_1\Lambda}
\leq C\exp(Cn+C'\Lambda).
$$
Applying the bounds for $\Pi$ and $\CC$ in the $M_\rho$ norm and taking
the supremum over $\|\theta\|_2\leq1$ gives \eqref{eq:spectral-complex}.
\end{proof}

\subsection{Analytic perturbation estimates}
We first bound the change in the parameter derivative of the
return jet by the real operator error. This allows us to apply
Corollary~\ref{cor:rawoperatortransfer} to the analytic family.
Recall $t_*$ from ~\eqref{eq:time-buffers}.

Let $T\ge1$ and fix a section $\Sigma_i$.
Consider a return of $Z$ satisfying the
enlarged admissibility conditions, with initial coordinate $u$
and reference time $t_k\in[\frac{t_*}{2},T+1]$.
$$
\mathcal F^{\mathcal V}(u,\theta)
=\bigl(P^{\mathcal V\theta}(u)-u,D_uP^{\mathcal V\theta}(u)\bigr)
\quad\text{and}\quad
\mathcal F^{\mathcal W}(u,\theta)
=\bigl(P^{\mathcal W\theta}(u)-u,D_uP^{\mathcal W\theta}(u)\bigr)
$$
are the return jets for the families $Z+\mathcal V\theta$
and $Z+\mathcal W\theta$,
where $\mathcal V,\mathcal W:E_n\to\mathfrak X^{k_*}(M)$
are bounded linear operators, and we write
$P^{\mathcal V\theta}:=P_{i,t_k}^{Z+\mathcal V\theta}$
and
$P^{\mathcal W\theta}:=P_{i,t_k}^{Z+\mathcal W\theta}$.

\begin{lemma}\label{lem:response-continuity}
Let $Z\in\mathcal B_{\frac{1}{4}}$.
There exist $r,\varepsilon>0$ such that, for every
$\theta\in E_n$ with $\|\theta\|_2<\varepsilon$,
both return maps $P^{\mathcal V\theta}$ and
$P^{\mathcal W\theta}$ are defined on $B(u,r)$, and
\begin{equation}\label{eq:response-continuity}
 \norm{D_\theta\mathcal F^{\mathcal V}(u,0)
             -D_\theta\mathcal F^{\mathcal W}(u,0)}
 \le C\e^{CT}
             \norm{\mathcal V-\mathcal W}_{E_n\to C^{k_*}}.
\end{equation}
The constant depends only on the fixed bounds for the return maps.
\end{lemma}

\begin{proof}
For $(\eta,\zeta)\in E_n\times E_n$, consider the family
$Z+\mathcal V\eta+\mathcal W\zeta$.
Since $Z\in\mathcal B_{\frac{1}{4}}\subset\mathcal V_*$
and $\mathcal V,\mathcal W$ are bounded, this family
lies in $\mathcal U_*$ for sufficiently small
$(\eta,\zeta)$.
By Remark~\ref{Rm3.5} and~\eqref{afrede}
with $E=E_n\times E_n$, the local return map
$(y,\eta,\zeta)\mapsto P_{\eta,\zeta}(y)$
is jointly $C^2$ near $(u,0,0)$.

For $v\in E_n$, differentiating along
$(\eta,\zeta)=(sv,-sv)$ at $s=0$ gives
$$
 \bigl(D_\theta\mathcal F^{\mathcal V}(u,0)
 -D_\theta\mathcal F^{\mathcal W}(u,0)\bigr)v
 =\left.\frac{\rd}{\rd s}\right|_{s=0}
 \bigl(P_{sv,-sv}(u)-u,D_uP_{sv,-sv}(u)\bigr).
$$
Since $P_{sv,-sv}$ is the return map of
$Z+s(\mathcal V-\mathcal W)v$, Remark~\ref{Rm3.5}
and~\eqref{eq:mapcomparison} give
$\|P_{sv,-sv}-P_{0,0}\|_{C^1}
\le K_T^C|s|\|(\mathcal V-\mathcal W)v\|_{C^2}$
for sufficiently small $|s|$.
Dividing by $|s|$ and letting $s\to0$, we obtain
$$
 \bigl|\bigl(D_\theta\mathcal F^{\mathcal V}(u,0)
 -D_\theta\mathcal F^{\mathcal W}(u,0)\bigr)v\bigr|
 \le CK_T^C\|(\mathcal V-\mathcal W)v\|_{C^2}
 \le C\e^{CT}\|\mathcal V-\mathcal W\|_{E_n\to C^{k_*}}
       \|v\|_2.
$$
Taking the supremum over $\|v\|_2\le1$
proves~\eqref{eq:response-continuity}.
\end{proof}

We now combine these estimates with parameter exclusion to prove
Theorem~\ref{thm:window}.

\begin{proof}[Proof of Theorem~\ref{thm:window}]
It suffices to use $\min\{h,\frac{h_0}{2}\}$ and
$\min\{\varepsilon,\frac{R_0}{4}\}$ in place of $h,\varepsilon$.
We retain the same notation and absorb the fixed changes into
the constants. Write
$\mathcal V_n^Z:=\mathcal C\mathcal A_\Lambda\mathcal W_n^Z$.

\par\smallskip
\needspace{3\baselineskip}
\noindent
\emph{(1) Spectral approximation.}
Take $n=\lceil C_*(1+T)\rceil$ as in
Section~\ref{sec:hermite} and put
$\mathcal E=n(1+\log\frac{1}{h})$.
Since $k_*$ is fixed, \eqref{eq:spectral-tail}
and~\eqref{eq:gevrey-op} give
\begin{equation}\label{opnorm}
\|\mathcal V_n^Z\|_{E_n\to C^{k_*}}\leq C^n.
\end{equation}

For every $i,k$ and $u_0\in I_{i,k}$, where $I_{i,k}$
is defined in the proof of Theorem~\ref{thm:badprob},
Lemma~\ref{lem:response-continuity} and \eqref{eq:spectral-tail} give
\begin{align*}
\|D_\theta\mathcal F^{\mathcal V_n^Z}(u_0,0)
-D_\theta\mathcal F^{\mathcal W_n^Z}(u_0,0)\|
 \leq Ce^{CT}
\|\mathcal V_n^Z-\mathcal W_n^Z\|_{E_n\to C^{k_*}}
 \leq C\exp(CT+Cn-c\Lambda^{\frac{1}{\sigma}}).
\end{align*}
Since $1+T\le Cn$ and $n\le\mathcal E$,
we take $\Lambda=\lceil C'(1+\mathcal E)^\sigma\rceil$,
with $C'$ sufficiently large to ensure the second
hypothesis of Corollary~\ref{cor:rawoperatortransfer}.

\par\smallskip
\needspace{3\baselineskip}
\noindent
\emph{(2) Bounds on the analytic perturbations.}
By~\eqref{eq:spectral-complex}, it follows that
$\|\mathcal V_n^Z\theta\|_{M_\rho}
\leq \exp\!\bigl[C_0(1+\mathcal E)^\sigma\bigr]\|\theta\|_2$.
Choose the coefficient cube
$[-\alpha,\alpha]^{p_n}$ with
$
 \alpha=\varepsilon p_n^{-1}
             \exp[-C_1(1+\mathcal E)^\sigma].
$
Take $C_1\geq C_0$, increasing it below as needed.
For every vector in $[-\alpha,\alpha]^{p_n}$,
$\norm\theta_2\leq\sqrt{p_n}\alpha$, and hence
\begin{align}\label{b4}
    \norm{\mathcal V_n^Z\theta}_{M_\rho}
 \leq\varepsilon p_n^{-\frac{1}{2}}
      \exp[-(C_1-C_0)(1+\mathcal E)^\sigma]
 \leq\varepsilon.
\end{align}
Since $Z\in\mathcal B_{\frac{1}{4}}$ and
$\varepsilon\leq \frac{R_0}{4}$,
$Z_\theta:=Z+\mathcal V_n^Z\theta\in\mathcal B_{\frac{1}{2}}$.
Since $(1+\mathcal E)^\sigma\ge\mathcal E$ bounds both $n$
and $\log\frac{1}{h}$, a sufficiently large $C_1$ gives
$\alpha\leq p_n^{-1}\exp(-C\mathcal E)$ and
$\sqrt{p_n}\alpha\leq c\exp(-Cn)h$.
Since $\log K_T=O(1+T)$, $n=\lceil C_*(1+T)\rceil$ and
$\mathcal E\geq n$, we may further increase $C_1$ so that
\begin{align}\label{b3}
    \|Z_\theta-Z\|_{C^2}
\leq \norm{\mathcal V_n^Z\theta}_{C^2}
 \le C^n\sqrt{p_n}\alpha\le cK_T^{-C},
 \quad \theta\in[-\alpha,\alpha]^{p_n},
\end{align}
with $c,C$ chosen to satisfy Lemma~\ref{lem:return}.
For each $i,k$ and $u_0\in I_{i,k}$, Lemma~\ref{lem:return} and Remark~\ref{Rm3.5} give a common
neighborhood of $u_0$ on which
$P_{i,t_k}^{Z_\theta}$ is defined for all
$\theta\in[-\alpha,\alpha]^{p_n}$.

\par\smallskip
\needspace{3\baselineskip}
\noindent
\emph{(3) Parameter selection.}
Apply Theorem~\ref{thm:badprob} to the family
$(Z_\theta)_{\theta\in[-\alpha,\alpha]^{p_n}}$ through
Corollary~\ref{cor:rawoperatortransfer}, with
$$
\kappa=\frac{1}{4}\exp(-C\mathcal E)\alpha^s,
$$
where $C$ is sufficiently large for the estimate
given by Corollary~\ref{cor:rawoperatortransfer} and $s=q+q^2$.
The exceptional set $\mathcal E_{h,\kappa}$ has normalized measure at most
$\frac{1}{4}$.
Choose a coefficient vector
$\theta_*\in[-\alpha,\alpha]^{p_n}\setminus\mathcal E_{h,\kappa}$ and put
$W=Z_{\theta_*}$.
For every terminally $h$-simple admissible return
of $W$ to $\Sigma_i$ with reference time $t_k$ and
transverse closing error at most $\kappa$, we have
$\dist(DP_{i,t_k}^W,\mathcal Z_q)>\kappa$ and
$\norm{DP_{i,t_k}^W}\leq C^n$.
Lemma~\ref{lem:badconvert} gives
\begin{align}\label{hyp}
\hsv(DP_{i,t_k}^W)\geq c_q\kappa^q\exp(-Cn).
\end{align}
For every terminally $h$-simple admissible return of $W$
with actual return time $p\leq T$ and transverse closing
error at most $\kappa$, Lemma~\ref{lem:time-grid} (ii) provides
a grid time $t_k$ selecting the same section crossing.
Since the two representations with reference times
$p$ and $t_k$ give the same local return map and
orbit segment, terminal $h$-simplicity is preserved.
Thus \eqref{hyp} holds for all such returns of $W$.

By the choices of $\kappa$ and $\alpha$,
$$
\log\frac1\kappa=\log 4+C\mathcal E
+s\log\frac1\varepsilon+s\log p_n
+sC_1(1+\mathcal E)^\sigma.
$$
Since $\log p_n\leq C\log(2+n)$ and $\mathcal E\geq n$,
we obtain
$
\log\frac1\kappa
\leq C(1+\mathcal E)^\sigma
+s\log\frac1\varepsilon.
$
Since $n=\lceil C_*(1+T)\rceil$ and
$\mathcal E=n(1+\log\frac1h)$, we may choose
$C_\sigma$ and $C_q$ in \eqref{eq:window-cost}
sufficiently large so that
$
Q\geq\max\left\{
\log\frac1\kappa,\,
q\log\frac1\kappa+Cn+\log\frac1{c_q}
\right\}.
$
Consequently,
$$
e^{-Q}\leq\min\{\kappa,c_q\kappa^q e^{-Cn}\},
$$
and~\eqref{hyp} gives the hyperbolicity estimate.
Finally, by \eqref{b4} and $\JJ\CC=0$, we have
$
\|W-Z\|_{M_\rho}
=\|\mathcal V_n^Z\theta_*\|_{M_\rho}
\leq\varepsilon
$
and
$
\JJ(W-Z)
=\JJ\CC\mathcal A_\Lambda\mathcal W_n^Z\theta_*=0.
$
\end{proof}

\section{Construction of the analytic limit}\label{sec:induction}
Starting with the real analytic vector field $Z_0$
chosen after Lemma~\ref{lem:initial-field}, we
inductively construct a sequence of real analytic vector fields
satisfying the near return hyperbolicity condition in
Definition~\ref{def:certificate} on successively longer time
intervals. Their holomorphic extensions converge uniformly
on a fixed complex neighborhood of $M$. The restriction of
the limit to $M$ defines a real analytic vector field $Y$
that approximates $X$ in the $C^r$ topology.
Moreover, we obtain a quantitative lower bound on the
hyperbolicity of each periodic orbit of $Y$ in terms of
its least period.

\subsection{Extension of near return hyperbolicity}
Retain $b$, $T_0$, and $\sigma$ as in Section~\ref{sec:analytic}.
Let $c_0,C_0>0$ denote the constants $c,C$ in \eqref{eq:freeze}, respectively. Choose
$C_\rho\ge1$ such that  every bounded holomorphic vector field $V$ on $M_\rho$ whose restriction to $M$ is real satisfies
$\max\{\|V\|_{C^2},\|V\|_{C^r}\}\le C_\rho\|V\|_{M_\rho}$.
These constants remain fixed in this section.

\begin{proposition}[Extension of near return hyperbolicity]
\label{prop:one-step}
There are constants $c_1>0$ and $C_\sigma,C,L_0\ge1$
with the following property.
Let $Z\in\mathcal B_{\frac{1}{4}}$ satisfy
$\HH_Z(T,\e^{-D},\e^{-A})$ for $T\ge T_0$ and $D,A\ge1$.
If
\begin{equation}\label{eq:step-freeze-budget}
 0<\varepsilon\le c_1\e^{-C_0T}
 \min\{\e^{-D},\e^{-A}\},
\end{equation}
then there exist a real analytic vector field $W\in\mathcal B_{\frac12}$ and
numbers $A'\ge A+1$, $D'\ge D+1$ such that
$\norm{W-Z}_{M_\rho}\le\varepsilon$,
$\JJ(W-Z)=0$, and
$ \HH_W(bT,\e^{-D'},\e^{-A'}).$

Moreover, $A'$ and $D'$ can be chosen to satisfy
\begin{equation}\label{eq:one-cost}
 A'\le C_\sigma\{1+T(T+D+A)\}^\sigma
       +C\log\frac{1}{\varepsilon},
\end{equation}
and $D'=L_0(bT+A')$.
\end{proposition}

\begin{proof}
Choose $c_1\le\min\{\frac{c_0}{C_\rho},1\}$.
Set $\delta=\frac{e^{-D}}2$ and $\gamma=\frac{e^{-A}}2$, and choose
$h$ and $\epsilon_*$ as in~\eqref{eq:hchoice}, with $c,C$
from Corollary~\ref{cor:nonsimple} chosen so that $c\leq1$.
By~\eqref{eq:hchoice} and~\eqref{eq:hlog},
$$
\epsilon_*\leq
\min\{\delta,\gamma,ce^{-CT}\gamma^q\},
\quad
\log\frac1h+\log\frac1{\epsilon_*}
\leq 4C'(T+D+A).
$$

Apply Theorem~\ref{thm:window} with time bound $bT+1$,
separation size $h$ and approximation bound $\varepsilon$.
We obtain a real analytic vector field
$W\in\mathcal B_{\frac{1}{2}}$ satisfying
$\|W-Z\|_{M_\rho}\leq\varepsilon$ and $\mathcal J(W-Z)=0$.
By~\eqref{eq:step-freeze-budget},
we have $\|W-Z\|_{C^2}
\leq C_\rho\varepsilon
\leq c_0e^{-C_0T}\min\{e^{-D},e^{-A}\}$.
Hence Theorem~\ref{thm:freeze} gives
$\mathsf H_W(T,\delta,\gamma)$.

Let $Q$ be the exponent in~\eqref{eq:window-cost} for the above choice
of $bT+1,\,h,\,\sigma,\,\varepsilon$ and set
$
A'=1+\max\left\{Q,\log\frac1{\epsilon_*}\right\}.
$
Then $A'\geq\max\{A+1,D+1\}$, and~\eqref{eq:one-cost} follows
from~\eqref{eq:window-cost} and~\eqref{eq:hlog}.
Since
$
e^{-A'}\leq
\min\{e^{-Q},\epsilon_*,ce^{-CT}\gamma^q\},
$
Theorem~\ref{thm:window} and Corollary~\ref{cor:nonsimple},
applied to terminally $h$-simple and terminally
non-$h$-simple returns, respectively, imply that every
admissible return of $W$ with actual return time $p\leq bT+1$,
using $p$ as its reference time, satisfies
\begin{equation}\label{8.3}
|P_{i,p}^W(u)-u|\leq e^{-A'}
\quad\Longrightarrow\quad
\hsv(DP_{i,p}^W(u))\geq e^{-A'}.
\end{equation}

Set $D'=L_0(bT+A')$, where $L_0\geq1$ is a sufficiently
large fixed constant such that
\begin{equation}\label{8.4}
e^{-D'}\leq cK_{bT}^{-C},
\quad
Ce^{-D'}<
\min\left\{e^{-A'},\frac a4,\frac{r_0}{2}\right\},
\end{equation}
with $c,C$ as in Lemma~\ref{lem:return}.
\eqref{8.4} is possible since
$\log K_{bT}=O(T+1)$ and $D'-A'\geq L_0bT$.
Clearly, $D'\geq D+1$.

Now let $x=\sigma_i(u)\in\mathcal S$ and $t\in[t_*,bT]$
satisfy
$
\dist(\phi_t^W(x),x)\leq e^{-D'}.
$
By Lemma~\ref{lem:return} and~\eqref{8.4}, the return is admissible
and its actual return time $p=\tau_{i,t}^W(u)$ satisfies
$p\leq bT+1$, and
$|P_{i,t}^W(u)-u|\leq e^{-A'}$.
By Remark~\ref{Rm3.2} (3), $P_{i,t}^W=P_{i,p}^W$ near $u$.
Thus~\eqref{8.3} gives
$\hsv(DP_{i,t}^W(u))\geq e^{-A'}$,
proving $\mathsf H_W(bT,e^{-D'},e^{-A'})$.
\end{proof}

\subsection{Inductive construction}
The initial field $Z_0$ has only hyperbolic
periodic orbits.
For bounded reference times, continuity and compactness
then give the following uniform hyperbolicity estimate
for near returns.

\begin{lemma}\label{lem:initial-certificate}
For every $T\ge1$, there exist $0<\delta,\gamma\le1$ such that
$ \HH_{Z_0}(T,\delta,\gamma)$
holds.
\end{lemma}

We now iterate Proposition~\ref{prop:one-step}
on the time intervals $[t_*,T_0 b^j]$.
For $j\ge0$ write $T_j=T_0 b^j$, $D_j=L_0(T_j+A_j)$,
$\delta_j=\e^{-D_j}$ and $\gamma_j=\e^{-A_j}$.
By Lemma~\ref{lem:initial-certificate}, choose $A_0\ge1$ large
enough for $\HH_{Z_0}(T_0,\delta_0,\gamma_0)$.
Fix $0<\varepsilon_*\le\min\{1,c_1\}$ so that
\[
 \frac{\varepsilon_*}{1-\e^{-1}}
 <\min\left\{\frac{R_0}{4},\frac{\varepsilon}{2C_\rho},
                         \frac{c_0}{C_\rho}\right\}.
\]
Given $Z_j\in\mathcal B_{1/4}$ satisfying
$\HH_{Z_j}(T_j,\delta_j,\gamma_j)$, set
$\varepsilon_j=\varepsilon_*\e^{-C_0T_j-D_j}$.
Since $D_j\ge A_j$, the bound~\eqref{eq:step-freeze-budget} holds for
$\varepsilon_j$. Apply Proposition~\ref{prop:one-step} and take
$Z_{j+1}=W$, $A_{j+1}=A'$ and $D_{j+1}=D'=L_0(T_{j+1}+A')$.
Then $\HH_{Z_{j+1}}(T_{j+1},\delta_{j+1},\gamma_{j+1})$ holds,
$\JJ(Z_{j+1}-Z_j)=0$ and $\|Z_{j+1}-Z_j\|_{M_\rho}\le\varepsilon_j$.

As $D_{j+1}\ge D_j+1$, we have $\varepsilon_{j+1}\le\e^{-1}\varepsilon_j$.
Thus after step $m$, for $0\le i\le m$,
\begin{equation}\label{eq:finite-tail}
 \sum_{j=i}^{m}\|Z_{j+1}-Z_j\|_{M_\rho}
 \le \sum_{j=i}^m\varepsilon_j
 \le \frac{\varepsilon_i}{1-\e^{-1}} .
\end{equation}
Taking $i=0$ gives $\|Z_{m+1}-Z_0\|_{M_\rho}<\frac{R_0}{4} $.
Hence each new field belongs to $\mathcal B_{\frac{1}{4} }$ and the induction
continues.

\subsection{Quantitative hyperbolicity of the limit}
\leavevmode\begingroup
By~\eqref{eq:finite-tail}, the fields $Z_j$ converge uniformly on
$M_\rho$ to a holomorphic vector field $Y$ with real restriction and
$\|Y-Z_0\|_{M_\rho}\le\frac{\varepsilon_*}{1-\e^{-1}} <\frac{R_0}{4} $.
Cauchy's estimates give $\|Y-Z_0\|_{C^r}<\frac{\varepsilon}{2} $, whence
$\|Y-X\|_{C^r}<\varepsilon$. Since $\JJ(Z_{j+1}-Z_j)=0$
at every step, convergence in $C^1$ gives $\JJ(Y-Z_0)=0$.
Lemma~\ref{lem:isolation} then implies that $Y$ has the same singularities
and linearizations as $Z_0$.

For every $i$, the same tail estimate gives
\[
 \|Y-Z_i\|_{C^2}\le\frac{C_\rho\varepsilon_i}{1-\e^{-1}}
 \le c_0\e^{-C_0T_i}\min\{\delta_i,\gamma_i\}.
\]
Thus Theorem~\ref{thm:freeze} gives
\begin{equation}\label{eq:limit-cert}
 \HH_Y(T_i,\frac{\delta_i}{2} ,\frac{\gamma_i}{2} ),\quad i\ge0 .
\end{equation}

Since $\log\frac{1}{\varepsilon_j} =C_0T_j+D_j+\log\frac{1}{\varepsilon_*} $ and
$D_j=L_0(T_j+A_j)$, \eqref{eq:one-cost} yields
\[
 2+A_{j+1}\le C_{\varepsilon_*} T_j^{2\sigma}(2+A_j)^\sigma .
\]
Hence $B_j=\log(2+A_j)$ satisfies $B_{j+1}\le\sigma B_j+C(j+1)$,
with $C$ independent of $j$. Dividing by $\sigma^{j+1}$ and summing
gives $B_j\le C\sigma^j$ since $\sum_{j\ge0}(j+1)\sigma^{-j-1}<\infty$.
As $T_j=T_0b^j$ and $1<\sigma<b$, we obtain
\begin{equation}\label{eq:asymptotic}
 A_j\leq\exp(CT_j^\vartheta),\quad
 \vartheta=\frac{\log\sigma}{\log b}\in(0,1).
\end{equation}
\par\endgroup
Let $\gamma$ be a periodic orbit of $Y$. By
Proposition~\ref{thm:anchors} (ii)--(iii), $\tau_\gamma\ge a_*>t_*$
and we can choose $x_\gamma=\sigma_i(u_\gamma)\in\gamma\cap\Sigma_i^0$.
Take the least $j$ with $\tau_\gamma\le T_j$. Then
$T_j\le C(1+\tau_\gamma)$. Since the closing error at $x_\gamma$
over the least period is zero,
equations~\eqref{eq:limit-cert} and~\eqref{eq:asymptotic} give
$$
\hsv\bigl(DP_{i,\tau_\gamma}^{Y}(u_\gamma)\bigr)
 \ge\frac{1}{2}\e^{-A_j}
 \ge\exp[-\exp(C(1+\tau_\gamma)^\vartheta)].
$$
By~\eqref{eq:section-normal}, the section derivative is conjugate
to $B_\gamma(x_\gamma)$ through $J_i^Y(u_\gamma)$. The uniform
bounds for this map and its inverse, together with
\eqref{eq:hsv-conjugacy}, give the same estimate for
$B_\gamma(x_\gamma)$ after increasing $C$.

For an arbitrary $x=\phi_s^Y(x_\gamma)\in\gamma$, with
$0\le s<\tau_\gamma$, \eqref{eq:basepoint-conjugacy} and
\eqref{eq:normal-bounds} yield
$$
\hsv(B_\gamma(x))
 \ge\e^{-2L\tau_\gamma}\hsv(B_\gamma(x_\gamma))
 \ge\exp[-2L\tau_\gamma-\exp(C(1+\tau_\gamma)^\vartheta)].
$$
For $0<\vartheta<1$, the function $\frac{\log(1+t)}{(1+t)^\vartheta}$ is bounded on $[0,\infty)$.
A sufficiently large $C$ therefore absorbs $2Lt$ and the fixed
coordinate constants into $\exp(C(1+t)^\vartheta)$ for all
$t\ge0$.
We obtain~\eqref{eq:weakfinal} at every point of every
periodic orbit. In particular, all periodic orbits of $Y$ are hyperbolic.

\section{Periodic orbit counting of the analytic limit}\label{sec:counting}
In this section, we consider a real analytic vector field with
hyperbolic singularities and bound the number of its periodic
orbits satisfying $\tau_\gamma\leq T$ and
$|\det(I-B_\gamma)|\geq\eta$. Holomorphic extension of the local return maps reduces the
problem to counting nondegenerate zeros, which we estimate
by polynomial approximation and B\'ezout's theorem.
The hyperbolicity bound from Section~\ref{sec:induction}
then yields at most exponential orbit growth, completing the main theorems and the
absolute convergence statement for the Ruelle zeta product.

By~\eqref{eq:basepoint-conjugacy} and Lemma~\ref{lem:section-normal}, $\det(I-B_\gamma(x))$ is independent
of the choice of base point and section coordinates.
We therefore write $\det(I-B_\gamma)$.
\begin{theorem}[Periodic orbit count]\label{thm:count}
Let $Y$ be a real analytic vector field with hyperbolic singularities,
and let $N_Y(T,\eta)$ count its geometric periodic orbits satisfying
$\tau_\gamma\le T$ and $|\det(I-B_\gamma)|\ge\eta$.
There are $A,B>0$ such that for $T\ge1$ and $0<\eta\le1$,
\begin{equation}\label{eq:count}
 N_Y(T,\eta)\le A(1+T)\e^{BT}
       \left(1+T+\log\frac{1}{\eta}\right)^q.
\end{equation}
\end{theorem}

\subsection{Holomorphic zero estimates}
In this subsection $q$ may be any positive integer.
Write $\mathbb D_R^q=\{z\in\C^q:|z_j|<R\text{ for }1\le j\le q\}$
for the complex polydisc of radius $R$. We use Euclidean operator norms.

\begin{lemma}[Holomorphic zero estimate]\label{lem:logzero}
Let $F:\mathbb D_4^q\to\C^q$ be holomorphic, take real values on real points, and satisfy $\sup_{z\in\mathbb D_4^q}|F(z)|\leq 1$. For $0<\eta\le1$, it holds that
\begin{equation}\label{eq:logzero}
 \#Z_\eta(F)
 \le C_q\left(1+\log\frac{1}{\eta}\right)^q,
\end{equation}
where $Z_\eta(F)=\{x\in[-1,1]^q:F(x)=0,\ |\det DF(x)|\ge\eta\}$, and $C_q$ depends only on $q$.
\end{lemma}
\begin{proof}
Let $P_D$ be the Taylor polynomial of $F$ at the origin of total
degree at most $D$. Its coefficients are real since $F$ takes real
values on real points. For $z\in\mathbb D_3^q$, the coefficient of $t^j$
in $F(tz)$ is the homogeneous term of degree $j$ evaluated at $z$.
Cauchy's estimate on $|t|=\frac{4}{3} $ bounds its norm by $(\frac{3}{4} )^j$.
Hence $\sup_{\mathbb D_3^q}|F-P_D|\le3(\frac{3}{4})^D$.
On $\mathbb D_2^q$, Cauchy's estimates give
\[
 \|F\|_{C^2}+\|P_D\|_{C^2}\le C_0,\quad
 \|F-P_D\|_{C^1}\le C_0(\frac{3}{4})^D
\]
with $C_0=C_0(q)\ge1$.

Put $\gamma=\frac{\eta}{2C_0^{q-1}}$. For $x\in Z_\eta(F)$,
the product of the singular values of $DF(x)$ is at least $\eta$,
so $\smin(DF(x))\ge2\gamma$.
For distinct $x,y\in Z_\eta(F)$, Taylor's formula gives
$2\gamma|x-y|\le \frac{C_0|x-y|^2}{2} $, hence $|x-y|\ge \frac{4\gamma}{C_0} $.

Choose $D=\lceil C'_q(1+\log\frac{1}{\eta} )\rceil$ with $C'_q$ large
enough that $C_0( \frac{3}{4})^D\le u:=\frac{\gamma^2}{16C_0} =\frac{\eta^2}{64C_0^{2q-1}} $.
For each $x\in Z_\eta(F)$, set $Q_x(v)=v-P_D(x+v)$ on the real
unit ball. Since $x+B(0,1)\subset\mathbb D_2^q$, we have
$\|D^2Q_x\|\le C_0$ and
\[
 |Q_x(0)|\le u,\quad
 \smin(DQ_x(0)-I)=\smin(DP_D(x))\ge2\gamma-u\ge\gamma.
\]
As $\frac{2u}{\gamma} =\frac{\gamma}{8C_0} <\frac{1}{2}$, Lemma~\ref{lem:newton} with $r=1$ and $K=C_0$ 
gives a fixed point $v_x$ with $|v_x|\le\frac{\gamma}{8C_0} $.
The zeros $x+v_x$ of $P_D$ are distinct by the separation estimate.
Since $\smin(DP_D(x+v_x))\ge\gamma-C_0|v_x|>0$,
they are isolated in $\C^q$. B\'ezout's theorem
\cite[Theorem~1.1]{Sottile} gives
$\#Z_\eta(F)\le D^q\le C_q(1+\log\frac{1}{\eta} )^q$.
\end{proof}

\subsection{Return maps and orbit counting}
 Let $Y$ be as in Theorem~\ref{thm:count}.
Choose finitely many transverse sections and flow boxes
for $Y$ as in Proposition~\ref{thm:anchors}
and Section~\ref{sub:3.1}.
Write $
\pi_i^Y\big(\Phi_i^Y(y,s)\big)=y
$ and
$\Omega_{i,\mathrm{in}}^Y
:=\Phi_i^Y\big(B^q(\frac{5r_0}{2}  )\times(-a,a)\big).$
We next give complex domains on which the local return maps
are holomorphic and uniformly bounded. 

\needspace{8\baselineskip}
\begin{lemma}\label{lem:complex-flow}
There exist constants $c_Y,L_Y,M_Y>0$ such that, for every $1\leq i\leq J$,
$T\geq1$, $|t|\leq T+1$ and $u_0\in B^q(2r_0)$ satisfying
$\phi_t^Y(\sigma_i(u_0))\in\Omega_{i,\mathrm{in}}^Y$,
the map $\pi_i^Y\circ\phi_t^Y\circ\sigma_i$
is holomorphic and bounded by $M_Y$ on
$|u-u_0|<10\sqrt q\,r_T$, where $r_T=c_Ye^{-L_Y(T+1)}$.
\end{lemma}
\begin{proof}
Using an analytic tubular
projection, extend $Y$ to a holomorphic vector field
$\widetilde Y$ on a complex neighborhood $\Omega$ of $M$.
By compactness of $M$, there exist $\delta,L_Y>0$ such that
$\sup_{z\in K_\delta}\|D\widetilde Y(z)\|\leq L_Y$ on $
K_{\delta}:=\{z\in\C^N:\dist(z,M)\le\delta\}\subset\Omega
$.

By compactness and finiteness of the flow boxes, after decreasing
$\delta$ if necessary, the maps $\sigma_i$ and $\pi_i^Y$ admit
holomorphic extensions to the $\delta$-neighborhoods of
$\overline{B^q(2r_0)}$ and
$\overline{\Omega_{i,\mathrm{in}}^Y}$, respectively,
with $\|D\sigma_i\|\leq C$ and $|\pi_i^Y|\leq M_Y$
for some $C\geq1$ and $M_Y>0$.
The latter neighborhoods are taken in the local
complexification of $M$.

Choose $c_Y>0$ such that $10\sqrt q\,C c_Y<\delta$
and set $r_T=c_Ye^{-L_Y(T+1)}$.
For $|u-u_0|<10\sqrt q\,r_T$, Gronwall's inequality
and a standard continuation argument give
\begin{align}\label{G2}
|\phi_s^{\widetilde Y}(\sigma_i(u))
-\phi_s^Y(\sigma_i(u_0))|\leq e^{L_Y|s|}|\sigma_i(u)-\sigma_i(u_0)|  <\delta,
\quad |s|\leq T+1.
\end{align}
The flow depends holomorphically on the initial point.
By analytic continuation, the extended section maps $\sigma_i$ take values in the local complexification of $M$, and $\widetilde Y$ is tangent to it.
Hence the flow preserves it by uniqueness of solutions.

Since $\phi_t^Y(\sigma_i(u_0))\in\Omega_{i,\mathrm{in}}^Y$,
\eqref{G2} implies that $\phi_t^{\widetilde Y}(\sigma_i(u))$
lies in the holomorphic extension domain of $\pi_i^Y$.
Hence $\pi_i^Y\circ\phi_t^Y\circ\sigma_i$
is holomorphic and bounded by $M_Y$ on
$|u-u_0|<10\sqrt q\,r_T$.
\end{proof}

\begin{proof}[Proof of Theorem~\ref{thm:count}]
\noindent
(1) \emph{Representation of periodic orbits.}
As in Section~\ref{sub:5.2}, fix $0<\Delta t<\frac{a}{8} $ and consider the
$O(1+T)$ reference times $t_k=k\Delta t$ satisfying
$\frac{t_*}{2} \leq t_k\leq T+1$. Set
$P_{i,k}(u):=\pi_i^Y\big(\phi_{t_k}^Y(\sigma_i(u))\big).$

For each periodic orbit $\gamma$ counted by $N_Y(T,\eta)$,
by Proposition~\ref{thm:anchors} (ii)--(iii) and
Lemma~\ref{lem:time-grid} (ii), choose
$x_\gamma=\sigma_i(u_\gamma)\in\gamma\cap\Sigma_i^0$
and an admissible return with reference time $t_k$ such that
$
P_{i,k}(u_\gamma)=u_\gamma$ and $
\tau_{i,t_k}^Y(u_\gamma)=\tau_\gamma.
$
In particular,
$\phi_{t_k}^Y(x_\gamma)\in\Omega_{i,\mathrm{in}}^Y$
and, by Lemma~\ref{lem:section-normal},
$$
|\det(DP_{i,k}(u_\gamma)-I)|
=|\det(I-B_\gamma)|\geq\eta.
$$

\par\smallskip
\needspace{3\baselineskip}
\noindent
(2) \emph{Complex domains for the return maps.}
Let $r_T=c_Ye^{-L_Y(T+1)}$ be as in Lemma~\ref{lem:complex-flow},
with $c_Y\leq1$.
Cover each section domain $\overline{B^q(r_0)}$ by cubes
$Q=c_Q+r_T[-1,1]^q$, assigning points on shared
boundaries to a single cube.
The number of cubes is at most
\begin{equation}\label{cube}
C_Yr_T^{-q}\leq C_Y'e^{qL_YT}.
\end{equation}

Assign each periodic orbit $\gamma$ counted by $N_Y(T,\eta)$
to the triple $(i,k,Q)$ determined by the choices in part (1)
and the cube $Q$ containing $u_\gamma$.
For each such triple, since
$
c_Q+r_T\mathbb D_4^q
\subset B_{\mathbb C^q}(u_\gamma,10\sqrt q\,r_T)
$
and $\phi_{t_k}^Y(x_\gamma)\in\Omega_{i,\mathrm{in}}^Y$,
Lemma~\ref{lem:complex-flow} implies that $P_{i,k}$ admits a holomorphic
extension to $c_Q+r_T\mathbb D_4^q$ bounded by $M_Y$.

\par\smallskip
\needspace{3\baselineskip}
\noindent
(3) \emph{Fixed point estimates and the total count.}
Enlarge $M_Y\geq1$ independently of $T$ so that,
for every such triple $(i,k,Q)$,
$|P_{i,k}(u)|+|u|\leq M_Y$
on $c_Q+r_T\mathbb D_4^q$, and set
$$
F(z):=M_Y^{-1}
\big[P_{i,k}(c_Q+r_Tz)-(c_Q+r_Tz)\big].
$$
$F$ is holomorphic on $\mathbb D_4^q$,
takes real values on real points, and is bounded by one.
By part~(1), each assigned periodic orbit $\gamma$
gives a zero $z_\gamma=\frac{u_\gamma-c_Q}{r_T} \in[-1,1]^q$
with
$$
|\det DF(z_\gamma)|
=\frac{r_T^q}{M_Y^q}
|\det(DP_{i,k}(u_\gamma)-I)|
\geq\frac{r_T^q\eta}{M_Y^q}.
$$
Since $r_T=c_Ye^{-L_Y(T+1)}$ with $c_Y\leq1$,
Lemma~\ref{lem:logzero} bounds the number of such zeros by
$$
C_q\left(1+\log\frac{M_Y^q}{r_T^q\eta}\right)^q
\leq C_Y\left(1+T+\log\frac1\eta\right)^q.
$$
Distinct periodic orbits give distinct section points
by uniqueness of solutions.
Summing over the finitely many sections, the $O(1+T)$
reference times and the cubes in \eqref{cube} proves \eqref{eq:count}.
\end{proof}

\subsection{Exponential growth bounds}
\begin{proof}[Completion of the proof of Theorem~\ref{thm:main}]
Let $Y$ be the vector field constructed in Section~8.
For $T\geq1$, let $\gamma$ be any periodic orbit with
$\tau_\gamma\leq T$ and fix $x\in\gamma$.
By~\eqref{eq:hsv} and~\eqref{eq:weakfinal},
$$
|\det(I-B_\gamma(x))|
\geq \sigma_{\min}(I-B_\gamma(x))^q
\geq \hsv(B_\gamma(x))^q
\geq \exp[-q\exp(C_Y(1+T)^\vartheta)]
=:\eta_T.
$$
Hence, by Theorem~\ref{thm:count},
\begin{align*}
N_Y(T)=N_Y(T,\eta_T)
\leq A(1+T)e^{BT}
\left(1+T+q\exp(C_Y(1+T)^\vartheta)\right)^q
\leq e^{C_Y'T},
\end{align*}
where the last inequality follows from $0<\vartheta<1$.
Since $N_Y(T)=0$ for $0<T<a_*$ by Proposition~\ref{thm:anchors} (ii)--(iii)
and $N_Y(T)\leq N_Y(1)$ for $a_*\leq T\leq1$,
the same estimate holds for all $T>0$ after increasing $C_Y'$.
Replacing $C_Y$ by $\max\{C_Y,C_Y'\}$,
we obtain both estimates with the same constant.

We now prove the sharper upper bound in terms of topological entropy.

\medskip
\noindent\emph{(1) Covering estimate.}
Put $f=\phi_1^Y$ and let $S(n,\rho)$ be the minimal number
of balls of radius $\rho$ covering $M$ with respect to the
Bowen metric
\[
 d_n(x,y)=\max_{0\le j<n}\dist(f^jx,f^jy).
\]
It holds  that for every $\lambda>0$,
\begin{equation}\label{lambda-cover}
 \limsup_{n\to\infty}\frac1n\log S(n,\e^{-\lambda n})
 \le h_{\mathrm{top}}(f)+d\lambda.
\end{equation}
Indeed, fix an integer $m\ge1$ and cover $M$ by finitely many
smooth $d$-disks of $C^m$ size at most one.
Applying the lower and upper bounds in
\cite[Proposition~23]{Buzzi09}
with $r=m$ and $\alpha=\frac{1}{m} $ to each disk at scales
$\e^{-\lambda n}$ and $\rho_m$, respectively, and summing
over the disks, one obtains, for some $C_m,\rho_m>0$ and
all sufficiently large $n$,
\[
 S(n,\e^{-\lambda n})
 \le C_m\e^{d\lambda n}\Lip(f)^{\frac{(d+1)n}{m}}S(n,\frac{\rho_m}{2} ),
\]
which implies,
\[
 \limsup_{n\to\infty}\frac1n\log S(n,\e^{-\lambda n})
 \le h_{\mathrm{top}}(f)+d\lambda
     +\frac{d+1}{m}\log\Lip(f).
\]
Letting $m\to\infty$ proves~\eqref{lambda-cover}.

\medskip
\noindent\emph{(2) Decomposition of the return maps.}
Fix $\lambda>0$ and choose an integer $\ell\ge2$ such that
$\frac{L_Y}{\ell} <\lambda$, where $L_Y$ is as in
Lemma~\ref{lem:complex-flow}.
Use the representation in part~(1) of the proof of
Theorem~\ref{thm:count} with $\eta=\eta_T$.
For each pair $(i,k)$, divide the reference time $t_k$
into $\ell$ equal intervals of length $s=\frac{t_k}{\ell} $.
Let $\phi_s^{\widetilde Y}$ be the ambient flow from
Lemma~\ref{lem:complex-flow}.
By composing $\pi_i^Y$ with the real analytic tubular
projection, we extend it holomorphically to a neighborhood
of $\overline{\Omega_{i,\mathrm{in}}^Y}$ in $\C^N$.

Set $p=q+(\ell-1)N$. For
$w=(u,y_1,\ldots,y_{\ell-1})\in\C^p$,
where $u\in\C^q$ and $y_j\in\C^N$,  put
$y_0=\sigma_i(u)$ and define locally
\[
 H(w)=\bigl(
 u-\pi_i^Y(\phi_s^{\widetilde Y}(y_{\ell-1})),
 (y_j-\phi_s^{\widetilde Y}(y_{j-1}))_{1\le j<\ell}
 \bigr).
\]
Each periodic orbit assigned to $(i,k)$ gives a distinct zero
\[
 w_\gamma=
 \bigl(u_\gamma,(\phi_{js}^Y(x_\gamma))_{1\le j<\ell}\bigr)
\]
of $H$. The derivative of the last $\ell-1$ blocks with
respect to $y_1,\ldots,y_{\ell-1}$ is block lower triangular
with identity diagonal blocks. Solving these equations gives
$y_j=\phi_{js}^Y(\sigma_i(u))$ for real $u$ near $u_\gamma$,
so the first block reduces to $u-P_{i,k}(u)$.
Hence the block determinant formula gives
\begin{equation}\label{eq:det-H}
 |\det DH(w_\gamma)|
 =|\det(I-DP_{i,k}(u_\gamma))|
 \ge\eta_T.
\end{equation}

Put $\rho=c\e^{-\frac{L_Y(T+1)}{\ell} }$ with $0<c\le1$
sufficiently small. We claim that $H$ is holomorphic
and uniformly bounded by some $M_\ell\ge1$ on
$w_\gamma+\rho\mathbb D_4^p$, independently of
$T,i,k$ and $\gamma$.
Indeed, each block of $H$ involves only one flow segment of length $s$.
Since $s\le\frac{T+1}{\ell} $, the same argument as in~\eqref{G2}
gives, for $x\in M$ and $|z-x|\le C\rho$,
\[
 |\phi_t^{\widetilde Y}(z)-\phi_t^Y(x)|
 \le C\rho\e^{L_Ys}\le Cc,
 \quad 0\le t\le s.
\]
Thus each flow segment remains in the complex domain of
$\widetilde Y$ and the last endpoint lies in the holomorphic
extension domain of $\pi_i^Y$.

\medskip
\noindent\emph{(3) Counting periodic orbits.}
Set $n=\lceil T\rceil+2$ and let $\mathcal B_n$ be a minimal
cover of $M$ by $n$-Bowen balls of radius $\e^{-\lambda n}$.
Assign each $x_\gamma$ to a ball in $\mathcal B_n$
containing it.

Fix a pair $(i,k)$ and a ball $B\in\mathcal B_n$ to which at least one corresponding $x_\gamma$
is assigned. Choose one such point $x_*$ and
denote the associated zero by $w_*$.
Since $\lfloor js\rfloor<n$ for $0\le j<\ell$,
the uniform Lipschitz continuity of $\phi_t^Y$,
$0\le t\le1$, gives
\[
 |\phi_{js}^Y(x_\gamma)-\phi_{js}^Y(x_*)|
 \le C d_n(x_\gamma,x_*)
 \le 2C\e^{-\lambda n},
 \quad 0\le j<\ell.
\]
Together with the uniform Lipschitz continuity of
$\sigma_i^{-1}$ on $\Sigma_i^0$, this yields
\[
 |w_\gamma-w_*|
 \le C_\ell\e^{-\lambda n}\le\rho
\]
for all sufficiently large $T$, since $\lambda>L_Y/\ell$.

The map
\[
 F(z)=M_\ell^{-1}H(w_*+\rho z)
\]
is holomorphic and bounded by one on $\mathbb D_4^p$
and takes real values on real points.
For each such periodic orbit $\gamma$, the point
$z_\gamma=(w_\gamma-w_*)/\rho\in[-1,1]^p$
is a zero of $F$ satisfying, by~\eqref{eq:det-H},
\[
 |\det DF(z_\gamma)|
 =\left(\frac{\rho}{M_\ell}\right)^p|\det DH(w_\gamma)|
 \ge\left(\frac{\rho}{M_\ell}\right)^p\eta_T.
\]
By Lemma~\ref{lem:logzero} in dimension $p$, the number of such periodic
orbits is at most
\[
 C_p\left(1+\log\frac{M_\ell^p}{\rho^p\eta_T}\right)^p
 \le \e^{C_\ell(1+T)^\vartheta}
 =\e^{o(T)},
\]
since $\ell$ is fixed and $\vartheta<1$.
Summing over all $B\in\mathcal B_n$ and the $O(1+T)$
pairs $(i,k)$, we obtain
\[
 N_Y(T)\le S(n,\e^{-\lambda n})\e^{o(T)}.
\]
Since $\frac{n}{T} \to1$, it follows from~\eqref{lambda-cover} that
\[
 \limsup_{T\to\infty}\frac1T\log N_Y(T)
 \le \limsup_{n\to\infty}\frac1n\log S(n,\e^{-\lambda n})
 \le h_{\mathrm{top}}(f)+d\lambda.
\]
Letting $\lambda\downarrow0$ completes the proof.
\end{proof}

\begin{proof}[Proof of Theorem~\ref{thm:density}]
For every finite integer $r\geq1$, the assertion follows
from Theorem~1.3 and the identity $N(T,Y)=N_Y(T)$,
since all periodic orbits of $Y$ are hyperbolic.
The $C^\infty$ case follows because every basic
$C^\infty$ neighborhood is determined by finitely many
$C^k$ seminorms.
\end{proof}

Since $Y$ has finitely many singularities, we also obtain
$\#\Sing(Y)+N_Y(T)\le C_0\e^{C_1T}$.
This exponential bound further implies the absolute convergence
of the Ruelle zeta function, as shown in the following corollary.
\begin{proof}[Proof of Corollary~1.4]
Let $Y$ be an approximating field from Theorem~1.3.
For $\alpha=\operatorname{Re}(s)>C_Y$, we have
$$
\sum_{\gamma\in\mathcal P(Y)}|e^{-s\tau_\gamma}|
=\alpha\int_0^\infty e^{-\alpha t}N_Y(t)\,\rd t
\leq\frac{\alpha}{\alpha-C_Y}<\infty.
$$
Hence the Euler product defining $\zeta_Y(s)$ converges
absolutely on $\operatorname{Re}(s)>C_Y$.
The density assertion follows as in the proof of
Theorem~\ref{thm:density}.
\end{proof}

\end{document}